\documentclass[11pt,reqno]{amsart}
\usepackage[T1]{fontenc}
\usepackage{lmodern}
\usepackage{amsmath,amssymb,amsthm}
\usepackage[letterpaper,margin=1.19in,headheight=14pt,headsep=16pt,footskip=22pt]{geometry}
\usepackage{xcolor,mathtools,mathrsfs,enumitem}
\definecolor{ink}{RGB}{20,66,96}
\setlist{topsep=.5\baselineskip,itemsep=.22\baselineskip,parsep=0pt}
\allowdisplaybreaks[1]
\usepackage{microtype}
\usepackage[colorlinks=true,linkcolor=ink,citecolor=ink,urlcolor=ink,bookmarksnumbered,hypertexnames=false]{hyperref}
\hypersetup{pdfauthor={Huibin Chen, Zhiqi Chen, Fuhai Zhu},pdftitle={Blow-down limits and collapse of immortal homogeneous Ricci flows}}
\numberwithin{equation}{section}
\newtheorem{maintheorem}{Theorem}

\newtheorem{maincorollary}[maintheorem]{Corollary}
\newtheorem{theorem}{Theorem}[section]
\newtheorem{proposition}[theorem]{Proposition}
\newtheorem{lemma}[theorem]{Lemma}
\newtheorem{corollary}[theorem]{Corollary}
\theoremstyle{definition}
\newtheorem{example}[theorem]{Example}

\theoremstyle{remark}
\newtheorem{remark}[theorem]{Remark}
\DeclareMathOperator{\Ric}{Ric}
\DeclareMathOperator{\Rm}{Rm}
\DeclareMathOperator{\ad}{ad}

\DeclareMathOperator{\tr}{tr}
\DeclareMathOperator{\Id}{Id}
\DeclareMathOperator{\Sym}{Sym}
\newcommand{\RR}{\mathbb R}
\newcommand{\CC}{\mathbb C}
\DeclareMathOperator{\Isom}{Isom}
\DeclareMathOperator{\GL}{GL}
\DeclareMathOperator{\pr}{pr}
\newcommand{\fr}{\mathfrak}
\newcommand{\ip}[2]{\langle #1,#2\rangle}

\DeclareMathOperator{\SL}{SL}
\DeclareMathOperator{\Ad}{Ad}

\DeclareMathOperator{\scal}{scal}
\DeclareMathOperator{\Der}{Der}
\DeclareMathOperator{\End}{End}

\DeclareMathOperator{\dist}{dist}

\DeclareMathOperator{\Span}{span}
\DeclareMathOperator{\diag}{diag}
\newcommand{\OO}{\mathrm{O}}
\newcommand{\U}{\mathcal U}

\title[Blow-down limits and collapse of homogeneous Ricci flows]{Blow-down limits and collapse of immortal homogeneous Ricci flows}
\author{Huibin Chen}
\address{School of Mathematical Sciences, Nanjing Normal University, Nanjing 210023, China}
\email{chenhuibin@njnu.edu.cn}
\author{Zhiqi Chen}
\address{School of Mathematics and Statistics, Guangdong University of Technology, Guangzhou 510520, China}
\email{chenzhiqi@gdut.edu.cn}
\author{Fuhai Zhu}
\address{School of Mathematics, Nanjing University, Nanjing 210023, China}
\email{zhufuhai@nju.edu.cn}
\subjclass[2020]{Primary 53E20, 53C30. Secondary 22E25, 53C25}
\keywords{Homogeneous Ricci flow, expanding Ricci soliton, solvmanifold, deck transformation, collapse}
\begin{document}

\begin{abstract}
We prove the dynamical Alekseevskii conjecture. If a connected manifold $M$ admits an immortal homogeneous Ricci flow, then its universal cover is diffeomorphic to Euclidean space. On a simply connected homogeneous space $G/H$, the parabolic blow-downs of all immortal $G$-invariant Ricci flows converge in the pointed smooth sense to the same expanding solvsoliton up to isometry. We determine the time-one metric and its soliton derivation from the effective Lie algebra pair. The proof uses a weighted volume on the nilradical to enlarge the isotropy and compare the flows at prescribed times. For a fixed flow on $M$, we prove equivariant convergence on the universal cover. The fundamental group is free abelian of rank $r$, and the deck groups converge to the group of translations along an $r$-dimensional central subspace. At each positive time the pointed Gromov--Hausdorff limit is the corresponding metric quotient. We characterize when the quotient metrics satisfy the Ricci flow equation. For each $k\ge2$ we construct flows on a fixed central quotient of a product of $k$ three-dimensional Heisenberg groups. Their lifts are mutually isometric. The time-one limits on the quotient realize all left-invariant metrics of scalar curvature $-1/6$ on the $(2k+1)$-dimensional Heisenberg group up to isometry.
\end{abstract}
\maketitle

\setcounter{tocdepth}{1}
\tableofcontents
\clearpage

\section{Introduction}\label{sec1}

Let $g(t)$, $t\ge0$, be an immortal homogeneous Ricci flow on a connected manifold $M$. We use the convention $\partial_t g=-2\Ric_g$ and put
\begin{equation*}
                 g_T(s)=T^{-1}g(Ts),\qquad T>0,\quad s>0 .
\end{equation*}
B\"ohm and Lafuente proved that every sequence of blow-downs with $T\to\infty$ has a subsequence with an expanding homogeneous Ricci soliton as its local model \cite[Theorem~1]{BoLa2018}.\footnote{When an arXiv version is listed in the references, we use its numbering of results unless otherwise indicated.} In the collapsed case, the convergence is understood in the sense of Riemannian groupoids. If $M$ is diffeomorphic to $\RR^n$, they obtained pointed smooth subconvergence to a soliton on $\RR^n$ \cite[Corollary~2]{BoLa2018}. Does the limit depend on the choice of the sequence?

Suppose first that $M$ is simply connected and that a Lie group $G$ acts transitively on $M$. We may also ask whether two $G$-invariant initial metrics give the same limit. For a simply connected solvable Lie group of real type, B\"ohm and Lafuente proved convergence of the scalar-curvature-normalized flow to a nonflat solvsoliton independent of the initial left-invariant metric \cite[Theorem~A]{BoLa2019}. For semisimple $G$, Araujo obtained the parabolic limit on a space diffeomorphic to $\RR^n$ under an orthogonality assumption on the two summands induced by a Cartan decomposition \cite[Theorem~C]{Ar2024b}. We consider an arbitrary transitive action.

\begin{maintheorem}\label{thm11}
Let $G$ act transitively on a simply connected manifold $X$. Suppose that $g_1(t)$ and $g_2(t)$ are immortal $G$-invariant Ricci flows on $X$. Then $X$ is diffeomorphic to $\RR^n$, where $n=\dim X$. For $i=1,2$, the pointed flows
\begin{equation*}
                   (X,T^{-1}g_i(Ts),o)
\end{equation*}
converge smoothly in the pointed Cheeger--Gromov sense as $T\to\infty$ on compact subintervals of $0<s<\infty$. The two limiting flows are isometric. Their time-one metric is a simply connected expanding solvsoliton, possibly Euclidean.
\end{maintheorem}

We identify limiting flows by a single pointed isometry independent of $s$. In the definition of smooth convergence the embeddings may depend on $T$, but the same embedding is used for all times in a given compact interval. We do not require these embeddings to commute with $G$. The common transitive action in Theorem~\ref{thm11} is essential. For instance, the Euclidean and hyperbolic metrics on $\RR^n$, $n\ge2$, have different blow-down limits. They are homogeneous under different actions.

There is a uniform version of Theorem~\ref{thm11}. Fix a reference inner product on $T_oX$. Let $U_i\to\infty$ and let $g_i(t)$ now be a sequence of immortal $G$-invariant flows. If
\begin{equation}\label{formula1}
 B_i=2+\|g_i(0)\|+\|g_i(0)^{-1}\|,\qquad
                     \log B_i=o(\log U_i),
\end{equation}
then $(X,U_i^{-1}g_i(U_i s),o)$ converges to the same flow. In particular the convergence is uniform over compact families of immortal initial metrics. This assertion will be proved together with Theorem~\ref{thm11}. It is needed even in the study of one flow, since the initial metrics of the auxiliary flows depend on the prescribed times $U_i$.

B\"ohm and Lafuente asked whether the universal cover of a manifold admitting an immortal homogeneous Ricci flow is diffeomorphic to Euclidean space \cite[p.~2]{BoLa2018}. This is the dynamical Alekseevskii conjecture \cite[p.~1569]{Bo2022}. B\"ohm proved finite extinction on compact homogeneous manifolds other than tori \cite[Theorem~2]{Bo2015}. Araujo proved the conjecture in dimensions at most four \cite{Ar2024a} and Billon in dimension five \cite[Theorem~1.2]{Bi2025}. For metrics adapted to a Cartan decomposition and for certain semidirect products, see \cite{Ar2024b,Ar2026}.

Applying Theorem~\ref{thm11} to the lifted flow, we obtain the following corollary.

\begin{maincorollary}\label{cor12}
Let $M^n$ be a connected homogeneous manifold. Then the following conditions are equivalent.
\begin{enumerate}
\item[(i)] $M$ admits an immortal homogeneous Ricci flow.
\item[(ii)] The universal cover of $M$ is diffeomorphic to $\RR^n$.
\item[(iii)] Every maximal homogeneous Ricci flow on $M$ is immortal.
\end{enumerate}
\end{maincorollary}

The implication (i) $\Rightarrow$ (ii) is the conjecture. The implication (ii) $\Rightarrow$ (iii) is due to Lafuente \cite[Corollary~4.3]{La2015}. Thus immortality is independent of the initial homogeneous metric, even if the transitive group varies. In Theorem~\ref{thm11} we fix the transitive action to compare the blow-down limits.

We next describe the limit in terms of the pair $(\fr g,\fr h)$ of $X=G/H$. The effective pair is obtained by dividing out the largest ideal of $\fr g$ contained in $\fr h$. We continue to denote it by $(\fr g,\fr h)$. Choose a Levi decomposition $\fr g=\fr s\ltimes\fr r$ and an Iwasawa decomposition $\fr s=\fr k+\fr a_s+\fr n_s$. Set
\begin{equation*}
 \fr b=(\fr a_s+\fr n_s)\ltimes\fr r,\qquad e=\dim\fr k-\dim\fr h.
\end{equation*}
Write $\fr b^{\RR}$ for the completely solvable modification obtained by removing the imaginary parts of the adjoint characters, as in Section~\ref{sec2}. For a completely solvable algebra $\fr t$, let $\mathcal S(\fr t)$ denote its simply connected limiting solvsoliton with constant $-1/2$, with the Euclidean convention in the abelian case.

\begin{maintheorem}\label{thm13}
Under the assumptions of Theorem~\ref{thm11}, write $\mathcal S(\fr b^{\RR})=Y\times\RR^f$, where $Y$ has no Euclidean factor. Then $f+e\ge0$ and the time-one metric of the limiting flow is isometric to
\begin{equation}\label{formula2}
                            Y\times\RR^{f+e}.
\end{equation}
The effective Lie algebra pair determines a completely solvable metric Lie algebra for this space, its nilradical and the spectrum of its symmetric soliton derivation. For real algebraic input these data can be obtained in finitely many steps. The Einstein condition can be decided without computing the limiting nilpotent bracket.
\end{maintheorem}

If $G$ is simply connected and solvable and $H$ is trivial, then $\fr b=\fr g$ and $e=0$. Thus every left-invariant initial metric on $G$ gives the same time-one limit $\mathcal S(\fr g^{\RR})$. This includes groups which are not of real type. If all adjoint eigenvalues are purely imaginary, $\fr g^{\RR}$ is nilpotent and the limit is flat precisely when $\fr g^{\RR}$ is abelian.

The integer $e$ can have either sign. Let $G=\widetilde{\SL}_2(\RR)\ltimes\RR^2$ with the standard representation. The time-one limit for any immortal left-invariant flow on $G$ is the product of the four-dimensional soliton considered in \cite[Example~4.28]{Lo2007} and a line. Here $e=1$. The kernel of the Ricci endomorphism has dimension three, although only one direction gives a Euclidean factor. For the group of orientation-preserving similarities of the plane modulo its rotation subgroup, $e=-1$. The auxiliary model contains a line which has to be removed. We give both computations in Section~\ref{sec10}.

Lauret showed that, up to isometry, every solvsoliton can be obtained from a nilsoliton and an abelian Lie algebra of symmetric derivations \cite[Proposition~4.3 and Corollary~4.10]{La2011b}. In the present problem the original nilradical need not admit a nilsoliton. Even after a limiting nilpotent bracket has been found, one must determine the action of the complementary algebra in the same basis. In Section~\ref{sec9} we minimize the norm on the closure of the orbit of a tuple consisting of a bracket and endomorphisms. The uniqueness theorem of B\"ohm and Lafuente \cite[Theorem~4.2]{BoLa2019} identifies the resulting solvsoliton with the one selected by the flow. In particular \eqref{formula2} can be computed without solving the Ricci flow equation.

We now return to the original manifold $M$. Let $\pi\colon X\to M$ be its universal covering map, $\widetilde g(t)$ the lifted flow and $\Gamma$ the group of deck transformations. Denote by $(S,g_\infty(s))$ the limiting flow of Theorem~\ref{thm11}, using the completely solvable model in Theorem~\ref{thm13}. Write $\fr l=\operatorname{Lie}(S)$ and
\begin{equation*}
 g_*=g_\infty(1),\qquad \Ric_{g_*}^\sharp=-\tfrac12\Id+D,
 \qquad D\in\Der(\fr l).
\end{equation*}
We keep the action of $\Gamma$ in the convergence on $X$. More precisely, we consider the limits of all sequences of deck transformations with bounded displacement at the base point at time one. A fixed deck transformation may tend to the identity even when the limit of the groups is nontrivial. Two limits are identified by a time-independent pointed isometry of the limiting flows conjugating the closed groups. Section~\ref{sec11} gives the precise definition.

\begin{maintheorem}\label{thm14}
Let $g(t)$ be a fixed immortal homogeneous Ricci flow on a connected manifold $M$. The pointed lifted flows together with their groups of deck transformations converge equivariantly,
\begin{equation*}
 (X,T^{-1}\widetilde g(Ts),o\,;\Gamma)
 \longrightarrow (S,g_\infty(s),1\,;\exp E),
\end{equation*}
where $E\subset\fr z(\fr l)$ and $D(E)\subset E$. Moreover, $\Gamma\simeq\pi_1(M)\simeq\mathbb Z^{\dim E}$. For each $s>0$ we have pointed Gromov--Hausdorff convergence
\begin{equation*}
 (M,T^{-1}g(Ts),\pi(o))\longrightarrow
 (S/\exp E,\bar g(s),\bar 1),
\end{equation*}
where $\bar g(s)$ is the metric induced by $g_\infty(s)$. Every fixed connected finite cover of $M$ has the same limiting pair.
\end{maintheorem}

By Wolf's theorem \cite[Theorem~2.5]{Wo2017}, every isometry of bounded displacement on the completely solvable model is a central translation. It remains to prove that the limiting group is connected and to determine its position in the center. We first determine the dimensions of the intersections of $E$ with the eigenspaces of $D$. When an eigenvalue is repeated, these dimensions need not determine $E$ up to isometry. To prove convergence of the subspaces, we follow the exterior product of a lattice basis in the same orthonormal frame as the Lie bracket.

The family $\bar g(s)$ need not be a Ricci flow. In Section~\ref{sec14} we prove that it satisfies the Ricci flow equation if and only if
\begin{equation*}
                     E\subset\fr z(\fr l)\cap[\fr l,\fr l]^{\perp_{g_*}} .
\end{equation*}
In other words, precisely the collapsing directions contained in the Euclidean factor can be removed without changing the Ricci flow equation on the base. The curvature of the connection enters the dimensional reduction of Ricci flow in \cite[(4.9)]{Lo2010}. In our setting the scalar curvatures satisfy
\begin{equation*}
 \operatorname{scal}(\bar g(s))-\operatorname{scal}(g_\infty(s))
 =s^{-1}\big(\tr(D|_E)-\tfrac12\dim E\big)\ge0 .
\end{equation*}
Equality at one time is equivalent to the above condition on $E$.

Theorem~\ref{thm14} concerns a fixed flow. If we change the initial metric on the same quotient, the limiting groups of translations need not be conjugate even when the lifted flows are isometric. In the following family, the quotient limits themselves vary with the initial metric. Denote by $H_{2k+1}$ the simply connected Heisenberg group of dimension $2k+1$.

\begin{maintheorem}\label{thm15}
For each $k\ge2$ there is a fixed discrete central subgroup $\Gamma$ of $H_3^k$ and a family of left-invariant metrics on $M_k=H_3^k/\Gamma$ with the following properties. The lifted Ricci flows on $H_3^k$ are mutually isometric. The time-one blow-down limits of the flows on $M_k$, in the pointed Gromov--Hausdorff sense, realize exactly the isometry classes of all left-invariant metrics of scalar curvature $-1/6$ on $H_{2k+1}$.
\end{maintheorem}

In an orthonormal basis of such a quotient the nonzero brackets are $[u_i,v_i]=c_i z$, with $c_i>0$ and $\sum c_i^2=1/3$. The unordered $k$-tuple of the $c_i$ determines the isometry class. Thus the construction gives $k-1$ continuous parameters on one fixed quotient. The direct proof of Theorem~\ref{thm15} in Section~\ref{sec15} is independent of the convergence theorems.

\medskip\noindent\textit{Related results.}
For locally homogeneous metrics in low dimensions, the long-time behavior has been studied by Isenberg and Jackson \cite{IsJa1992}, Isenberg, Jackson and Lu \cite{IsJaLu2006} and Lott \cite{Lo2007}. In particular, Lott obtained convergence on a Riemannian groupoid for finite-volume locally homogeneous immortal flows in dimension three \cite[Proposition~5.16]{Lo2007}. Williams computed limiting actions for compact quotients of the Heisenberg group \cite[Section~3.6]{Wi2010}. Lott also studied immortal Ricci flows on closed three-manifolds of Euclidean, Nil or Sol type without assuming local homogeneity of the initial metric \cite[Theorem~1.1]{Lo2026}. In Theorem~\ref{thm14} we assume global homogeneity and allow arbitrary dimension. We use global homogeneity to show that each deck transformation has constant displacement on the cover.

For Lie groups, Lauret related the Ricci flow to an ordinary differential equation on Lie brackets \cite{La2011,La2013}. The nilpotent case and the case of a codimension one abelian ideal were studied in \cite{La2011,Ar2013}. For nonabelian simply connected solvable groups, algebraic noncollapse is equivalent to being of real type \cite[Theorem~E]{BoLa2019}. Thus the original transitive Killing fields can lose transitivity in a smooth geometric limit. This is different from the drop in dimension of the distance quotient in Theorem~\ref{thm14}. B\"ohm and Lafuente proved that every expanding homogeneous Ricci soliton is isometric to a solvsoliton \cite[Corollary~B]{BoLa2023}. Theorem~\ref{thm13} specifies which solvsoliton occurs for the given transitive action.

\medskip\noindent\textit{Outline of the proof.}
Let $X=G/H$ be simply connected. Consider the image of $\fr h$ in the quotient of $\fr g$ by its nilradical. If this image satisfies \eqref{formula11}, then $X$ admits a simply transitive action of a simply connected solvable Lie group which is either abelian or of real type. In particular, $X$ is diffeomorphic to $\RR^n$.

Suppose that \eqref{formula11} fails. Applying the weighted volume of B\"ohm and Lafuente \cite[Section~7]{BoLa2018} to the nilradical, we obtain the identity \eqref{formula8}. Under a Type~III curvature bound, we show that the dissipation in \eqref{formula8} has a positive lower bound. Integrating this inequality, we find times $t_i<U_i$ at which the norms of the brackets of $g_i(t_i)/t_i$ tend to infinity. After a further rescaling and passage to a subsequence, the brackets converge to a flat bracket. From a rotation of the limiting bracket we construct a circle of automorphisms of the original Lie algebra. We average $g_i(t_i)$ over the induced circle action on $X$. The new flow admits an effective transitive action with isotropy of dimension $\dim\fr h+1$. At the prescribed time $U_i$, after pullback by a pointed diffeomorphism, the relative error between the two metrics is $o(U_i^{-N})$ for every $N>0$.

Since the dimension of an effective group of isometries is bounded by $n(n+1)/2$, after finitely many steps we obtain \eqref{formula11}. This proves the topological assertion of Theorem~\ref{thm11} before we take a smooth limit. The simply transitive solvable group may depend on the sequence. Each added circle increases $\dim\fr h$ by one and adds a central line to $\fr b^{\RR}$. These two changes cancel in \eqref{formula2}.

For the proof of Theorem~\ref{thm14}, we need a fixed solvable group on which to compare the deck transformations. In Section~\ref{sec12} we obtain such a group and realize a finite-index subgroup $\Gamma_0$ of $\Gamma$ as a lattice in a central subspace. We also show that $\Gamma$ is free abelian of the same rank as $\Gamma_0$. The lengths of the lattice generators in the rescaled metrics tend to zero. To determine the limit of their span, we write the modified Ricci operator as the moment map of the direct sum of the bracket representation and a representation on covectors. The bracket and the exterior product of the lattice generators then satisfy equations induced by the same family of endomorphisms. This allows us to determine the limiting subspace even when the soliton derivation has multiple eigenvalues.

The paper is organized as follows. In Section~\ref{sec2} we describe the limiting model. In Sections~\ref{sec3}--\ref{sec6} we derive the volume identity, recover the isotropy and compare the flows at prescribed times. In Sections~\ref{sec7} and~\ref{sec8} we prove Theorem~\ref{thm11} and Corollary~\ref{cor12}. We also discuss the singularity type and the case of solvable groups. In Sections~\ref{sec9} and~\ref{sec10} we prove Theorem~\ref{thm13} by constructing the limiting bracket and computing its geometric invariants. In Section~\ref{sec11} we study the possible limits of the deck transformations. In Section~\ref{sec12} we fix a simply transitive solvable action. In Section~\ref{sec13} we prove convergence of the collapsing directions and complete the proof of Theorem~\ref{thm14}. We study the geometry of the quotients in Section~\ref{sec14} and prove Theorem~\ref{thm15} in Section~\ref{sec15}.

\section{Homogeneous spaces and the limiting model}\label{sec2}

In this section, we describe the data of a homogeneous presentation which enter the formula for the limit. We also distinguish the two changes of Lie algebra used in the proof.

The assertions are immediate for a point. In the sequel we take $\dim X>0$ and write $o=eH$. If the group acting on the connected manifold $X$ is disconnected, its identity component is transitive. Indeed all its orbits are open. We divide out the kernel of the action. Infinitesimally this amounts to dividing $\fr g$ and $\fr h$ by the largest ideal of $\fr g$ contained in $\fr h$. We call the resulting pair effective. When $G$ is connected and $X$ is simply connected, the homotopy sequence of $H\to G\to X$ implies that $H$ is connected.

From now on we take the acting group to be connected. We first consider a closed group of isometries. Its isotropy is compact. If the image is not closed, we take the closure in the isometry group of one of the initial metrics. An isometry in this closure is a smooth limit on compact sets of transformations preserving all the initial metrics. Hence the closure preserves all of them, and therefore all the corresponding flows by uniqueness \cite{ChZh2006}. We return to the effect of this operation on the Lie algebra pair in Section~\ref{sec8}.

\medskip\noindent\textit{The normalization.}
A metric Lie algebra is a real Lie algebra with a positive definite inner product. We use the corresponding left-invariant metric on its simply connected Lie group. We write $\Ric_g$ for the Ricci tensor and $\Ric_g^\sharp$ for its endomorphism. Let $g_*$ be such a metric with
\begin{equation*}
 \Ric^\sharp_{g_*}=-\tfrac12\Id+D,\qquad D\in\Der(\fr l).
\end{equation*}
The endomorphism $D$ is symmetric. If $\varphi_s$ is the automorphism with differential $\exp(-(\log s)D)$, then
\begin{equation}\label{formula3}
 g_\infty(s)=s\,\varphi_s^*g_*,\qquad s>0 .
\end{equation}
Indeed $s\partial_s\varphi_s$ is generated by $-D$, whose infinitesimal action on the metric at the identity is $-2g_*(D\,\cdot,\cdot)$. Differentiating \eqref{formula3}, we obtain $\partial_sg_\infty=-2\Ric_{g_\infty}$. Thus \eqref{formula3} fixes the scale as well as the time origin. On a Euclidean factor we take $D=\Id/2$, so that this factor is static.

Recall that a nonabelian solvable algebra $\fr c$ is of real type if $\ad X$ is nilpotent whenever its eigenvalues have zero real part. A completely solvable algebra has only real adjoint eigenvalues. For a nonabelian algebra of real type, let $\mathcal S(\fr c)$ be the simply connected solvsoliton of \cite[Theorem~A]{BoLa2019}, scaled to have soliton constant $-1/2$. We set $\mathcal S(\RR^d)=\RR^d$ with its Euclidean metric. In Section~\ref{sec7} we obtain this normalization directly at the prescribed times, even for varying initial metrics.

\medskip\noindent\textit{The completely solvable modification.}
We shall use the following description of the real-shadow of a solvable group. For modifications of solvable Lie groups and their isometry groups, see \cite{GoWi1988,Br2014} and \cite[Corollary~4.29]{CoKiLeNiOt2024}. We give the construction since the effect of adjoining a compact group of automorphisms will enter the dimension formula.

Let $\fr b$ be a real solvable Lie algebra. Write $\ell=\rho_\ell+i\eta_\ell$ for the complex diagonal characters of its adjoint representation in a triangular basis. They vanish on $[\fr b,\fr b]$. Choose $Y\in\fr b$ off the kernels of the nonzero forms $\ell-\ell'$ and $\ell+\ell'-\ell''$, including the zero character in the list. On the generalized $\ell(Y)$-eigenspace of $\ad Y$, let $J(x)$ act as $i\eta_\ell(x)\Id$. Put
\begin{equation}\label{formula4}
       [x,y]_{\RR}=[x,y]-J(x)y+J(y)x .
\end{equation}
We denote the resulting Lie algebra by $\fr b^{\RR}$. In particular the superscript in $\fr b^{\RR}$ refers to the bracket and does not change the underlying real vector space.

\begin{lemma}\label{lem21}
The bracket \eqref{formula4} is completely solvable. Its isomorphism class is independent of $Y$ and is preserved by isomorphisms of $\fr b$.
\end{lemma}
\begin{proof}
Group the generalized eigenspaces with the same functional $\eta_\ell$ into a space $E_\eta$. Since $\ad Y$ is a derivation, $[E_\eta,E_{\eta'}]\subset E_{\eta+\eta'}$. Here we use the choice of $Y$ to pass from an equality of eigenvalues to an equality of linear functionals. Conjugation interchanges $E_\eta$ and $E_{-\eta}$. Hence the $J(x)$ are commuting real derivations. Their images lie in the commutator, since $\ad Y$ acts trivially on the abelianization. Moreover $J$ vanishes on the commutator as a function of its argument. It follows that the graph of $x\mapsto-J(x)$ is a subalgebra of $\Der(\fr b)\ltimes\fr b$ with bracket \eqref{formula4}.

Use a triangular flag refining the commutator. The spectral projections of $\ad Y$ preserve this flag. For fixed $x$ the extra map $y\mapsto J(y)x$ has image in the commutator and vanishes on it. The diagonal entries of the new adjoints are therefore $\ell(x)-i\eta_\ell(x)=\rho_\ell(x)$.

To check independence of $Y$, let $Y'$ be another such vector and write $\fr d^1=[\fr b,\fr b]$ and $\fr d^{j+1}=[\fr d^1,\fr d^j]$. We conjugate $Y'$ into $E_0$ by successive inner automorphisms. At step $j$ write its current value as $Z+z$ with $Z\in E_0$ and $z$ in the sum of the nonzero labels in $\fr d^j$. This is possible initially because all nonzero labels are contained in $\fr d^1$. The action of $\ad Z$ preserves the labels. On the nonzero labels of $\fr d^j/\fr d^{j+1}$ its eigenvalues are the corresponding $\ell(Y')$, all nonzero. Indeed $Z-Y'\in\fr d^1$, and the spectral projections preserve a triangular flag refining the lower central series of $\fr d^1$. Solve $[Z,b]=z$ on these labels modulo $\fr d^{j+1}$ with $b\in\fr d^j$ real. Then $\exp(\ad b)$ removes $z$ to this order. Nilpotence of $\fr d^1$ terminates the procedure. For the resulting vector in $E_0$ the same flag calculation gives the original spaces $E_\eta$. The conjugation induces the identity on the abelianization, so it intertwines the two brackets in \eqref{formula4}. The assertion for isomorphisms follows by transporting $Y$.
\end{proof}

\begin{lemma}\label{lem22}
If $\fr t$ is abelian and acts on $\fr b$ by commuting semisimple derivations with purely imaginary spectra, then
\begin{equation}\label{formula5}
       (\fr t\ltimes\fr b)^{\RR}\simeq
             \RR^{\dim\fr t}\oplus\fr b^{\RR}.
\end{equation}
\end{lemma}
\begin{proof}
The compact connected closure of the action fixes each character of $\fr b$, since it permutes a finite set. Averaging $Y$ over this closure leaves all character values unchanged. Thus we may assume that $Y$ commutes with $\fr t$. On a simultaneous generalized eigenspace in $\fr b_{\CC}$, the character on $\fr t\ltimes\fr b$ is $\ell(x)+i\zeta(U)$ for $x\in\fr b$, $U\in\fr t$. All characters on the quotient by $\fr b$ are zero. We can choose $Y+T$ generic for the enlarged algebra by avoiding the finitely many extra hyperplanes. The new rotation on $\fr b$ is $J(x)+\ad U|_{\fr b}$ and on $\fr t$ it vanishes. Substitution in \eqref{formula4} proves \eqref{formula5}.
\end{proof}

\begin{lemma}\label{lem23}
If $\fr c$ is of real type or abelian, then $\mathcal S(\fr c)$ and $\mathcal S(\fr c^{\RR})$ are isometric.
\end{lemma}
\begin{proof}
The operators $J(x)$ are also derivations of \eqref{formula4}, since they commute and $J(J(x)y)=0$. Choose an inner product making them skew-adjoint by averaging over the compact closure of their exponentials. Let $C^{\RR}$ denote the simply connected group of the modified bracket. The graph $x\mapsto(J(x),x)$ in the isometry algebra of $C^{\RR}$ has the original bracket of $\fr c$. The orbit map of the simply connected group $C$ is a local isometry for the induced left-invariant metric. Completeness and simple connectivity give a global isometry. For these two initial metrics the flows agree up to isometry by uniqueness. The result follows from initial metric independence for groups of real type \cite[Theorem~A]{BoLa2019}, or directly from flatness in the abelian case.
\end{proof}

This comparison uses a specially chosen pair of inner products. It gives no isometry for an arbitrary metric on the original group. In Remark~\ref{rem95} we give an obstruction to obtaining the modified algebra by a degeneration of the original bracket.

\medskip\noindent\textit{The model associated with the action.}
Choose a Levi decomposition and an Iwasawa decomposition
\begin{equation*}
 \fr g=\fr s\ltimes\fr r,\qquad \fr s=\fr k+\fr a_s+\fr n_s .
\end{equation*}
We include the compact simple ideals in $\fr k$. Set
\begin{equation}\label{formula6}
 \fr b=(\fr a_s+\fr n_s)\ltimes\fr r,\qquad
 e=\dim\fr k-\dim\fr h,\qquad \mathcal L=\fr b^{\RR}.
\end{equation}
Conjugacy of Levi factors and of Iwasawa decompositions, together with Lemma~\ref{lem21}, gives independence of the choices up to isomorphism. Split off the maximal Euclidean factor of $\mathcal S(\mathcal L)$ and write the result as $Y\times\RR^f$. The candidate for the limit is $Y\times\RR^{f+e}$. Its dimension is correct, since $\dim\fr b+e=\dim G/H$. The inequality $f+e\ge0$ still requires proof.

In particular, the subgroup corresponding to $\fr b$ need not be transitive. For the simply transitive action of $\widetilde{\SL}_2(\RR)$ the algebra $\fr b$ is two-dimensional, while the space has dimension three. The purpose of the next four sections is to produce enough additional symmetries to obtain an actual simply transitive solvable action. Lemma~\ref{lem22} will keep track of the change in \eqref{formula6} during this procedure.

\section{The nilradical and a weighted volume}\label{sec3}

In this section, we derive a weighted volume identity for a homogeneous Ricci flow on $G/H$. We apply the construction of B\"ohm and Lafuente \cite[Section~7]{BoLa2018} to the bracket on the nilradical. This gives a bound for the nilpotent bracket even when the full bracket in an orthonormal frame is unbounded.

In Sections~\ref{sec3}--\ref{sec6}, we denote by $D$ the endomorphism associated with the weight of the nilradical and put $T=\Id-D$. In general $D$ need not be a derivation. We denote the prescribed rescaling times by $U_i$.

Let $G/H$ be an effective homogeneous presentation with $G$ connected and $H$ compact and connected. Let $B_{\mathfrak g}$ denote the Killing form and set $\mathfrak m=\mathfrak h^{\perp_{B_{\mathfrak g}}}$. The restriction of $B_{\mathfrak g}$ to $\mathfrak h$ is negative definite. Indeed, isotropy acts by skew-adjoint operators in an invariant inner product on $\mathfrak g$, and infinitesimal effectiveness excludes a central element in $\mathfrak h$.

Denote the nilradical of $\mathfrak g$ by $\mathfrak n$. Since $B_{\mathfrak g}(\mathfrak n,\mathfrak g)=0$, we have $\mathfrak n\subset\mathfrak m$. To see the vanishing, use the lower central series of $\mathfrak n$. All adjoints preserve the resulting filtration of $\mathfrak g$, and adjoints from $\mathfrak n$ strictly raise it. Write
\begin{equation*}
 \mathfrak q=\mathfrak g/\mathfrak n=\mathfrak s\oplus\mathfrak a,
 \qquad \mathfrak s=[\mathfrak q,\mathfrak q],\qquad
 \mathfrak a=\mathfrak z(\mathfrak q).
\end{equation*}
Here $\mathfrak s$ is semisimple since $[\mathfrak g,\operatorname{rad}\mathfrak g]\subset\mathfrak n$. Let $\mathfrak l$ be the image of $\mathfrak h$ in $\mathfrak q$. The form $B_{\mathfrak g}$ induces an invariant form $F$ on $\mathfrak q$ which is negative definite on $\mathfrak l$. Put $\mathfrak m_q=\mathfrak l^{\perp_F}$.

Let $g$ be a $G$-invariant metric and $q$ the induced quotient metric on $\mathfrak m_q$. For $X\in\mathfrak m_q$ denote by $\widehat X$ its lift in $\mathfrak m$ orthogonal to $\mathfrak n$. We write
\begin{equation*}
 [\widehat X,\widehat Y]_{\mathfrak m}
   =\widehat{[X,Y]_{\mathfrak m_q}}+\Omega(X,Y),\qquad
 \theta_X=\ad_{\widehat X}|_{\mathfrak n},\qquad
 \nu=[\,\cdot,\cdot\,]|_{\mathfrak n\times\mathfrak n},
\end{equation*}
where $\Omega(X,Y)\in\mathfrak n$. Let $h\in\mathfrak m$ be dual to $Y\mapsto\tr\ad_Y$ and put
\begin{equation*}
 C_h=\Sym(\ad_h|_{\mathfrak m}),\qquad P=\Ric^\sharp+C_h .
\end{equation*}
Here $\Sym A=(A+A^*)/2$ and $\Ric^\sharp$ is the Ricci endomorphism of $g$. The vector $h$ is fixed by isotropy. Thus $\ad_h$ annihilates $\mathfrak h$ and preserves $\mathfrak m$. We denote the Lie bracket of $\mathfrak g$ by $\mu$. All tensor norms use ordered indices.

We first compute the two diagonal blocks of $P$. Denote by $\Ric_q$ the Ricci tensor of the homogeneous pair $(\mathfrak q,\mathfrak l)$ with metric $q$ and by $\Ric_\nu$ that of the nilpotent Lie algebra with its induced metric. Fix a $q$-orthonormal basis $(X_i)$ and write $\theta_i=\theta_{X_i}$ and $\Omega_{ij}=\Omega(X_i,X_j)$. We have
\begin{equation}\label{formula7}
\begin{aligned}
 P_{\mathfrak n\mathfrak n}
 &=\Ric_{\nu}^\sharp+\tfrac12\sum_i[\theta_i,\theta_i^*]
                      +\tfrac14\sum_{i,j}\Omega_{ij}\otimes\Omega_{ij}^{\flat},\\
 \langle P\widehat X,\widehat X\rangle
 &=\Ric_q(X,X)-\|\Sym\theta_X\|^2
                         -\tfrac12\sum_i\|\Omega(X,X_i)\|^2 .
\end{aligned}
\end{equation}
Here $P_{\mathfrak n\mathfrak n}$ is the orthogonal compression of $P$ to $\mathfrak n$. To see \eqref{formula7}, recall that $P=M_\mu-B_{\mathfrak g}^{\sharp}/2$ on $\mathfrak m$ \cite{LaLa2014,BoLa2018}. For an orthonormal basis $(e_a)$ of $\mathfrak m$ and $Z\in\mathfrak m$,
\begin{equation*}
 \langle M_\mu Z,Z\rangle
 =-\tfrac12\sum_a\|[Z,e_a]_{\mathfrak m}\|^2
   +\tfrac14\sum_{a,b}\langle[e_a,e_b]_{\mathfrak m},Z\rangle^2 .
\end{equation*}
Choose $(e_a)$ to consist of the horizontal lifts $\widehat X_i$ and an orthonormal basis of $\mathfrak n$. For $Z\in\mathfrak n$, the terms involving $\theta_i$ have sum
\begin{equation*}
 \tfrac12\sum_i\big(\|\theta_i^*Z\|^2-\|\theta_i Z\|^2\big)
 =\tfrac12\sum_i\langle[\theta_i,\theta_i^*]Z,Z\rangle .
\end{equation*}
The two horizontal inputs in the positive term contribute $\tfrac14\sum_{i,j}\langle\Omega_{ij},Z\rangle^2$. The remaining terms give $\Ric_\nu(Z,Z)$.

For the horizontal component, we first compare the two Killing forms. Taking the trace of $\ad_{\widehat X}\ad_{\widehat Y}$ on the ideal $\mathfrak n$ and on the quotient $\mathfrak q$, we obtain
\begin{equation*}
 F(X,Y)=B_{\mathfrak g}(\widehat X,\widehat Y)
       =B_{\mathfrak q}(X,Y)+\tr(\theta_X\theta_Y).
\end{equation*}
Since $\mathfrak q$ is unimodular, the terms on the quotient give $\Ric_q(X,X)$. The additional terms are
\begin{equation*}
 -\tfrac12\sum_i\|\Omega(X,X_i)\|^2
 -\tfrac12\big(\|\theta_X\|^2+\tr(\theta_X^2)\big).
\end{equation*}
The last summand equals $-\|\Sym\theta_X\|^2$, proving \eqref{formula7}.

We shall also use the trace form of the formula for $M_\mu$. Write $\mu_{\mathfrak m}$ for the tangent component of $\mu$ on $\mathfrak m\times\mathfrak m$. For any symmetric endomorphism $E$ of $\mathfrak m$,
\begin{equation*}
 4\tr(M_\mu E)=\langle\pi(E)\mu_{\mathfrak m},\mu_{\mathfrak m}\rangle,\qquad
 \pi(E)\lambda=E\lambda-\lambda(E\,\cdot,\cdot)-\lambda(\cdot,E\,\cdot).
\end{equation*}

We choose a weight on $\mathfrak n$ for which the terms in the trace formula are nonnegative. Suppose first that $\nu\ne0$. Fix a reference inner product and a basis adapted to the stratum of $\nu$ with symmetric weight $\beta$ normalized by $\tr\beta=-1$ \cite[Theorem~7.1]{LaLa2014}. For each eigenvalue $\lambda$ let $\mathcal F_\lambda$ be the sum of the eigenspaces with eigenvalues at least $\lambda$, and define $\mathcal F_{>\lambda}$ similarly. By \cite[Corollary~4.11]{BoLa2018}, every automorphism of $(\mathfrak n,\nu)$ preserves this filtration. The same holds for every derivation.

For the metric $g$, define $\beta_g$ to be multiplication by $\lambda$ on the orthogonal lift of $\mathcal F_\lambda/\mathcal F_{>\lambda}$. We write $\beta$ for $\beta_g$ when the metric is understood. Put
\begin{equation*}
 D|_{\mathfrak n}=\Id+\frac{\beta}{\|\beta\|^2},
 \qquad D|_{\mathfrak n^\perp\cap\mathfrak m}=0,\qquad T=\Id-D.
\end{equation*}
The restriction of $D$ to $\mathfrak n$ is positive definite. In an orthonormal eigenbasis of $D$ with eigenvalues $d_i$, we have
\begin{equation*}
 \nu_{ij}^k\ne0\ \Longrightarrow\ d_k\ge d_i+d_j,\qquad
 \tr(\beta A)=0\quad\text{for all }A\in\operatorname{Der}(\mathfrak n).
\end{equation*}
For completeness, these properties are independent of the orthogonal lifts. Let $W_a$ be the sum of the reference $D$-eigenspaces in $\mathfrak n$ with eigenvalues at least $a$. The weight inequality for the reference metric reads $[W_a,W_b]\subset W_{a+b}$. The spaces $W_a$ are fixed when the metric varies. Moreover, if $A_\lambda$ denotes the map induced by $A$ on $\mathcal F_\lambda/\mathcal F_{>\lambda}$, then $\tr(\beta_g A)=\sum_\lambda\lambda\tr A_\lambda$. Thus the trace is the same as for the reference metric.

If $\mathfrak n$ is abelian, let $D$ be the orthogonal projection onto $\mathfrak n$, including $D=0$ if $\mathfrak n=0$. In both cases $\tr D=\|D\|^2$ and $\tr T=\|T\|^2$.

Fix reference densities on $\mathfrak m_q$ and on the filtration quotients. Denote the corresponding volume densities of the quotient metrics by $v_q(g)$ and $v_\lambda(g)$, respectively. We define
\begin{equation*}
 v_T(g)=v_q(g)\prod_\lambda v_\lambda(g)^{1-d_\lambda},\qquad
 \mathcal D(g)=\tr(PD)+2\|P+T/2\|^2,
\end{equation*}
where $d_\lambda=1+\lambda/\|\beta\|^2$. For abelian $\mathfrak n$ we set $v_T=v_q$.

We need a lower bound for $v_T/v_q$. If $\nu\ne0$, choose an isometry $p$ from $(\mathfrak n,g|_{\mathfrak n})$ to the reference metric such that $p$ belongs to the identity component of the group preserving the filtration. This can be done by choosing positive isometries on the successive quotients and lifting orthogonally. Set $\nu_g=p\cdot\nu$, where $(p\cdot\nu)(Y,Z)=p\nu(p^{-1}Y,p^{-1}Z)$. Let $p_\lambda$ be the induced map on the $\lambda$-quotient. Since $v_\lambda(g)$ is a fixed multiple of $|\det p_\lambda|$, along a path of such maps we have
\begin{equation*}
 \frac{d}{ds}\log\frac{v_T}{v_q}
 =\sum_\lambda(1-d_\lambda)\tr(p_\lambda'p_\lambda^{-1})
 =-\frac{\tr(\beta p'p^{-1})}{\|\beta\|^2},
\end{equation*}
where $\beta$ is taken in the reference metric. By \cite[Lemmas~7.6 and~7.7]{BoLa2018} applied to the nilpotent Lie group, we obtain
\begin{equation*}
 \frac{v_T(g)}{v_q(g)}=c\,v_\beta(\nu_g)^{1/\|\beta\|^2},
 \qquad v_\beta(\nu_g)\|\nu_g\|\ge c_\nu>0.
\end{equation*}
Thus a bound on $\|\nu_g\|$ gives a positive lower bound for $v_T/v_q$. The following identity explains the choice of $T$ and $\mathcal D$.

\begin{proposition}\label{prop31}
Along an invariant Ricci flow, put $v_T=v_T(g(t)/t)$ and $R=\operatorname{scal}(g(t))$. With $P,D,T,h$ computed using $g(t)$, we have
\begin{equation}\label{formula8}
 -\frac{d}{d\log t}\bigl(\log v_T-t(R+|h|^2)\bigr)
 = t\tr(PD)+2\|tP+T/2\|^2,\qquad \tr(PD)\ge0.
\end{equation}
The right-hand side of \eqref{formula8} is $\mathcal D(g(t)/t)$. If $t|\Ric|\le K$, then $t|h|^2$, $t\|P\|$, $t\|\Omega\|^2$ and $t\|\nu\|^2$ are bounded in terms of $K$ and the fixed presentation.
\end{proposition}

\begin{proof}
Since the nilpotent ideal is Killing-null, the moment formula gives
\begin{equation}\label{formula9}
 4\tr(PD)=\sum_{i,j,k}(d_k-d_i-d_j)|(\mu_{\mathfrak m})_{ij}^k|^2 .
\end{equation}
For two vertical inputs the coefficient is nonnegative whenever the corresponding bracket coefficient is nonzero. For one horizontal and one vertical input this follows from invariance of the filtration under $\theta_i$. For two horizontal inputs the coefficient is the output weight. In particular, if $\mathfrak n\ne0$ and $d_{\min}$ is the least eigenvalue of $D|_{\mathfrak n}$, then
\begin{equation*}
 d_{\min}\|\Omega\|^2\le 4\tr(PD).
\end{equation*}

Put $A=\ad_h|_{\mathfrak m}$. Since $\pi(A)\mu_{\mathfrak m}=0$ and the skew part of $A$ acts skew-adjointly on tensors, we have $\langle M_\mu,C_h\rangle=0$. By invariance of the Killing form, $\langle B_{\mathfrak g}^{\sharp},C_h\rangle=0$. Thus $\langle P,C_h\rangle=0$.

The trace character vanishes on commutators and on $\mathfrak h$. Hence $\langle[e_a,e_b]_{\mathfrak m},h\rangle=0$ and $A^*h=0$. Since $Ah=0$ and $\ad_h$ vanishes on $\mathfrak h$, we obtain
\begin{equation*}
 \Ric(h,h)=-\tfrac12\big(\|A\|^2+\tr A^2\big)=-\|C_h\|^2,\qquad
 \|\Ric^\sharp\|^2=\|P\|^2+\|C_h\|^2 .
\end{equation*}

Since the covector dual to $h$ is fixed, $(|h|^2)'=2\Ric(h,h)$. By the scalar curvature evolution we obtain
\begin{equation*}
 \frac{d}{dt}(R+|h|^2)
 =2\|\Ric^\sharp\|^2+2\Ric(h,h)=2\|P\|^2,\qquad
 R+|h|^2=\tr P .
\end{equation*}
We next compute the variation of $v_T$. For a curve of invariant metrics $g(s)$, the derivative of the orthogonal lift of a fixed quotient vector lies in the subspace being quotiented out. It is therefore perpendicular to every orthogonal lift. Differentiating the quotient densities, we get
\begin{equation*}
 \frac{d}{ds}\log v_T(g(s))=\tfrac12\tr\big(Tg^{-1}g'\big).
\end{equation*}
The trace of $\ad_h$ on $\mathfrak g/\mathfrak n$ vanishes. On $\mathfrak n$ we have $T=-\beta/\|\beta\|^2$ in the nonabelian case and $T=0$ in the abelian case. Hence $\langle C_h,T\rangle=0$. Applying the variation formula to $g(t)/t$, we obtain
\begin{equation*}
 \frac{d}{d\log t}\log v_T=-t\langle P,T\rangle-\tfrac12\tr T .
\end{equation*}
Combining the two evolution equations, we see that the left-hand side of \eqref{formula8} equals
\begin{equation*}
 2t^2\|P\|^2+t\langle P,T+\Id\rangle+\tfrac12\tr T
   =2\|tP+T/2\|^2+t\tr(PD),
\end{equation*}
where we used $\Id=T+D$ and $\tr T=\|T\|^2$. Passing from $g(t)$ to $g(t)/t$ replaces $P$ by $tP$ and leaves $D$ and $T$ unchanged.

Finally $|h|^4=(\tr C_h)^2\le(\dim\mathfrak m)\|C_h\|^2
=-(\dim\mathfrak m)\Ric(h,h)$. Thus $t|h|^2$ and $t\|C_h\|$ are bounded. By \eqref{formula9} so is $t\|\Omega\|^2$. Taking the vertical trace in \eqref{formula7} yields
$4\tr(P_{\mathfrak n\mathfrak n})=-\|\nu\|^2+\|\Omega\|^2$, which proves the last bound.
\end{proof}

Put $q(t)=g(t)/t$. Under the bound $t|\Ric|\le K$, the last assertion of Proposition~\ref{prop31} gives $t(R+|h|^2)=O(1)$. Integrating \eqref{formula8} on $[a,b]$, $0<a<b$, we obtain
\begin{equation*}
 \log\frac{v_T(q(b))}{v_T(q(a))}
 =-\int_a^b\mathcal D(q(t))\,\frac{dt}{t}+O(1).
\end{equation*}
The bound for the error depends only on $K$ and the presentation. By Proposition~\ref{prop31}, the nilpotent bracket of $q(b)$ is bounded. Hence $v_T(q(b))/v_q(q(b))$ is bounded below by a positive constant. In particular, if $\mathcal D(q(t))\ge\epsilon>0$ on $[a,b]$, then
\begin{equation*}
                  v_q(q(b))\le C v_T(q(a))(a/b)^\epsilon .
\end{equation*}
We use this estimate in Lemma~\ref{lem62}. We first determine what happens when the dissipation tends to zero.

\section{Bounded brackets and the isotropy}\label{sec4}

In this section, we determine the image of the isotropy in the quotient by the nilradical when the brackets are bounded and the dissipation tends to zero. The conclusion concerns the original presentation. To obtain it, we have to recover both the semisimple part of the quotient and the way in which the isotropy is embedded in it.

Fix a complex composition series of $\mathfrak g$-modules
\begin{equation*}
 0=F_0\subset F_1\subset\cdots\subset F_r=\mathfrak n_{\CC}
\end{equation*}
refining the lower central series. Since $\mathfrak n$ acts trivially on each lower central quotient, the action on $V_p=F_p/F_{p-1}$ factors through a representation $\rho_p$ of $\mathfrak q$. By Schur's lemma, $\mathfrak a$ acts on $V_p$ by a character. Its extension by zero on $\mathfrak s$ is
\begin{equation*}
 \chi_p(u)=\frac{\tr\rho_p(u)}{\dim_\CC V_p}.
\end{equation*}
Regard $\Xi=(\chi_p)_p$ as a real linear map from $\mathfrak q$ to $\CC^r$. Denote the spectral radius by $\rho_{\rm sp}$. For every $Y\in\mathfrak g$ with image $u\in\mathfrak q$, we have
\begin{equation}\label{formula10}
 \max_p|\chi_p(u)|\le\rho_{\rm sp}(\ad_Y|_{\mathfrak n})
 \le C\bigl(\rho_{\rm sp}(\ad_{\mathfrak q}u)+|\Xi(u)|\bigr).
\end{equation}
The first inequality follows by taking traces on the factors. Each eigenvalue of $\rho_p(u)$ is the sum of $\chi_p(u)$ and a weight evaluated on the semisimple part of the $\mathfrak s$-component of $u$. Since the roots span the dual of a Cartan subalgebra of $\mathfrak s_{\CC}$, the latter term is bounded by a constant times $\rho_{\rm sp}(\ad_{\mathfrak q}u)$. This proves the second inequality. For $r=0$ we take the maximum to be zero.

The restriction of $\Xi$ to $\mathfrak a$ is injective. Otherwise, the preimage of a central line in $\ker\Xi$ would be an ideal strictly containing $\mathfrak n$. By \eqref{formula10} each of its elements would act nilpotently on $\mathfrak n$ and hence on the ideal. This contradicts Engel's theorem and the maximality of $\mathfrak n$.

For a connected effective presentation write $\fr k$ for a maximal compactly embedded subalgebra of $\fr s$ containing $\pr_{\fr s}\fr l$. It is the compact subalgebra in a Cartan decomposition, with the compact simple factors included. Put
\begin{equation*}
 \fr a_0=\{a\in\fr a:\operatorname{Re}\chi_p(a)=0\ \text{for all }p\}.
\end{equation*}
Since $H$ is compact, $\fr l\subseteq\fr k\oplus\fr a_0$. We shall use the condition
\begin{equation}\label{formula11}
                    \fr l=\fr k\oplus\fr a_0 .
\end{equation}
It depends only on the pair. When $\fr n=0$ we have $\fr a=0$, and in the solvable case $\fr k=0$.

\begin{lemma}\label{lem41}
Suppose that $\mathcal D(g_j)\to0$ for a sequence of invariant metrics and that the full brackets in orthonormal frames with fixed isotropy data are bounded. Then \eqref{formula11} holds.
\end{lemma}
\begin{proof}
Choose orthonormal frames adapted to the vertical filtration and the horizontal space. We keep the frame of $\mathfrak h$ fixed. On each quotient choose the positive isometry to a reference metric and lift orthogonally. These maps intertwine the isotropy representations since the metrics and subspaces are $H$-invariant. The change from the given orthonormal frames is orthogonal, so the brackets remain bounded.

Pass to a convergent subsequence and denote the limiting Lie algebra by $\mathfrak g_*$. The vertical space $W$ is a nilpotent ideal since the nilpotency identity passes to the limit. Put $\mathfrak q_*=\mathfrak g_*/W$. By \eqref{formula9}, $\Omega_*=0$. Thus the horizontal space together with $\mathfrak h$ is a subalgebra and $\mathfrak g_*=\mathfrak q_*\ltimes W$.

Extend the limit $D_*$ by zero on $\mathfrak h$. Every tangent bracket coefficient with strictly positive weight difference vanishes by \eqref{formula9}. For two tangent inputs, the isotropy component of the bracket depends only on their horizontal parts. Moreover, isotropy preserves the weight spaces. Hence $D_*$ is a derivation of $\mathfrak g_*$. On the tangent space we have
\begin{equation*}
 P_*=\tfrac12(-\Id+D_*).
\end{equation*}

\medskip\noindent\textit{The nilradical in the limit.}
We show that $W$ is the entire nilradical $\mathfrak u$ of the limiting algebra. The ideal $\mathfrak u$ is Killing-null and lies in its tangent complement. Apply the weight construction to $\mathfrak u$ with the limiting metric and denote the resulting endomorphism by $E$. The trace identity \eqref{formula9} only uses the algebraic formula for $P$ and infinitesimal isotropy invariance. Both pass to the limit. Applying the identity to $\mathfrak u$, we obtain $\langle P_*,E\rangle\ge0$. Since $D_*|_{\mathfrak u}$ is a derivation, its trace pairing with the stratum weight of $\mathfrak u$ is zero when $\mathfrak u$ is nonabelian. In the abelian case $E|_{\mathfrak u}=\Id$. As $D_*$ is supported in $W\subseteq\mathfrak u$, in either case
\begin{equation*}
 \langle D_*,E\rangle=\tr D_*=\|D_*\|^2,\qquad
 \langle D_*,E\rangle\ge\tr E=\|E\|^2 .
\end{equation*}
Thus $\|D_*-E\|^2\le0$. Positivity of $E$ on $\mathfrak u$ gives $\mathfrak u=W$.

We next show that $\mathfrak q_*$ is reductive. In the quotient frames the maps $\Xi_j$ are bounded by \eqref{formula10}. Pass to a limit $\Xi_*$ and put $d=\dim\mathfrak a$. Let $\mathfrak n_b$ be the nilradical of $\mathfrak q_*$. Since $\Xi_*$ vanishes on commutators, $\mathfrak c=\mathfrak n_b\cap\ker\Xi_*$ is an ideal. For $u\in\mathfrak c$, $\ad_{\mathfrak q_*}u$ maps $\mathfrak q_*$ into $\mathfrak n_b$ and acts nilpotently there. By continuity of spectral radius, \eqref{formula10} implies that every lift of $u$ acts nilpotently on $W$. Engel's theorem now shows that the preimage of $\mathfrak c$ is nilpotent. Since $W$ is the entire nilradical, $\mathfrak c=0$.

A limit of the original central $d$-planes is contained in the center of $\mathfrak q_*$. Consequently
\begin{equation*}
 d\le\dim\mathfrak z(\mathfrak q_*)\le\dim\mathfrak n_b
 \le\operatorname{rank}\Xi_*\le d .
\end{equation*}
In particular $\mathfrak n_b=\mathfrak z(\mathfrak q_*)$. Since the commutator of the radical lies in $\mathfrak n_b$, the radical is nilpotent and hence equals the center.

\medskip\noindent\textit{Identification of the pairs.}
It remains to identify the embedded isotropy. The derived algebras $\mathfrak s_j$ and centers $\mathfrak a_j$ converge to $\mathfrak s_*$ and $\mathfrak a_*$ since the ranks of the bracket and adjoint maps are constant. Identify the derived planes by $H$-equivariant orthogonal projections. Semisimple rigidity \cite{NiRi1967} gives isomorphisms $F_j^s\colon\mathfrak s_*\to\mathfrak s_j$ tending to the identity. We may take them to be $H$-equivariant. Indeed, the local orbit map obtained by exponentiating an $H$-invariant complement to the derivations has a unique local inverse. This inverse is $H$-equivariant.

On the centers put $F_j^a=(\Xi_j|_{\mathfrak a_j})^{-1}\Xi_*|_{\mathfrak a_*}$. All $\Xi_j$ have the same image and $\Xi_*$ has rank $d$ on $\mathfrak a_*$. Hence $F_j^a$ is well defined.

For $Z\in\mathfrak l$, write $Z=Z_*^s+Z_*^a=Z_j^s+Z_j^a$ in the respective decompositions. Since the isotropy action is fixed, for $Y\in\mathfrak s_*$ we have
\begin{equation*}
 [F_j^s Z_*^s-Z_j^s,F_j^sY]_j
 =F_j^s[Z,Y]_*-[Z,F_j^sY]_j=0 .
\end{equation*}
The center of $\mathfrak s_j$ is zero, so $F_j^s Z_*^s=Z_j^s$. The frames fix $\mathfrak l$ pointwise. Thus $\Xi_j(Z)=\Xi_*(Z)$ for every $j$. Since the characters vanish on the derived algebra, $F_j^a Z_*^a=Z_j^a$. It follows that $F_j^s\oplus F_j^a$ identifies the two Lie algebras and fixes $\mathfrak l$ pointwise.

Let $N$ be the connected subgroup of $G$ with Lie algebra $\mathfrak n$. It is closed, since its closure is connected and normal and satisfies the same nilpotent commutator identity. Let $L$ be the image of $H$ in $G/N$. The group $L$ is compact.

Let $B_*$ and $N_*$ be the simply connected Lie groups with Lie algebras $\mathfrak q_*$ and $W$. The isomorphism of pairs induces a covering homomorphism $p\colon B_*\to G/N$ taking the isotropy algebra onto $\operatorname{Lie}(L)$. Thus the connected subgroup $L_*$ with Lie algebra $\mathfrak l$ is the identity component of $p^{-1}(L)$ and is closed. The map $B_*/L_*\to(G/N)/L$ is a covering with discrete fiber $p^{-1}(L)/L_*$. Since $B_*$ is simply connected and $L_*$ is connected, this is the universal covering.

The action of $\mathfrak q_*$ on $W$ integrates to an action of $B_*$ on $N_*$. Consequently
\begin{equation*}
 X_*=(B_*\ltimes N_*)/L_*\simeq (B_*/L_*)\times N_*
\end{equation*}
as manifolds. In particular $X_*$ is simply connected. The splitting $\fr q_*=\fr s_*\oplus\fr a_*$ is identified below with the fixed one by the isomorphism of pairs, including the character map.

In the limit put
$\mathcal C=\tfrac12\sum_i[\theta_i,\theta_i^*]$
on $W$. Here $\theta_i$ denotes the limiting horizontal action. Since $D_*$ is a derivation, $[D_*|_W,\theta_i]=0$. Thus $\tr(D_*|_W\mathcal C)=0$. The nilpotent moment formula gives
\begin{equation*}
 \ip{\Ric_\nu^\sharp}{\mathcal C}
 =\tfrac18\sum_i\|\pi(\theta_i^*)\nu\|^2\ge0 .
\end{equation*}
Taking the inner product of the vertical equation in \eqref{formula7} with $\mathcal C$ yields $\mathcal C=0$, since $\Omega=0$ and $P_*=(-\Id+D_*)/2$. Take limits of the complex invariant flags used above. The trace of $2\mathcal C$ on any member of the flag is the sum of the squared norms of the off-diagonal blocks mapping its orthogonal complement into it. Thus each $\theta_i$ is block diagonal in the orthogonal splitting of this flag. Isotropy also preserves the splitting. On each subquotient the center of $\fr q_*$ acts by the scalar $\chi_{p,*}$, since the central planes converge and their actions on these quotients are scalar before taking the limit.

For $a\in\fr a_0$ write $a=u+x$ according to $\fr l\oplus\fr m_q$ in the limiting pair, using the isomorphism above. Then $u$ and $x$ centralize $\fr l$. The action of $a$ on $W$ is skew, so the same holds for $x$ after subtracting the isotropy action. Also $\ad_{\fr q_*}x=-\ad_{\fr q_*}u$ is skew on $\fr m_q$. The negative bracket contraction in $\Ric_q(x,x)$ cancels the Killing term and the remaining contraction is nonnegative. Formula~\eqref{formula7} now gives
\begin{equation*}
 -|x|^2/2=\ip{P_*\widehat x}{\widehat x}=\Ric_q(x,x)\ge0.
\end{equation*}
It follows that $\fr a_0\subseteq\fr l$ and $\fr l=\fr l_s\oplus\fr a_0$ with $\fr l_s\subseteq\fr k$.

\medskip\noindent\textit{The compact part of the semisimple algebra.}
We next prove $\fr l_s=\fr k$. The limit inner product defines an invariant metric on $X_*$ since the connected isotropy acts by skew operators infinitesimally. Its Ricci endomorphism satisfies
\begin{equation*}
 \Ric^\sharp=-\tfrac12\Id+\Sym\big((D_*/2-\ad_{h_*})|_{\fr m_*}\big).
\end{equation*}
The derivation inside the parentheses annihilates isotropy and preserves the tangent complement. It integrates on the simply connected group and preserves the connected isotropy. Thus $X_*$ is an expanding homogeneous Ricci soliton. By \cite[Corollary~B]{BoLa2023}, it is isometric to a simply connected solvsoliton and is contractible.

We need linearity of its isometry group, including the case of an extra Euclidean factor. If the space is flat, it is Euclidean and the assertion is immediate. Otherwise choose a nonflat solvsoliton Lie algebra $\fr d$ for $X_*$. This algebra is of real type by \cite[Remark~2.2]{BoLa2019}. The modified Ricci operator $P$ preserves its center $\fr z$ by \cite[Proposition~4.4]{BoLa2019}, after scaling and a change of orthonormal basis. For $Z\in\fr z$ it has image in $[\fr d,\fr d]$ and
\begin{equation*}
 4\ip{PZ}{Z}=\sum_{i,j}\ip{[e_i,e_j]}{Z}^2 .
\end{equation*}
Consequently $\fr z=\fr e\oplus P(\fr z)$ orthogonally, where $\fr e=\fr z\cap [\fr d,\fr d]^\perp$. The orthogonal complement $\fr d_1=\fr e^\perp$ is an ideal, its center is contained in $[\fr d_1,\fr d_1]$, and every adjoint with imaginary spectrum is nilpotent by restriction from the direct sum. The simply connected group of $\fr d_1$ has linear isometry group by \cite[Theorem~1.8]{Ja2015}. In that theorem the two conditions are called admissibility and almost complete solvability. By the de Rham decomposition the isometry group of the factor without Euclidean directions embeds into this linear group, even if $\fr d_1$ has a further metric Euclidean factor. Restoring all Euclidean directions preserves linearity.

Write $B_*=S_{\rm sc}\times\fr a$ with $S_{\rm sc}$ simply connected semisimple. Then $L_*=L_s\times\fr a_0$ with $L_s$ connected and closed. The action of $S_{\rm sc}$ on $X_*$ is a linear representation after embedding the isometry group into a general linear group. It therefore kills a finite-index subgroup $\Gamma$ of $Z(S_{\rm sc})$. Indeed a finite-dimensional representation of the complexified semisimple algebra integrates to the simply connected complex semisimple group, whose center is finite. The image there of $Z(S_{\rm sc})$ centralizes the full complexified algebra. In particular $\Gamma\subseteq L_s$.

Let $K_{\rm sc}$ be the connected subgroup of $S_{\rm sc}$ with algebra $\fr k$. It is the preimage of the maximal compact subgroup of the adjoint group, by the global Cartan decomposition. Thus $K_{\rm sc}/\Gamma$ is compact and $L_s\subseteq K_{\rm sc}$. The same decomposition and the product description of $X_*$ show that $K_{\rm sc}/L_s$ is a deformation retract of $X_*$. This compact manifold is contractible. Its top homology with coefficients in $\mathbb Z/2$ shows that it is a point. This proves \eqref{formula11}.
\end{proof}

\section{Periodic derivations and a lower bound for the dissipation}\label{sec5}

In this section, we consider the case in which the brackets of the rescaled metrics are unbounded. We first obtain a periodic derivation which is almost skew-adjoint. We then prove that failure of \eqref{formula11} gives a uniform positive lower bound for the dissipation. The accuracy of the first estimate will be important in Section~\ref{sec6}.

Write $E=\mathfrak m=\mathfrak h^{\perp_{B_{\mathfrak g}}}$ and fix an $H$-invariant inner product on $\mathfrak h$. We use $H$-equivariant orthonormal frames on $E$, so brackets with one isotropy input are fixed. Let $\mu_E$ and $\mu_{\mathfrak h}$ be the components of $\mu|_{\Lambda^2 E}$ and put
\begin{equation*}
 b(\mu)=\big(\|\mu_E\|^4+\|\mu_{\mathfrak h}\|^2\big)^{1/4}.
\end{equation*}
Multiplying the tangent metric by $b^2$ replaces these components by $\mu_E/b$ and $\mu_{\mathfrak h}/b^2$. For $b>0$ we call an orthonormal frame for this metric and the fixed isotropy metric a normalized frame.

For a flow satisfying $t|\Rm|\le C$, the bracket scale for $g(t)/t$ is $\sqrt t\,b$, whereas the curvature norm for $b^2g(t)$ is at most $C/(tb^2)$. Thus a large bracket in the first metric gives small curvature in the second. We shall need two derivations of the original bracket. The first retains the eigenvalues of a rotation of the flat limit and will be used in Proposition~\ref{prop52}. The second generates a circle and will be used in Section~\ref{sec6}.

\begin{lemma}\label{lem51}
Let $g_j(s)$ be invariant Ricci flows with $|\Rm|\le C/s$ on $[t_j/2,t_j]$. Let $b_j$ be the bracket scale at $t_j$ and suppose that $M_j=t_jb_j^2\to\infty$. After passing to a subsequence, we can choose normalized endpoint frames in which the brackets $\mu_j$ converge to a flat bracket $\mu_*$ and the following assertions hold.

There is an $X\in E^H$ such that $A_*=\ad_{\mu_*}X$ is skew and $A_*\notin\ad_{\mu_*}\mathfrak h$. Let $i\omega_r$ be its distinct eigenvalues and $\Pi_{jr}$ the spectral projections of $\ad_{\mu_j}X$ onto the corresponding clusters. Then
\begin{equation*}
 L_j=\sum_r i\omega_r\Pi_{jr},\qquad
 \|L_j-A_*\|\le C_1e^{-c\sqrt{M_j}}.
\end{equation*}
The operators $L_j$ are real derivations. There are also real derivations $D_j$ with $\exp(2\pi D_j)=\Id$ and spectra in a fixed finite subset of $i\mathbb Z$ such that
\begin{equation*}
 \|D_j\|\le C_2,\qquad
 \operatorname{dist}(D_j,\ad_{\mu_j}\mathfrak h)\ge c_2,\qquad
 \|\Sym D_j\|\le C_2 e^{-c\sqrt{M_j}} .
\end{equation*}
Both derivations annihilate $\mathfrak h$ and preserve $E$.
\end{lemma}

\begin{proof}
We keep the scale at the right endpoint fixed and consider the Ricci flows
\begin{equation*}
 \widetilde g_j(\tau)=b_j^2g_j(t_j+\tau/b_j^2),
 \qquad -\sqrt{M_j}\le\tau\le0.
\end{equation*}
For large $j$ the corresponding times belong to $[t_j/2,t_j]$. Hence $|\Rm(\widetilde g_j)|\le 2C/M_j$. Evolve the tangent frames by $\partial_\tau e=\Ric^\sharp e$ and keep the isotropy frame fixed. Write $e(\tau)=e(0)C_j(\tau)$ and let $R_j(\tau)$ be the matrix of the Ricci endomorphism in the frame $e(\tau)$. Then $C_j'=C_jR_j$, $C_j(0)=\Id$ and $\|R_j\|\le C_0/M_j$ for a uniform constant $C_0$. Since the interval has length $\sqrt{M_j}$, Gronwall's inequality gives
\begin{equation*}
 \max\{\|C_j-\Id\|,\|C_j^{-1}-\Id\|\}
 \le \exp(C_0/\sqrt{M_j})-1=O(M_j^{-1/2}).
\end{equation*}
Since the endpoint brackets have scale one, they are bounded. By multilinearity the brackets along the interval differ from the endpoint brackets by $O(M_j^{-1/2})$. Passing to a subsequence, we obtain uniform convergence to a Lie bracket $\mu_*$ with $b(\mu_*)=1$. The homogeneous curvature formula gives $\Rm_{\mu_*}=0$.

\medskip\noindent\textit{The flat bracket.}
We first describe the flat limit. For trivial isotropy the decomposition below is due to Milnor \cite[Theorem~1.5]{Mi1976}. We also need to locate the isotropy algebra in the rotation algebra.

For $Y\in E$ let $R_Y$ be the skew operator given by the Koszul formula for $\mu_*$ and for $Y\in\mathfrak h$ put $R_Y=\ad_Y|_E$. Torsion freeness and flatness give
\begin{equation*}
 [Y,Z]_E=R_Y Z_E-R_ZY_E,\qquad [R_Y,R_Z]=R_{[Y,Z]}.
\end{equation*}
Thus $Y\mapsto(R_Y,Y_E)$ is a homomorphism into $\mathfrak{so}(E)\ltimes E$. The kernel lies in $\mathfrak h$ and is zero since the infinitesimal isotropy representation is fixed and faithful. The orbit of $0$ under the connected group is open in $E$. With the induced Euclidean metric this orbit is homogeneous, hence complete. It is therefore all of $E$.

Let $W$ be the ideal of pure translations, identified with its space of translation vectors, and let $\mathfrak r$ be the rotation image. The action on $E/W$ is transitive and factors at the Lie algebra level through $\mathfrak r$. The compact semisimple algebra $[\mathfrak r,\mathfrak r]$ integrates to a compact normal group of affine isometries. It has a fixed point and by normality fixes every point. The remaining transitive action is abelian. Each of its elements has constant displacement and is therefore a translation. It follows that every $R_Y$ vanishes on $W^\perp$.

On the ideal $W$ and on the quotient $\mathfrak r$, respectively, the adjoint traces give
\begin{equation*}
 B_*(Y,Z)=\tr_W(R_YR_Z)+B_{\mathfrak r}(R_Y,R_Z).
\end{equation*}
The right-hand side is negative definite on the rotation image, since the rotations vanish on $W^\perp$. Thus $\ker B_*=W$. As $B_*(E,\mathfrak h)=0$ and $B_*|_{\mathfrak h}$ is negative definite, the pure translation ideal lies in $E$ also in the Lie algebra.

The map $R_Y\mapsto\operatorname{pr}_{W^\perp}Y_E$ is well defined and kills commutators. Its kernel is $R(\mathfrak h)$, as is seen by subtracting a pure translation when $Y_E\in W$. Thus $[\mathfrak r,\mathfrak r]\subset R(\mathfrak h)$. The negative of the trace form above is an invariant inner product on $\mathfrak r$. Since $R(E)$ is perpendicular to $R(\mathfrak h)$, it is contained in the center of $\mathfrak r$. The commutator formula in $\mathfrak{so}(E)\ltimes E$ now gives
\begin{equation*}
 E=\mathfrak d\ltimes W,\qquad \mathfrak d=W^\perp\subset E^H,\qquad
 [Z,v]=R_Zv\quad(Z\in\mathfrak d,\ v\in W),
\end{equation*}
where both summands are abelian. Since $b(\mu_*)=1$, there is an $X\in\mathfrak d$ with $R_X\ne0$. Its adjoint is skew and lies outside $\ad_{\mu_*}\mathfrak h$ by Killing orthogonality.

Set $A_*=\ad_{\mu_*}X$ and let $\mathcal T$ be the closure of $\exp(\mathbb R A_*)$ in $\mathrm O(E)^H$, acting trivially on $\mathfrak h$. This torus fixes both $X$ and $\mu_*$. On any tensor space let $P_{\mathcal T}$ denote averaging over $\mathcal T$. The infinitesimal action of $A_*$ is invertible on $\ker P_{\mathcal T}$ because its kernel is exactly the fixed space of $\mathcal T$. We call $\ker P_{\mathcal T}$ the moving subspace.

\medskip\noindent\textit{An orthogonal slice.}
The convergence obtained so far gives no rate. To estimate the component of the bracket in $\ker P_{\mathcal T}$, we first remove the freedom to rotate the frames. In the affine space of $H$-equivariant brackets with fixed isotropy inputs, put
\begin{equation*}
 \mathcal O=\mathrm O(E)^H\cdot\mu_*,\qquad
 N=(T_{\mu_*}\mathcal O)^\perp .
\end{equation*}
Let $p_N$ denote orthogonal projection onto $N$. The bracket $u$ in the evolving frames satisfies the bracket flow equation \cite[Theorem~3.3]{La2013}
\begin{equation*}
 \dot u=F_0(u),\qquad F_0(u)=-\pi(\Ric_u^\sharp)u ,
\end{equation*}
where $\Ric_u^\sharp$ is extended by zero on $\mathfrak h$. The sign follows by differentiating $e^{-1}\mu(e\,\cdot,e\,\cdot)$ with $\dot e=\Ric^\sharp e$. The homogeneous Ricci formula extends $F_0$ smoothly to the ambient affine space.

On the slice $\mu_*+N$ choose a skew operator $K(w)$ commuting with $H$ so that
\begin{equation*}
 F(w)=F_0(w)-\pi(K(w))w\in N .
\end{equation*}
Indeed, on an invariant complement of the stabilizer algebra the map $K\mapsto(\Id-p_N)\pi(K)w$ is invertible at $\mu_*$ and hence nearby. This choice gives a smooth $\mathcal T$-equivariant field. Since $F_0(\mu_*)=0$, we have $K(\mu_*)=0$ and
\begin{equation*}
 DF_{\mu_*}=p_N(DF_0)_{\mu_*}|_N .
\end{equation*}
We explain why the flow of $F$ gives the required frames. At the left endpoint choose $k\in\mathrm O(E)^H$ so that $k\cdot u$ lies in the slice near $\mu_*$. This is possible by the tubular neighborhood theorem. Starting with $w=k\cdot u$, solve $\dot w=F(w)$ and $\dot k k^{-1}=-K(w)$. By equivariance of $F_0$ and uniqueness, $w=k\cdot u$ throughout the common interval, as in \cite[Proposition~3.1]{BoLa2018}. In the tubular neighborhood,
\begin{equation*}
 \|w-\mu_*\|=\operatorname{dist}(w,\mathcal O)
 =\operatorname{dist}(u,\mathcal O)\le\|u-\mu_*\|.
\end{equation*}
Thus $w$ remains in the slice chart on the whole interval and converges uniformly to $\mu_*$. We denote its value at $\tau=0$ by $\mu_j$.

\medskip\noindent\textit{The linearized equations.}
We claim that $DF_{\mu_*}$ is strictly negative in a suitable inner product on the moving part $\mathcal K$ of the common kernel in $N$ of the linearized Jacobi and mixed Killing equations. Here the mixed Killing equation is $B_w(E,\mathfrak h)=0$.

Let $\eta\in\mathcal K$. The linearized Jacobi identity is $d\eta=0$ for the adjoint Chevalley--Eilenberg differential. We work with relative cochains, namely $H$-equivariant maps vanishing when one input belongs to $\mathfrak h$. Since $[X,\mathfrak h]=0$, contraction with $X$ preserves these cochains. The Lie derivative $L_X$ commutes with $d$ and is invertible on the moving subspace. Cartan's formula gives
\begin{equation*}
 \eta=d\iota_X L_X^{-1}\eta=\pi(B_1)\mu_*,
 \qquad B_1=-\iota_X L_X^{-1}\eta .
\end{equation*}
In particular $B_1|_{\mathfrak h}=0$. Differentiating the mixed Killing equation along $\exp(rB_1)\cdot\mu_*$ gives $B_*(B_1Y,Z)=0$ for $Y\in E$, $Z\in\mathfrak h$. Thus $B_1(E)\subset E$. Its skew part gives a vector tangent to $\mathcal O$. It follows that
\begin{equation*}
 q_*\colon \Sym(E)^H\cap\ker P_{\mathcal T}\longrightarrow\mathcal K,
 \qquad q_*(S)=p_N\pi(S)\mu_*
\end{equation*}
is onto. It maps into $\mathcal K$ since changes of frame on $E$ commuting with $H$ preserve both constraints.

We now compute the differential on these variations. With our sign convention for the Laplacian, the first variation formula \cite[Theorem~1.174(d)]{Be1987} reads
\begin{equation*}
 D_g(-2\Ric)k=\Delta_L k+\mathcal L_{\mathcal B_g k}g,\qquad
 \mathcal B_g k=\big(\tfrac12 d\tr_g k-\operatorname{div}_g k\big)^\sharp ,
\end{equation*}
where $(\operatorname{div}_g k)_j=\nabla^i k_{ij}$ and the rough Laplacian is $\tr_g\nabla^2$. Since $\mathfrak g_*=\mathfrak h\ltimes E$, the Ricci tensor of an $H$-invariant metric on $E$ can be computed on the Lie group with Lie algebra $E$. The curve $\exp(rS)\cdot\mu_*$ corresponds to the inner products $g_r(Y,Z)=\langle\exp(rS)Y,\exp(rS)Z\rangle$, with variation $2S$ at $r=0$. As the initial Ricci tensor is zero, differentiating the frame and raising an index give no extra terms.

Put $V=\mathcal B_g(2S)$ and $B=\ad_V|_E$. Since $V$ is left invariant and $H$-fixed, $\mathcal L_Vg$ corresponds to $-2\Sym B$. At the flat metric $\Delta_L$ is the rough Laplacian $\Delta$. Differentiating the bracket field, we obtain
\begin{equation*}
 (DF_0)_{\mu_*}\big(\pi(S)\mu_*\big)
     =\pi(\Delta S-\Sym B)\mu_* .
\end{equation*}
The inner derivation $\ad_V$ vanishes on $\mathfrak h$. Hence $\pi(B)\mu_*=0$ when $B$ is extended by zero on $\mathfrak h$. Its skew part gives a tangent vector to $\mathcal O$, so $p_N\pi(\Sym B)\mu_*=0$.

By the Koszul formula, $\nabla_Z=R_Z$ for $Z\in\mathfrak d$ and $\nabla_v=0$ for $v\in W$ on left invariant vector fields. Thus $\nabla_Z S=[R_Z,S]$ and $\nabla_ZZ=\nabla_vv=0$. Since $F_0$ vanishes on $\mathcal O$, $(DF_0)_{\mu_*}$ vanishes on $T_{\mu_*}\mathcal O$. Projecting the preceding identity onto $N$, we obtain, for an orthonormal basis $(Z_\alpha)$ of $\mathfrak d$,
\begin{equation*}
 DF_{\mu_*}q_*(S)=q_*(\Delta S),\qquad
 \Delta S=\sum_\alpha [R_{Z_\alpha},[R_{Z_\alpha},S]] .
\end{equation*}
In particular $\ker q_*$ is invariant under $\Delta$. The latter is self-adjoint and
\begin{equation*}
 -\langle\Delta S,S\rangle=\sum_\alpha\|[R_{Z_\alpha},S]\|^2 .
\end{equation*}
If the right-hand side vanishes, then $S$ commutes with $R_X=A_*|_E$ and is fixed by $\mathcal T$. Since $P_{\mathcal T}S=0$, we have $S=0$. Transporting the inner product on $(\ker q_*)^\perp$ by $q_*$ proves the claim.

Let $w$ be the bracket along the trajectory in the slice, $w^0=P_{\mathcal T}w$ and $v=w-w^0$. Write $\Phi$ for the pair of constraints. We have $\Phi(w)=0$, whereas $\Phi(w^0)$ is fixed by $\mathcal T$. Subtracting and taking the moving part, we get $\|D\Phi_{\mu_*}v\|\le C\|w-\mu_*\|\|v\|$ since $\Phi$ is quadratic. On the moving slice the kernel of $D\Phi_{\mu_*}$ is $\mathcal K$. Hence
\begin{equation*}
 \operatorname{dist}(v,\mathcal K)\le C\|w-\mu_*\|\|v\|.
\end{equation*}
If $\mathcal K=0$, the preceding estimate gives $v=0$ for all large $j$. We may therefore assume that $\mathcal K\ne0$. By equivariance, $\dot v=DF_{\mu_*}v+O(\|w-\mu_*\|\|v\|)$. Extend the inner product on $\mathcal K$ to the moving slice. Write $v=v_1+v_2$ with $v_1\in\mathcal K$ and $v_2\perp\mathcal K$. By the preceding estimate, $\|v_2\|=o(\|v\|)$ uniformly. It follows from the claim that for some $c_0>0$ and all large $j$,
\begin{equation*}
 \frac{d}{d\tau}\|v\|^2
 =2\langle DF_{\mu_*}v_1,v_1\rangle+o(\|v\|^2)
 \le-c_0\|v\|^2 .
\end{equation*}
Integrating from $-\sqrt{M_j}$ to $0$ gives $\|\mu_j-P_{\mathcal T}\mu_j\|\le C e^{-c\sqrt{M_j}}$.

\medskip\noindent\textit{From a small error to exact derivations.}
To recover derivations, take small disjoint disks about the $i\omega_r$, paired by conjugation, and let $\Pi_r(w)$ be the Riesz projections of $\ad^w_X$. Choose the disks so that a sum of two disks can meet a third only when the centers satisfy the corresponding additive relation. Assign real labels $\lambda_r$ to the $\omega_r$ satisfying $\lambda_r=0$ if $\omega_r=0$, $\lambda_s=-\lambda_r$ if $\omega_s=-\omega_r$, and the same additive relations. Then
\begin{equation*}
 K_\lambda(w)=\sum_r i\lambda_r\Pi_r(w)
\end{equation*}
is real by conjugation symmetry. To check the derivation identity, let $A=\ad_X^w$ for a nearby Lie bracket $w$. For generalized eigenvectors $Y,Z$ with eigenvalues $\alpha,\beta$, respectively,
\begin{equation*}
 (A-(\alpha+\beta)\Id)[Y,Z]_w
  =[(A-\alpha\Id)Y,Z]_w+[Y,(A-\beta\Id)Z]_w .
\end{equation*}
Iterating, we see that $[Y,Z]_w$ belongs to the generalized eigenspace for $\alpha+\beta$ or is zero. The choice of the disks and the additive relations on the labels now give the derivation identity for $K_\lambda(w)$. Since $X$ is fixed by $H$, $A$ vanishes on $\mathfrak h$, and so does $K_\lambda(w)$. Along the trajectory $A$ preserves $E=\mathfrak h^{\perp_{B_w}}$ by invariance of $B_w$. The same holds for its spectral projections.

The average $w^0$ need not be a Lie bracket. We use only the linear map $\ad_X^{w^0}\colon Y\mapsto w^0(X,Y)$. Since $\mathcal T$ fixes both $w^0$ and $X$, $\ad_X^{w^0}$ preserves each eigenspace of $A_*$. By continuity its spectrum on that space lies in the disk about the original eigenvalue. Hence $\Pi_r(w^0)=\Pi_r(\mu_*)$. Smooth dependence of the projections gives
\begin{equation*}
 \|K_\lambda(\mu_j)-K_\lambda(\mu_*)\|
 \le C_\lambda\|\mu_j-P_{\mathcal T}\mu_j\|
 \le C'_\lambda e^{-c\sqrt{M_j}} .
\end{equation*}
Taking $\lambda_r=\omega_r$ gives $L_j$. For $D_j$, approximate the $\omega_r$ by rational labels in the subspace defined by the finitely many additive and conjugacy relations and the zero label. This subspace is defined over $\mathbb Q$. Choose the approximation close enough that $K_\lambda(\mu_*)$ remains outside $\ad_{\mu_*}\mathfrak h$, and multiply the labels by a common denominator. The resulting $K_\lambda(\mu_*)$ is skew and separated from isotropy. The projections are pairwise disjoint and sum to the identity, so the integral labels give $\exp(2\pi D_j)=\Id$ for $D_j=K_\lambda(\mu_j)$. Since the isotropy adjoints are fixed in the chosen frames, the remaining estimates follow.
\end{proof}

\medskip\noindent\textit{A lower bound for the dissipation.}

We can now show that the dissipation in \eqref{formula8} has a positive lower bound on a fixed homogeneous presentation which fails \eqref{formula11}.

\begin{proposition}\label{prop52}
Let $G/H$ be a fixed effective presentation with $G$ connected and $H$ compact and connected. Suppose that \eqref{formula11} fails. For every $K<\infty$ there is an $\epsilon>0$ such that every invariant Ricci flow satisfying $|\Rm(g(s))|\le K/s$ on $[t/2,t]$ satisfies
\begin{equation*}
 \mathcal D(g(t)/t)\ge\epsilon .
\end{equation*}
\end{proposition}

\begin{proof}
Suppose that $\mathcal D(g_j(t_j)/t_j)\to0$ for a sequence of such flows. Unless otherwise stated, we use the metrics $g_j(t_j)/t_j$. Put $w=\tr(PD)$ and $\mathcal E=P+T/2$. Then $w\to0$ and $\|\mathcal E\|\to0$. By \eqref{formula9}, $\|\Omega\|\to0$. Since $D$ vanishes on horizontal vectors,
\begin{equation}\label{formula12}
  \langle PZ,Z\rangle=-\tfrac12+o(1)
  \qquad\text{uniformly for horizontal unit vectors } Z.
\end{equation}
We shall find a horizontal unit vector for which the left-hand side of \eqref{formula12} is bounded below by $-o(1)$. We first reduce the calculation to the action on $\mathfrak q$ and on the factors $V_p$ of Section~\ref{sec4}. We equip these factors with the Hermitian quotient metrics.

For a $q$-orthonormal basis $(e_i)$ of $\mathfrak m_q$ put $\theta_i=\theta_{e_i}$ and
\begin{equation*}
 \mathcal C=\tfrac12\sum_i[\theta_i,\theta_i^*],
 \qquad P_\Omega=\tfrac14\sum_{i,j}\Omega_{ij}\otimes\Omega_{ij}^{\flat}.
\end{equation*}
By \eqref{formula7}, $P_{\mathfrak n\mathfrak n}=\Ric_\nu^\sharp+\mathcal C+P_\Omega$. We claim that $\mathcal C\to0$. Since $\tr \mathcal C=0$,
\begin{equation*}
 \langle P_{\mathfrak n\mathfrak n},\mathcal C\rangle
       =\tfrac12\langle D,\mathcal C\rangle+\langle \mathcal E_{\mathfrak n\mathfrak n},\mathcal C\rangle.
\end{equation*}
Let $d_p$ denote the weights in the orthogonal splitting of the weight filtration. Each $\theta_i$ preserves this filtration. The terms with one vertical and one horizontal input in \eqref{formula9} have sum $4\langle D,\mathcal C\rangle$, since both orders of the inputs occur. Hence
\begin{equation*}
  0\le\langle D,\mathcal C\rangle
   =\tfrac12\sum_{i,p,r}(d_r-d_p)\|(\theta_i)_{rp}\|^2
   \le w.
\end{equation*}
For the infinitesimal tensor action $\pi$, the nilpotent Ricci formula is $4\langle\Ric_\nu^\sharp,A\rangle=\langle\pi(A)\nu,\nu\rangle$ for symmetric $A$. Since $\pi(\theta_i)\nu=0$ and $\pi(\theta_i^*)=\pi(\theta_i)^*$, we obtain
\begin{equation*}
  \langle\Ric_\nu^\sharp,\mathcal C\rangle
       =\tfrac18\sum_i\|\pi(\theta_i^*)\nu\|^2\ge0 .
\end{equation*}
Taking the inner product of the vertical formula with $\mathcal C$, we obtain
\begin{equation*}
 \|\mathcal C\|^2\le\tfrac12 w+(\|\mathcal E\|+\|P_\Omega\|)\|\mathcal C\| .
\end{equation*}
This proves the claim.

\medskip\noindent\textit{Passing to the composition factors.}
The weight filtration used above and the composition series $F_p$ need not agree. To pass from one to the other, we use the fact that $\mathcal C\to0$ controls the off-diagonal block of each $\theta_i$ relative to any common invariant subspace. Indeed, in the Hermitian splitting $F_p\oplus F_p^\perp$ write
\begin{equation*}
 \theta_i=\begin{pmatrix}A_i&B_i\\0&E_i\end{pmatrix},\qquad
 [\theta_i,\theta_i^*]_{11}=[A_i,A_i^*]+B_iB_i^* .
\end{equation*}
Let $\Pi_p$ be the orthogonal projection onto $F_p$. Taking traces, we obtain
\begin{equation*}
 2\tr(\Pi_p \mathcal C)=\sum_i\|\Pi_p\theta_i(\Id-\Pi_p)\|^2=o(1).
\end{equation*}
For $x=\sum_i x_i e_i$ of unit length, the Cauchy--Schwarz inequality gives $\|\sum_i x_iB_i\|^2\le\sum_i\|B_i\|^2=o(1)$. Applying this to each $p$, we see that all strictly upper triangular blocks of $\theta_x$ in the orthogonal splitting of the flag tend to zero uniformly in $x$. Its diagonal blocks are $\rho_p(x)$. Thus
\begin{equation*}
 \|\Sym\theta_x\|^2=\sum_p\|\Sym\rho_p(x)\|^2
      +\tfrac12\sum_{p<r}\|(\theta_x)_{pr}\|^2
      =\sum_p\|\Sym\rho_p(x)\|^2+o(1)
\end{equation*}
uniformly in $x$. This identity requires no bound on the diagonal blocks.

Suppose in addition that $x$ centralizes $\mathfrak l$. Then $\ad_{\mathfrak q}x$ annihilates $\mathfrak l$ and preserves $\mathfrak m_q$ by invariance of $F$. In the quotient Ricci formula the Killing term and the negative bracket contraction sum to $-\|\Sym(\ad_{\mathfrak q}x|_{\mathfrak m_q})\|^2$. Dropping the nonnegative contraction in that formula and using \eqref{formula7}, we obtain
\begin{equation}\label{formula13}
 \langle P\widehat x,\widehat x\rangle
 \ge -\|\Sym(\ad_{\mathfrak q}x|_{\mathfrak m_q})\|^2
      -\sum_p\|\Sym\rho_p(x)\|^2-o(1).
\end{equation}
It remains to make both squared terms tend to zero. Let $b_j$ be the bracket scale for $g_j(t_j)$ and set $M_j=t_jb_j^2$. The scale for $g_j(t_j)/t_j$ is $\sqrt{M_j}$. By Lemma~\ref{lem41}, $M_j\to\infty$.

We now use the normalized metrics $b_j^2g_j(t_j)$, keeping the isotropy metric fixed. Write $\bar q_j$ for the corresponding quotient metrics. Choose the frames and $X,A_*,L_j$ of Lemma~\ref{lem51}. We transport $L_j$ back to the fixed Lie algebra $\mathfrak g$ and denote the vector corresponding to $X$ by $X_j$. Since $A_*$ is skew and lies outside the fixed isotropy algebra, there is a $c_0>0$ such that
\begin{equation}\label{formula14}
 \|\Sym L_j\|\le\delta_j,\qquad
 \operatorname{dist}(L_j,\ad\mathfrak h)\ge c_0,\qquad
 \delta_j=C_0e^{-c\sqrt{M_j}} .
\end{equation}

We now show that a single element of $\mathfrak q$ induces the action of $L_j$ on $\mathfrak q$ and on all the $V_p$. Each spectral projection in $L_j$ is a polynomial in the complexified $\ad_{X_j}$. It preserves the nilradical and the flag and induces the corresponding spectral projection on each subquotient.

On $\mathfrak a=\mathfrak z(\mathfrak q)$ the adjoint of $X_j+\mathfrak n$ vanishes. The label of the cluster containing zero is zero, so $L_j$ acts trivially on $\mathfrak a$. Its restriction to the semisimple derived algebra $\mathfrak s$ is an inner derivation. Thus $L_j$ acts on $\mathfrak q$ as $\ad_{\mathfrak q}y_j$ for a unique $y_j\in\mathfrak s$. For any lift $Y$ of $z\in\mathfrak q$, we have $[L_j,\ad_Y]=\ad_{L_jY}$. Passing to $V_p$, we obtain
\begin{equation*}
 [L_{j,p},\rho_p(z)]=\rho_p([y_j,z])\qquad(z\in\mathfrak q),
\end{equation*}
where $L_{j,p}$ is the induced operator. By Schur's lemma, $L_{j,p}-\rho_p(y_j)$ is a scalar. We determine all these scalars by taking traces.

Let $a_j$ be the central component of the image of $X_j$ in $\mathfrak q$. The characters $\chi_p(a_j)$ are bounded by \eqref{formula10} since the normalized full brackets are bounded. As the characters separate $\mathfrak a$, we may take $a_j\to a_\infty$ in the fixed central algebra.

On a subsequence, the multiplicities $m_{pr}$ of the eigenvalues of $\rho_p(X_j+\mathfrak n)$ in the cluster about $i\omega_r$ are constant for all $p,r$. By construction of $L_j$ its trace on $V_p$ is exactly $\sum_r m_{pr}i\omega_r$. All eigenvalues in each cluster converge to its center. Consequently
\begin{equation*}
 \tr L_{j,p}=\sum_r m_{pr}i\omega_r
    =\lim_{k\to\infty}\tr\rho_p(X_k+\mathfrak n)
    =(\dim_\CC V_p)\chi_p(a_\infty).
\end{equation*}
Since $\tr\rho_p(y_j)=0$ and $\rho_p(a_\infty)=\chi_p(a_\infty)\Id$, the single element $z_j=y_j+a_\infty$ satisfies
\begin{equation*}
 L_j|_{\mathfrak q}=\ad_{\mathfrak q}z_j,\qquad L_{j,p}=\rho_p(z_j)\quad\text{for every }p,
\end{equation*}
where $L_j|_{\mathfrak q}$ denotes the induced map on the quotient. This is why we use $L_j$ here. Replacing $\omega_r$ by integer labels need not preserve the trace equality.

It remains to find a unit vector in $\mathfrak m_q$. Write $z_j=u_j+v_j$ in $\mathfrak l\oplus\mathfrak m_q$ and let $U_j\in\mathfrak h$ lift $u_j$. Since $L_j$ annihilates isotropy, $z_j$ centralizes $\mathfrak l$. The splitting is $\mathfrak l$-invariant, so both summands centralize $\mathfrak l$.

Put $A_j=L_j-\ad_{U_j}$. In the flag
\begin{equation*}
 0=F_0\subset F_1\subset\cdots\subset F_r=\mathfrak n_{\CC}
 \subseteq\mathfrak g_{\CC},
\end{equation*}
$A_j$ and $\ad_{\widehat v_j}$ induce the same maps on all successive quotients, namely $\rho_p(v_j)$ on $V_p$ and $\ad_{\mathfrak q}v_j$ on $\mathfrak q_{\CC}$. Their off-diagonal blocks may differ, but the characteristic polynomials agree. Since the brackets in the normalized frames are bounded,
\begin{equation*}
 \rho_{\rm sp}(A_j)=\rho_{\rm sp}(\ad_{\widehat v_j})
 \le \|\ad_{\widehat v_j}\|\le C|v_j|_{\bar q_j}.
\end{equation*}
By \eqref{formula14}, $\|A_j\|\ge c_0$ and $\|\Sym A_j\|\le\delta_j$, since $\ad_{U_j}$ is skew. Using $|\tr(A_j^2)|\le(\dim\mathfrak g)\rho_{\rm sp}(A_j)^2$, we obtain
\begin{equation*}
 c_0^2\le\|A_j\|^2
 =2\|\Sym A_j\|^2-\tr(A_j^2)
 \le 2\delta_j^2+C^2(\dim\mathfrak g)|v_j|_{\bar q_j}^2 .
\end{equation*}
In particular $|v_j|_{\bar q_j}$ has a positive lower bound.

We use the quotient metrics to estimate the symmetric parts. If $A$ preserves both subspaces in a flag $U\subset V$, identify $V/U$ with $W=V\cap U^\perp$. For $Y,Z\in W$ we have $\langle A_{V/U}Y,Z\rangle=\langle AY,Z\rangle$. Hence
\begin{equation*}
 \Sym(A_{V/U})=\operatorname{pr}_W(\Sym A)|_W .
\end{equation*}
Apply this to $A_j$ with $(V,U)=(\mathfrak m,\mathfrak n)$ and with $(V,U)=(F_p,F_{p-1})$. By Lemma~\ref{lem51}, $A_j$ preserves $\mathfrak m$. Dividing by $|v_j|_{\bar q_j}$ and putting $x_j=v_j/|v_j|_{\bar q_j}$, we get
\begin{equation*}
 \|\Sym(\ad_{\mathfrak q}x_j|_{\mathfrak m_q})\|
       +\sum_p\|\Sym\rho_p(x_j)\|=O(\delta_j).
\end{equation*}
We return to the metric $g_j(t_j)/t_j$, which is the normalized metric divided by $M_j$. The vector $x'_j=\sqrt{M_j}\,x_j$ has unit length in the quotient. A constant rescaling leaves the adjoint of an endomorphism unchanged. Thus the last estimate for $x'_j$ is $O(\sqrt{M_j}\,\delta_j)=o(1)$. Since $x'_j$ centralizes $\mathfrak l$, \eqref{formula13} gives
\begin{equation*}
 \liminf_{j\to\infty}\langle P\widehat{x'_j},\widehat{x'_j}\rangle\ge0 .
\end{equation*}
This contradicts \eqref{formula12}.
\end{proof}
\section{Additional symmetries at prescribed times}\label{sec6}

In this section, we enlarge the transitive group by one dimension while keeping the right endpoint of each time interval. The estimate of Section~\ref{sec5} permits us to change a metric at an earlier time by averaging over a circle. We compare the two flows up to the prescribed time. We shall also need to know how the comparison maps act on the original group.

Let $X$ be simply connected and $X=G/H$ a fixed effective presentation with $G$ connected and $H$ compact and connected. An almost effective action gives such a presentation after division by its finite kernel in $H$. Fix a frame of $\mathfrak g/\mathfrak h$. We consider the following condition on this presentation. There are $G$-invariant Ricci flows $g_i(u)$ on $[s_i,U_i]$, where $s_i>1$, and a constant $K$ such that
\begin{equation}\label{formula15}
 \begin{gathered}
 s_i\longrightarrow\infty,\qquad \frac{\log U_i}{\log s_i}\longrightarrow\infty,
 \qquad u|\Rm(g_i(u))|\le K,\\
 \|g_i(s_i)\|+\|g_i(s_i)^{-1}\|\le s_i^K .
 \end{gathered}
\end{equation}
The last two norms refer to the fixed frame. The flows in \eqref{formula15} may have different initial metrics. This allows us to average at a different time for each $i$. Integrating the Ricci bound gives
\begin{equation*}
 \|g_i(u)\|+\|g_i(u)^{-1}\|\le u^{K_1},\qquad s_i\le u\le U_i ,
\end{equation*}
for a fixed $K_1$ and all large $i$. Denote by $b_i(u)$ the bracket scale of $g_i(u)$ defined in Section~\ref{sec5}.

We next estimate how long the curvature bound persists under a change of the initial metric. We use the first variation of the squared curvature norm to remove the Lie derivative term.

\begin{lemma}\label{lem61}
Let $g_j(u)$ be invariant Ricci flows on $[T_j,U_j]$ for a fixed presentation, with $T_j\to\infty$, $|\Rm(g_j(u))|\le C/u$ and both the initial metrics and their inverses bounded by $T_j^C$ in a fixed frame. Suppose that
\begin{equation*}
 \delta_j=\|\bar g_j-g_j(T_j)\|_{g_j(T_j)}=o(U_j^{-N})\quad\text{for every }N>0
\end{equation*}
for invariant metrics $\bar g_j$. Then for large $j$ the flows starting from $\bar g_j$ exist up to $U_j$ with $|\Rm|\le C'/u$ for a uniform $C'$. At $U_j$ there is a diffeomorphism fixing $o$ and normalizing the given transitive group such that, after pullback, the relative error of the two metrics is $o(U_j^{-N})$ for each $N>0$.
\end{lemma}
\begin{proof}
Write $T=T_j$ and $U=U_j$. Let $g_\sigma(u)$ be the Ricci flow starting at
\begin{equation*}
 g_\sigma(T)=(1-\sigma)g_j(T)+\sigma\bar g_j,\qquad 0\le\sigma\le1 .
\end{equation*}
We shall show that on $[T,U]$ all these flows satisfy $u|\Rm|\le 2C+2$.

Put $f(g)=|\Rm(g)|_g^2$. In a fixed frame $f$ is a polynomial in the entries of $g$ and $g^{-1}$ by the homogeneous curvature formula. Thus the initial metric bounds and $\delta_j=o(T^{-N})$ for every $N$ give $T^2 f(g_\sigma(T))\le C^2+o(1)$ uniformly in $\sigma$. On any common interval where $u|\Rm|\le 2C+2$, integrating the Ricci bound gives polynomial bounds in $u$ for $g_\sigma$ and its inverse. Consequently for invariant symmetric tensors $k$,
\begin{equation*}
 |df_{g_\sigma}(k)|\le C_1 u^m |k|_{g_\sigma}
\end{equation*}
with $C_1,m$ independent of $j$ and $\sigma$.

Write $g=g_\sigma$ and $\xi=\partial_\sigma g_\sigma$. Then $\partial_u\xi=D_g(-2\Ric)\xi$. Solve the linear equation
\begin{equation*}
 \partial_u V=-\mathcal B_g(\xi+\mathcal L_Vg),\qquad V(T)=0,
\end{equation*}
on the finite-dimensional space of invariant vector fields. By naturality,
$D_g(-2\Ric)(\mathcal L_Vg)=\mathcal L_V(-2\Ric)$.
Put $k=\xi+\mathcal L_Vg$. Differentiating the Lie derivative in both arguments and using the variation formula in Lemma~\ref{lem51}, we get
\begin{equation*}
 \begin{aligned}
 \partial_u k
  &=D_g(-2\Ric)\xi+\mathcal L_V(-2\Ric)+\mathcal L_{\partial_u V}g\\
  &=\Delta_L k+\mathcal L_{\mathcal B_g k+\partial_u V}g=\Delta_L k .
 \end{aligned}
\end{equation*}
The Ricci terms in $\Delta_L$ cancel those from differentiating the two inverse metrics in $|k|^2$. By the Bochner formula,
\begin{equation*}
 \partial_u|k|^2\le\Delta|k|^2+c(n)|\Rm|\,|k|^2 .
\end{equation*}
Since $|k|$ is spatially constant and $|k(T)|\le 2\delta_j$, we get $|k(u)|\le2\delta_j(u/T)^d$ for a fixed $d$.

The function $f(g)$ is also spatially constant. By naturality, $df_g(\mathcal L_Vg)=V(f(g))=0$. Hence $\partial_\sigma f(g_\sigma)=df_g(k)$. Integrating in $\sigma$ yields
\begin{equation*}
 u^2 f(g_\sigma(u))\le C^2+2C_1u^{m+2}\delta_j(u/T)^d=C^2+o(1)
\end{equation*}
uniformly for $u\le U$ on the common interval, since $\delta_j=o(U^{-N})$ for every $N$. This strictly improves the curvature bound. The metric and inverse metric bounds give uniform continuation in $\sigma$ by the homogeneous Ricci flow equation. Thus all the solutions reach $U$. 
At time $U$ integrate the time-dependent vector field $V_\sigma(U)$ in the parameter $\sigma$, starting at the identity diffeomorphism. These fields have bounded length for each fixed $j$, uniformly in $\sigma$ in any reference invariant metric. They therefore have a flow $\Phi_\sigma$ for $0\le\sigma\le1$. We have
\begin{equation*}
 \frac{d}{d\sigma}\Phi_\sigma^*g_\sigma(U)=\Phi_\sigma^*k_\sigma(U),\qquad
 |k_\sigma(U)|_{g_\sigma(U)}\le 2\delta_j(U/T)^d=o(1).
\end{equation*}
For a fixed nonzero tangent vector, the absolute value of the logarithmic derivative of its squared length is at most $2\delta_j(U/T)^d$. Integration gives a relative error bounded by $\exp(2\delta_j(U/T)^d)-1=o(U^{-N})$ for every $N$. Since the vector fields are invariant, $\Phi_\sigma$ commutes with the transitive group. We compose $\Phi_1$ on the left with an element of that group sending $\Phi_1(o)$ to $o$. This composition normalizes the group and has the same metric estimate.
\end{proof}

We need a time $t_i$ at which the exponential error in Lemma~\ref{lem51} is smaller than every negative power of $U_i$. We also need the interval after $t_i$ to be long enough to apply Lemma~\ref{lem61}. The following choice satisfies both requirements.

\begin{lemma}\label{lem62}
Suppose that \eqref{formula11} fails and \eqref{formula15} holds. Set $\log t_i=\sqrt{(\log s_i)(\log U_i)}$. Then $t_i\in[2s_i,U_i]$ for all large $i$ and, for some $\gamma>0$ independent of $i$,
\begin{equation*}
  \frac{\log U_i}{\log t_i}\longrightarrow\infty,\qquad
  t_i b_i(t_i)^2\ge t_i^\gamma .
\end{equation*}
\end{lemma}

\begin{proof}
Put $a_i=(\log U_i/\log s_i)^{1/2}$. Then $a_i\to\infty$, $t_i=s_i^{a_i}$ and $U_i=t_i^{a_i}$. For $2s_i\le u\le t_i$ we have $[u/2,u]\subset[s_i,U_i]$. Thus Proposition~\ref{prop52} gives $\mathcal D(g_i(u)/u)\ge\epsilon$ on this interval.

Write $v_T(u)=v_T(g_i(u)/u)$ and use the same convention for $v_q$. By the bounds on the metric and its inverse at $2s_i$, each quotient density and its inverse are bounded by a power of $s_i$. In particular $v_T(2s_i)\le s_i^{K_2}$. Applying the estimate at the end of Section~\ref{sec3} to $[2s_i,t_i]$, we obtain
\begin{equation*}
 v_q(t_i)\le C v_T(2s_i)(2s_i/t_i)^\epsilon
          \le C s_i^{K_2}(2s_i/t_i)^\epsilon
          \le t_i^{-\epsilon/2}
\end{equation*}
for all large $i$, since $\log s_i=o(\log t_i)$.

Put $M_i=t_i b_i(t_i)^2$. In parabolic frames the tangent and isotropy parts of the bracket of two tangent inputs have norms bounded by $\sqrt{M_i}$ and $M_i$, respectively. Brackets with isotropy inputs are uniformly bounded. We may further choose these frames to be adapted to the nilradical by orthogonal transformations. On $\mathfrak q=\mathfrak s\oplus\mathfrak a$ use the fixed form
\begin{equation*}
 Q=B_{\mathfrak q}+\operatorname{Re}\langle\Xi,\Xi\rangle .
\end{equation*}
Since $B_{\mathfrak q}$ is nondegenerate on $\mathfrak s$ and $\Xi$ vanishes on $\mathfrak s$ and separates $\mathfrak a$, $Q$ is nondegenerate. Let $Q_0$ be its matrix in a fixed basis of $\mathfrak l\oplus\mathfrak m_q$. Let $S_i$ change the reference basis of $\mathfrak m_q$ to an orthonormal basis for the quotient metric of $g_i(t_i)/t_i$. The matrix $Q_i$ in the new basis satisfies
\begin{equation*}
 Q_i=(\Id\oplus S_i)^t Q_0(\Id\oplus S_i),\qquad
 |\det Q_i|=|\det Q_0|\,|\det S_i|^2=c\,v_q(t_i)^{-2}.
\end{equation*}
On the other hand, the entries of the Killing form are quadratic in the quotient brackets. By \eqref{formula10}, the absolute value of each character on a basis vector is bounded by the norm of the adjoint of its lift. Hence every entry of $Q_i$ is bounded by $C(1+M_i)^2$. We obtain
\begin{equation*}
 c\,t_i^\epsilon\le|\det Q_i|\le C(1+M_i)^d
\end{equation*}
for fixed $C,d>0$. This proves the lemma.
\end{proof}

\medskip\noindent\textit{Fixing the circle action.}
The circle given by Lemma~\ref{lem51} may vary with $i$. We first show that it can be fixed without losing the bounds on the initial metrics.

\begin{lemma}\label{lem63}
Let $\mathfrak h\subset\mathfrak g$ be fixed and $I\subset\mathbb Z$ finite, containing $0$ and invariant under $k\mapsto-k$. Consider the real derivations of $\mathfrak g$ which vanish on $\mathfrak h$ and satisfy $\prod_{k\in I}(D-ik\Id)=0$. There are finitely many conjugacy classes under the identity component $C$ of the automorphism group fixing $\mathfrak h$ pointwise. For each class there is a representative $D_0$ and there are constants $c,N$ such that every $D$ in that class has the form $FD_0F^{-1}$ with $F\in C$ and
\begin{equation*}
 \max(\|F\|,\|F^{-1}\|)\le c(1+\|D\|)^N .
\end{equation*}
All norms here are Euclidean norms in one fixed frame.
\end{lemma}

\begin{proof}
Write $\mathcal P$ for the set of derivations in the statement and $\mathfrak c$ for the Lie algebra of $C$. The polynomial is real and squarefree, so $\mathcal P$ is closed and real algebraic and each of its elements is semisimple over $\CC$. Fix $E\in\mathcal P$. On $\mathfrak c$ the operator $[E,\cdot]$ is semisimple with kernel $V$ and image $W$, so $\mathfrak c=V\oplus W$. The map
\begin{equation*}
 (B,A)\longmapsto e^B(E+A)e^{-B},\qquad (B,A)\in W\times V ,
\end{equation*}
has invertible derivative $(B,A)\mapsto[B,E]+A$ at the origin. Thus each $D\in\mathcal P$ close to $E$ is conjugate to $E+A$ with $[A,E]=0$ and $A$ small. On the $ik$-eigenspace of $E$, the spectrum of $E+A$ lies near $ik$ and belongs to $iI$. It consists only of $ik$. Since $E+A$ is semisimple, it is scalar there and $A=0$. This gives conjugators tending to the identity as $D\to E$.

Every $C$-orbit is therefore open and closed in $\mathcal P$. There are finitely many orbits because a real algebraic set has finitely many connected components.

Fix a representative $D_0$ in one orbit. For $D$ in this orbit let $m(D)$ be the minimum of $\max(1,\|F\|,\|F^{-1}\|)$ over the conjugators from $D_0$ to $D$. The minimum is attained by compactness of sublevel sets. The group $C$, the orbit and the graph of $m$ are semialgebraic. Local conjugacy gives local boundedness of $m$. Since the orbit is closed, $\sup_{\|D\|\le r}m(D)$ on the orbit is finite whenever the intersection is nonempty. This supremum is semialgebraic by quantifier elimination and hence grows at most polynomially in $r$ \cite{BoCoRo1998}.
\end{proof}

The circle below acts on the new flows. We do not assume that it acts by isometries of the original solution.

\begin{proposition}\label{prop64}
Suppose \eqref{formula11} fails and the presentation $G/H$ satisfies \eqref{formula15}. Then $X$ has a fixed effective presentation $G'/H'$ satisfying \eqref{formula15}, with $H'$ compact and connected and $\dim G'=\dim G+1$. After passing to a subsequence we keep the same $U_i$. The comparison maps fix $o$ and normalize $G$. After pullback, the old and new metrics at $U_i$ have relative error $o(U_i^{-N})$ for every $N>0$. At Lie algebra level the extension is by a periodic derivation annihilating $\fr h$.
\end{proposition}

\begin{proof}
First observe that any automorphism of $\mathfrak g$ preserving $\mathfrak h$ acts on the fixed space $X$. Indeed, for the simply connected cover $p:\widetilde G\to G$, the group $\widetilde H=p^{-1}(H)$ is connected by the homotopy sequence of $\widetilde G\to X$. The integrated automorphism preserves $\widetilde H$ and its normal core $\bigcap_{g\in\widetilde G}g\widetilde H g^{-1}$. This core equals $\ker p$ because $G$ acts effectively. Thus the automorphism descends to $G$ and induces a diffeomorphism of $X=G/H$. This construction respects composition, so periodic derivations annihilating $\mathfrak h$ induce circle actions on $X$.

Choose $t_i$ as in Lemma~\ref{lem62} and put $M_i=t_i b_i(t_i)^2\ge t_i^\gamma$. Pass to the subsequence in Lemma~\ref{lem51} applied on $[t_i/2,t_i]$. Let $\varphi_i(\theta)$ denote the circle action induced by the periodic derivation $D_i$. Set
\begin{equation*}
 \bar g_i=\frac{1}{2\pi}\int_0^{2\pi}\varphi_i(\theta)^*g_i(t_i)\,d\theta .
\end{equation*}
The circle normalizes $G$, so $\bar g_i$ is $G$-invariant. At the base point the derivative of the integrand in an orthonormal tangent frame is
\begin{equation*}
 2\exp(\theta D_i)^*(\Sym D_i)\exp(\theta D_i).
\end{equation*}
The exponentials are uniformly bounded for $0\le\theta\le2\pi$ in the normalized frames. A constant rescaling of the tangent metric preserves the relative estimate. By Lemma~\ref{lem51},
\begin{equation*}
  \|\bar g_i-g_i(t_i)\|_{g_i(t_i)}
       \le C e^{-c\sqrt{M_i}}=o(U_i^{-L})\qquad\text{for every }L>0.
\end{equation*}
Indeed, by Lemma~\ref{lem62}, $\log U_i=(\log t_i)^2/\log s_i\le(\log t_i)^2$ for all large $i$, while $\sqrt{M_i}\ge t_i^{\gamma/2}$. Since the metrics $g_i(t_i)$ and their inverses satisfy polynomial bounds, Lemma~\ref{lem61} applies with $T_i=t_i$. Thus the Ricci flows $\bar g_i(u)$ with $\bar g_i(t_i)=\bar g_i$ exist on $[t_i,U_i]$ and satisfy $|\Rm|\le C'/u$ and the comparison estimate at $U_i$. By uniqueness, they are invariant under $G$ and the circle generated by $D_i$.

We next fix the circle. By Lemma~\ref{lem51}, each $D_i$ is a sum of pairwise disjoint spectral projections with coefficients in a fixed finite subset of $i\mathbb Z$. In particular, the $D_i$ satisfy a common squarefree polynomial as in Lemma~\ref{lem63}. They vanish on $\mathfrak h$ and preserve its fixed Killing-orthogonal complement. On this complement the norm of $D_i$ is unchanged by constant rescaling of the metric. Thus
\begin{equation*}
 \|D_i\|_{\rm ref}
 \le C\big(\|g_i(t_i)\|\,\|g_i(t_i)^{-1}\|\big)^{1/2}
 \le t_i^{K_3}
\end{equation*}
for a fixed $K_3$ and all large $i$. Passing to a subsequence and applying Lemma~\ref{lem63}, we obtain a fixed derivation $D_0$ and automorphisms $F_i$ fixing $\mathfrak h$ pointwise such that
\begin{equation*}
 D_i=F_iD_0F_i^{-1},\qquad \max(\|F_i\|_{\rm ref},\|F_i^{-1}\|_{\rm ref})\le t_i^{K_4}.
\end{equation*}
Since $F_i$ fixes $\mathfrak h$ pointwise, it commutes with $\ad_Z$ for every $Z\in\mathfrak h$. If $D_0=\ad_Z$ for some $Z\in\mathfrak h$, then $D_i=\ad_Z$, contrary to Lemma~\ref{lem51}. Let $f_i$ be the diffeomorphism of $X$ induced by $F_i$ and let $\varphi_0$ be the circle action generated by $D_0$. By the conjugacy relation,
\begin{equation*}
 f_i\circ\varphi_0(\theta)=\varphi_i(\theta)\circ f_i .
\end{equation*}
Pulling back the new flows by $f_i$, we obtain flows invariant under $G$ and the fixed circle $\varphi_0$. The pullback preserves the curvature bound. Since the differential of $f_i$ at the base point is induced by $F_i$, the bounds on $F_i^{\pm1}$ give polynomial bounds for the initial metrics and their inverses.

The fixed group $\widehat G=G\rtimes_{\exp(\theta D_0)}S^1$ acts transitively on $X$ with isotropy $\widehat H=H\times S^1$. Let $(Z,a)$ belong to its infinitesimal kernel. Then $Z\in\mathfrak h$. Bracketing with $(Y,0)$ gives $([Z,Y]+aD_0Y,0)$ in the old infinitesimal kernel, which is zero. Thus $\ad Z+aD_0=0$. Since $D_0\notin\ad\mathfrak h$, we get $a=0$ and then $Z=0$ by effectiveness.

The kernel $\Gamma$ of the action is discrete and contained in the compact group $\widehat H$, hence finite. Put $G'=\widehat G/\Gamma$ and $H'=\widehat H/\Gamma$. Then $H'$ is compact and connected and $\dim G'=\dim G+1$. The tangent spaces of the two presentations are identified by the fixed map induced by $G\to G'$. Thus the pulled-back flows on $[t_i,U_i]$ satisfy \eqref{formula15} for $G'/H'$.

Let $\psi_i$ be the map in Lemma~\ref{lem61} comparing $\psi_i^*\bar g_i(U_i)$ with $g_i(U_i)$. For the new flow $g'_i(u)=f_i^*\bar g_i(u)$, put $c_i=f_i^{-1}\circ\psi_i$. Both $f_i$ and $\psi_i$ fix $o$ and normalize $G$. Since
\begin{equation*}
                   c_i^*g'_i(U_i)=\psi_i^*\bar g_i(U_i),
\end{equation*}
we obtain the same relative error at $U_i$.
\end{proof}

\section{Varying initial metrics on groups of real type}\label{sec7}

In this section, we prove convergence at the right endpoints in \eqref{formula15}. For the applications the initial metric changes each time a new symmetry is imposed. The convergence theorem for a single initial metric does not give the required uniformity directly.

\begin{proposition}\label{prop71}
Let $C$ be a fixed simply connected solvable Lie group. Suppose that $C$ is abelian or of real type. Let $g_i(u)$ be left-invariant Ricci flows on $C$ satisfying \eqref{formula15}. The pointed Riemannian manifolds $(C,U_i^{-1}g_i(U_i),1)$ converge in the pointed Gromov--Hausdorff topology to a simply connected solvsoliton $\mathcal S(\fr c)$ depending only on the Lie algebra $\fr c$ of $C$. In the nonabelian case its soliton constant is $-1/2$. Furthermore,
\begin{equation}\label{formula16}
       \mathcal S(\fr c\oplus\RR^m)\simeq\mathcal S(\fr c)\times\RR^m.
\end{equation}
\end{proposition}

\begin{proof}
If $C$ is abelian, then $C$ is a vector group and each left-invariant metric on $C$ is isometric to the Euclidean metric. Both assertions follow.

Suppose that $C$ is nonabelian. We use the notation of \cite{BoLa2019}. Fix a bracket $\mu_0$ of $\fr c$ in the set $\mathcal U_{\beta^+}^{\ge0}$ of Section~3 of that paper, with $\tr\beta=-1$ and $\beta^+=\beta+\|\beta\|^2\Id$. Write $Q_\beta$ for the parabolic subgroup preserving the descending filtration by the eigenvalues of $\beta$. For a bracket $\mu$ put
\begin{equation*}
 P_\mu=\Ric^\star_\mu,\qquad r(\mu)=-\tr P_\mu,\qquad
 f(\mu)=\|P_\mu\|^2-r(\mu)\ip{P_\mu}{\beta}.
\end{equation*}
Here $\Ric^\star$ is the operator $P$ of Section~\ref{sec3}. By \cite[Lemma~2.4]{BoLa2019} there is no nonzero flat bracket in the orbit closure. Since a solvable bracket with $r=0$ is flat, compactness on the unit sphere gives
\begin{equation}\label{formula17}
          c\|\mu\|^2\le r(\mu)\le C_1\|\mu\|^2
      \quad\text{on }\ \overline{\GL(\fr c)\cdot\mu_0}.
\end{equation}
The closure consists of solvable brackets, as follows from the derived series identity in bounded dimension.

Use $\tau=\log u$. By \cite[Theorem~5.2]{BoLa2019}, with the radial term for $g_i(u)/u$, one can represent these metrics up to isometry by brackets $\mu_i(\tau)$ in $Q_\beta\cdot\mu_0$. They solve
\begin{equation*}
 \dot\mu_i=-\pi\big((P_{\mu_i})_{\fr q_\beta}+\Id/2\big)\mu_i ,
\end{equation*}
where the subscript denotes the representative in the parabolic algebra differing by a skew operator, chosen as in that theorem. The replacement of the Ricci operator by $P$ amounts to an automorphism and an orthogonal change of frame. Since the groups are simply connected these changes give global isometries. The initial changes of basis and their inverses have norm at most $s_i^{C_2}$ by taking an isometry to the reference inner product and factoring off an orthogonal matrix using $\GL=\mathrm O Q_\beta$.

Write $r_i=r(\mu_i)$. We have $r_i\le C_3$ by the curvature bound and $r_i=-\operatorname{scal}-|h|^2$. By \eqref{formula17} and the initial change of basis, $r_i(\log s_i)\ge s_i^{-C_4}$ for large $i$. The scalar evolution in Section~\ref{sec3} gives
\begin{equation}\label{formula18}
 \dot r_i=r_i-2\|P_{\mu_i}\|^2,\qquad
 (1/r_i)^{\displaystyle\cdot}=-1/r_i+2\|P_{\xi_i}\|^2,\qquad
 \xi_i=\mu_i/\sqrt{r_i}.
\end{equation}
By \eqref{formula17}, $\xi_i$ stays in a fixed compact set. Integrating the linear equation for $1/r_i$ yields $r_i\ge c_1>0$ on $[A\log s_i,\log U_i]$ for a fixed $A>C_4+2$.

\medskip\noindent\textit{A scale-invariant monotone quantity.}
We recall the volume formula of \cite[(21)--(23), Theorem~5.4 and Proposition~5.5]{BoLa2019}. For $\mu\in Q_\beta\cdot\mu_0$, let $v_\beta(\mu)$ be the positive number such that $v_\beta(\mu)\mu\in H_\beta U_\beta\cdot\mu_0$. Here $U_\beta$ is the unipotent radical of $Q_\beta$ and
\begin{equation*}
 H_\beta=K_\beta\exp\{A=A^*:[A,\beta]=0,\ \ip{A}{\beta}=0\},\quad
 K_\beta=\{k\in\mathrm O(\fr c):k\beta=\beta k\}.
\end{equation*}
Along the flow,
\begin{equation}\label{formula19}
 b_i=\log(v_\beta(\mu_i)^2r_i)=2\log v_\beta(\xi_i),\qquad
 \dot b_i=-2r_i f(\xi_i)\le0 .
\end{equation}
To check the radial term, note that $v_\beta(a\mu)=a^{-1}v_\beta(\mu)$ for $a>0$. The skew part of the generator is orthogonal to $\beta$ and $\tr\beta=-1$. Hence
\begin{equation*}
 \frac{d}{d\tau}\log v_\beta(\mu_i)
 =\ip{\beta}{(P_{\mu_i})_{\fr q_\beta}+\Id/2}
 =\ip{\beta}{P_{\mu_i}}-\tfrac12 .
\end{equation*}
Using \eqref{formula18} we obtain
\begin{equation*}
 \dot b_i=2\ip{\beta}{P_{\mu_i}}-1+
  1-\frac{2\|P_{\mu_i}\|^2}{r_i}
 =-\frac{2}{r_i}f(\mu_i)=-2r_i f(\xi_i).
\end{equation*}
The last equality follows from the homogeneity of $f$ of degree four.

The functions $b_i$ are bounded below uniformly by $v_\beta(\mu)\|\mu\|\ge c_2>0$ and \eqref{formula17}. At the left endpoint $b_i\le C_5\log s_i$. This follows from the determinant character of $v_\beta$ on $Q_\beta$ \cite[Lemma~7.6]{BoLa2018}. More explicitly, the logarithm of this character is a fixed linear combination of the logarithms of the absolute determinants on the successive filtration quotients. These determinants and their inverses are bounded by powers of $s_i$.

\medskip\noindent\textit{The value at zero dissipation.}
A small value of $f$ at some time does not by itself control the prescribed endpoint. We first show that the value of $b_i$ at such a time approaches the infimum of $b$ on the orbit. We prove the continuity needed when the brackets leave the orbit in the limit. Let $p_0$ project onto $\ker\pi(\beta^+)$ and put $m(v)=\inf_{h\in H_\beta}\|h\cdot v\|$. The unipotent action raises weights, and $H_\beta$ preserves each weight space. Thus
\begin{equation}\label{formula20}
          v_\beta(\xi)=\frac{m(p_0\mu_0)}{m(p_0\xi)}
          \quad(\xi\in Q_\beta\cdot\mu_0).
\end{equation}
The numerator is positive by the definition of $\mathcal U_{\beta^+}^{\ge0}$.

In fact $m$ is continuous. Upper semicontinuity follows by taking an infimum. For $v_j\to v$ choose near minimizers $h_j=k_j\exp(A_j)l_j$, where $k_j,l_j\in K_\beta$ and $A_j$ is diagonal in a fixed eigenbasis of $\beta$. Such a decomposition follows by diagonalizing a symmetric matrix in each block. On a subsequence realizing the lower limit, take $l_j\to l$. In every weight space with nonzero component of $l\cdot v$, the corresponding component of $l_j\cdot v_j$ has norm at least $1-o(1)$ times its limiting norm. There are only finitely many weights. After squaring and multiplying by their respective positive exponential factors we obtain
\begin{equation*}
 \|h_j\cdot v_j\|^2\ge (1-o(1))\|\exp(A_j)l\cdot v\|^2
 \ge (1-o(1))m(v)^2 .
\end{equation*}
This holds with no bound on $A_j$.

Let $Z$ consist of the brackets in $\overline{Q_\beta\cdot\mu_0}$ with $r=1$ and $f=0$. By \cite[Proposition~5.5]{BoLa2019}, they are solvsolitons in $\mathcal S_\beta$ with $P=\beta$. By \cite[Theorem~4.2]{BoLa2019}, they form at most one orthogonal orbit up to scaling, and $r=1$ fixes the scaling. Any orthogonal isomorphism between them commutes with $\beta$ by equivariance of $P$. Each such bracket $z$ belongs to $\mathcal U_{\beta^+}^{\ge0}$. Indeed write $z=k\cdot z_0$ with $z_0$ in that set by \cite[(11)]{BoLa2019}. Then $P_{z_0}=\beta$ by \cite[Proposition~4.4]{BoLa2019}, so $k\in K_\beta$. Hence $m(p_0z)>0$ and is constant on $Z$.

By \eqref{formula19} there are times
$\tau_i\in[A\log s_i,\tfrac12\log U_i]$
with $f(\xi_i(\tau_i))\to0$, since $\log s_i=o(\log U_i)$. This proves $Z\ne\varnothing$. Equations~\eqref{formula19} and~\eqref{formula20} imply that $b_i(\tau_i)$ converges to a common value $b_*$ determined by $Z$.

To see that $b_*$ is a lower bound on the entire orbit, start at any single bracket in $Q_\beta\cdot\mu_0$ and follow its normalized flow forever. The left-invariant solution is immortal since solvable groups have nonpositive scalar curvature \cite{La2015}. The Type III bound and \eqref{formula18} bound $r$ above and away from zero for late times. Equivalently these bounds follow from \eqref{formula17}, $\|P_\xi\|^2\ge1/\dim C$ and \eqref{formula18}. Equations~\eqref{formula19} and~\eqref{formula20} give a sequence approaching $Z$ with $b\to b_*$. Monotonicity gives the claimed lower bound.

It follows that
\begin{equation*}
       \int_{\tau_i}^{\log U_i} f(\xi_i(\tau))\,d\tau
                \le (b_i(\tau_i)-b_*)/(2c_1)\longrightarrow0 .
\end{equation*}
On these intervals $\mu_i$ and $\xi_i$ have bounded derivatives by the bracket equation and the two-sided bounds on $r_i$. Therefore $f(\xi_i)\to0$ uniformly there, including both endpoints. Otherwise a one-sided interval of fixed length would give a positive lower integral bound. Thus $\|P_{\xi_i}\|^2\to\|\beta\|^2$ uniformly. In fact, for $L_i=\log U_i$ we have
\begin{equation*}
 \frac{1}{r_i(L_i)}=\frac{e^{-(L_i-\tau_i)}}{r_i(\tau_i)}
   +2\int_{\tau_i}^{L_i}e^{-(L_i-v)}\|P_{\xi_i(v)}\|^2\,dv .
\end{equation*}
The first term tends to zero. The integral of the exponential tends to one, since $L_i-\tau_i\to\infty$. Consequently
\begin{equation*}
     r_i(\log U_i)\longrightarrow(2\|\beta\|^2)^{-1}.
\end{equation*}
Thus the endpoint brackets approach a single orthogonal orbit. For any limiting bracket $\mu_\infty$, Proposition~4.4 of \cite{BoLa2019} applied to $\mu_\infty/\sqrt{r(\mu_\infty)}$ gives
\begin{equation*}
 P_{\mu_\infty}=\frac{\beta}{2\|\beta\|^2}
  =-\frac12\Id+\frac{\beta^+}{2\|\beta\|^2}.
\end{equation*}
Since $\beta^+$ is a derivation, the ordinary Ricci operator is
$-\Id/2+\Sym(\beta^+/(2\|\beta\|^2)-\ad_h)$.
This gives the claimed soliton constant.

\medskip\noindent\textit{From Lie brackets to pointed manifolds.}
Take any convergent subsequence of the endpoint brackets. After orthogonal changes tending to the identity, we can keep the commutator subspaces fixed as a space $\fr d$ along the subsequence, using their Grassmannian limit. In the limiting bracket $\fr d$ is still a nilpotent ideal with abelian quotient. For a fixed basis $X_1,\ldots,X_l$ of a complement, the coordinates
\begin{equation*}
     (x,v)\longmapsto \exp(x_1X_1)\cdots\exp(x_l X_l)\exp(v),\qquad v\in\fr d ,
\end{equation*}
are global on all these simply connected groups. Indeed the quotient map to $\RR^l$ has a global section as displayed, with connected simply connected nilpotent kernel. The Maurer--Cartan forms are given by matrix exponentials of adjoints and their integrals, and converge smoothly on compact sets. Completeness of the limit gives convergence of pointed balls by comparing lengths up to the first exit from a larger compact domain. This proves the assertion for the whole sequence. Finally a product initial metric gives a product flow with static Euclidean factor. Applying the preceding result to that flow gives \eqref{formula16}.
\end{proof}

\section{Convergence on the universal cover}\label{sec8}

In this section, we prove Theorem~\ref{thm11} and Corollary~\ref{cor12}. We also identify the isometry class of the limiting soliton. We keep the actual simply transitive group until we have applied Proposition~\ref{prop71}. Only then do we pass to its completely solvable modification.

We first compare the algebra \eqref{formula6} for two presentations. The same calculation applies when the added symmetry is a compactly embedded derivation, even if its one-parameter group is not closed.

\begin{proposition}\label{prop81}
An enlargement as in Proposition~\ref{prop64} changes $\mathcal L$ to $\mathcal L\oplus\RR$. If \eqref{formula11} holds, then $G$ contains a simply connected solvable subgroup $C$ acting simply transitively on $X$. The group $C$ is either abelian or of real type, and its Lie algebra $\fr c$ satisfies
\begin{equation}\label{formula21}
 \mathcal L\simeq \fr c^{\RR}\oplus\RR^{\dim\fr h-\dim\fr k}.
\end{equation}
\end{proposition}
\begin{proof}
Let $D_0$ be the periodic derivation in Proposition~\ref{prop64}. Choose a Levi subalgebra invariant under its circle. To see this, use induction on the dimension of the radical and quotient by the last nonzero derived ideal of the radical. In the inverse image of an invariant Levi subalgebra of the quotient, the kernel is abelian. The Lie algebra splittings exist by Levi's theorem and form an affine space, since their differences satisfy the linear cocycle equation. Averaging gives an invariant splitting. By Levi conjugacy and the conjugacy of Iwasawa decompositions, we may transport the previous choices to this Levi subalgebra.

Write $D_0|_{\fr s}=\ad Y$ for $Y\in\fr s$. In the new semidirect product let $T$ be the circle generator minus $Y$. It centralizes $\fr s$. The operators $D_0$ and $\ad Y$ commute since $D_0Y=0$. The latter is semisimple with imaginary spectrum on $\fr g$, because $Y$ generates a relatively compact group in the adjoint semisimple group and every finite-dimensional semisimple representation is compact on the corresponding compact Lie algebra. Equivalently one can use a compact real form containing $Y$ after a change of Cartan decomposition. Thus $\ad T$ acts semisimply with imaginary spectrum on $\fr r$. The new radical is $\RR T\ltimes\fr r$, a solvable ideal with semisimple quotient. Its Iwasawa solvable algebra in \eqref{formula6} is $\RR T\ltimes\fr b$. Lemma~\ref{lem22} proves the first assertion. The finite effective quotient has no effect on this calculation.

In the terminal case identify $\fr s$ with the derived algebra of $\fr q=\fr g/\fr n$. By conjugacy we may take the compact summand of the Iwasawa decomposition to project onto the compact summand in \eqref{formula11}. Write $\fr t=\fr h\cap\fr r$. By \eqref{formula11}, the projection onto $\fr q$ identifies $\fr t$ with $\fr a_0$. Thus $\fr t$ is abelian of dimension $\dim\fr h-\dim\fr k$. Put $\fr u=\fr n_s+\fr n$. We claim that $\fr u$ is the nilradical of $\fr b$ and that the common kernel of the real parts of the adjoint characters on $\fr b/\fr u=\fr a_s\oplus\fr a$ is $\fr a_0$.

Indeed, on the part $\fr n_s$ of the quotient by $\fr r$ the nonzero characters are the positive restricted roots. Their values detect every nonzero component in $\fr a_s$. On the composition factors $V_p$ of Section~\ref{sec4} the diagonal characters are sums of restricted weights and $\chi_p$ on $\fr a$. The positive root operators have zero diagonal. Consequently, if all real parts vanish, the $\fr a_s$ component is zero and the $\fr a$ component is in $\fr a_0$. If all complex characters vanish, their injectivity on $\fr a$ implies that this component is also zero. Triangularization and Engel's theorem prove the claim.

Choose a vector space complement to $\fr a_0$ in $\fr b/\fr u$ and let $\fr c$ be its inverse image. Since $[\fr b,\fr b]\subset\fr u$, this is an ideal and $\fr b=\fr t\ltimes\fr c$. The action of $\fr t$ is compactly embedded. The characters of $\fr c$ are the restrictions of those of $\fr b$ after removal of trivial quotient characters. The common kernel of their real parts is $\fr u$, where every adjoint is nilpotent. This proves the real type assertion. Lemma~\ref{lem22} now gives \eqref{formula21}.

Finally $\fr g=\fr h+\fr b$ and $\fr h\cap\fr b=\fr t$ by the Iwasawa decomposition and \eqref{formula11}. Thus $\fr g=\fr h\oplus\fr c$ as vector spaces. Give $C$ the left-invariant metric induced at the origin. The orbit map is a local isometry from a complete manifold onto a connected simply connected manifold. It is a diffeomorphism. In particular, no assertion about closedness of a subgroup is needed to obtain simple transitivity.
\end{proof}

\begin{lemma}\label{lem82}
Passing from an effective transitive action on $X$ to its closure in the isometry group leaves the model in Theorem~\ref{thm13} unchanged.
\end{lemma}
\begin{proof}
Suppose $G$ is connected and let $\bar G$ be its closure. Then $\fr g$ is an ideal of $\bar{\fr g}$, by continuity of the adjoint representation. The stabilizer $\bar H$ of $o$ in $\bar G$ is the closure of $H$. In fact, if $a_i\in G$ tend to $a\in\bar H$, a local section of $G\to X$ near $o$ gives $b_i\to1$ in $G$ with $b_i o=a_i o$. Hence $b_i^{-1}a_i\in H$ converge to $a$. In the compact Lie algebra $\bar{\fr h}$ take the orthogonal complement $\fr t$ of $\fr h$ for an invariant inner product. The ideal $\fr h$ commutes with $\fr t$. Since $H$ is connected and dense in $\bar H$, $\fr t$ is central in $\bar{\fr h}$. Transitivity gives $\bar{\fr g}=\fr t\ltimes\fr g$. Every generator of $\fr t$ acts by a compactly embedded derivation and annihilates the old isotropy. The first part of the proof of Proposition~\ref{prop81} applies successively to a basis of $\fr t$, using the compact closure at each averaging step. The auxiliary algebra acquires $\dim\fr t$ central lines and $e$ decreases by $\dim\fr t$. By \eqref{formula16} the two changes cancel.
\end{proof}

\begin{proof}[\textbf{Proof of Theorem~\ref{thm11}}]
After the effective reduction and Lemma~\ref{lem82}, we may use one fixed closed presentation for all the initial metrics. Write $\mathcal S(\mathcal L)=Y\times\RR^f$ with $Y$ having no Euclidean factor. We prove the more general assertion of the introduction concerning the initial metrics $g_i(0)$ with $\log B_i=o(\log U_i)$. In particular, the constant sequence gives the result for a fixed flow.

\medskip\noindent\textit{The initial time interval.}
The scalar curvature $R$ of each of these flows satisfies $R'=2\|\Ric^\sharp\|^2\ge2R^2/n$. Immortality rules out $R>0$, and integration gives $R(u)\ge-n/(2u)$ for $u>0$. Applying \cite[Theorem~1]{BoLaSi2019} to the interval $[u/2,u]$, we obtain
\begin{equation*}
 |\Rm(g_i(u))|\le C(n)\max\{2/u,R(u)-R(u/2)\}\le C'(n)/u .
\end{equation*}
In a fixed homogeneous frame the tensor $\Ric$ is polynomial in the entries of the metric and its inverse. The identity $\partial_ug^{-1}=2g^{-1}\Ric\,g^{-1}$ gives a common derivative bound $CB_i^p$ as long as $\|g_i\|+\|g_i^{-1}\|\le 2B_i$. By the first exit argument this last bound holds up to $u_i=B_i^{-M}$ for a fixed sufficiently large $M$, since $CB_i^{p-M}<B_i/2$. Put
\begin{equation*}
 \log s_i=\sqrt{\log B_i\,\log U_i}.
\end{equation*}
Integrating the curvature bound from $u_i$ to $s_i$ gives
\begin{equation*}
 \|g_i(s_i)\|+\|g_i(s_i)^{-1}\|
 \le 2B_i(s_i/u_i)^{C''(n)}\le s_i^{K}.
\end{equation*}
Here $\log B_i=o(\log s_i)$ and $\log s_i=o(\log U_i)$. Thus the family satisfies \eqref{formula15}.

\medskip\noindent\textit{Termination and cancellation.}
If \eqref{formula11} fails, apply Proposition~\ref{prop64}. The right endpoint stays equal to $U_i$ on a subsequence. Each step increases the dimension of the effective group by one. This dimension is bounded by $n(n+1)/2$, since a Killing field is determined by its value and skew covariant derivative at one point. After finitely many steps, say $m$, we obtain a fixed presentation satisfying \eqref{formula11}. Its isotropy has dimension $\dim\fr h+m$ and its Levi algebra has not changed up to isomorphism. By Proposition~\ref{prop81} it has a simply transitive subgroup $C$ and
\begin{equation*}
 \mathcal L\oplus\RR^m\simeq\fr c^{\RR}\oplus\RR^{m-e}.
\end{equation*}
In particular $X$ is diffeomorphic to $\RR^n$, since a simply connected solvable group is diffeomorphic to a vector space. This argument proves the topological conclusion before using smooth compactness of the rescaled metrics.

The identification of the tangent space with $\fr c$ is fixed. Hence \eqref{formula15} holds for the final family on $C$. By Proposition~\ref{prop71} its rescaled right endpoints converge to $\mathcal S(\fr c)$. Composing the finitely many comparisons from Proposition~\ref{prop64} gives pointed diffeomorphisms with bi-Lipschitz constants tending to one. The same estimates hold upon division by $U_i$. The original rescaled metrics therefore have the same pointed Gromov--Hausdorff limit along this subsequence.

By Lemma~\ref{lem23} and \eqref{formula16}, we have
\begin{equation*}
 Y\times\RR^{f+m}\simeq\mathcal S(\fr c)\times\RR^{m-e}
\end{equation*}
as Riemannian manifolds. The de Rham decomposition gives
\begin{equation}\label{formula22}
  \mathcal S(\fr c)\simeq Y\times\RR^{f+e},\qquad f+e\ge0 .
\end{equation}
The subgroup $C$ and the number $m$ may depend on the sequence. Both disappear from the right-hand side of \eqref{formula22}.

\medskip\noindent\textit{Smooth convergence of the flows.}
Fix $0<a<1<b$. The curvature estimate on $[a/2,b]$ for the rescaled original flows is independent of $i$. Since $X$ is diffeomorphic to $\RR^n$, \cite[Theorem~8.2]{BoLa2018} gives a uniform lower bound on the injectivity radius at time one. Shi's estimates and Hamilton's compactness theorem \cite{Sh1989,Ha1995} give pointed smooth precompactness on $[a,b]$. The distance comparison identifies every possible time-one limit with \eqref{formula22}. We may take a pointed isometry by transitivity. Forward and backward uniqueness for complete bounded-curvature flows \cite{ChZh2006,Ko2010} identify all the time slices by this same map. A diagonal argument gives convergence on compact subintervals of $(0,\infty)$. Since every subsequence admits a further subsequence with this limit, the full sequence converges.
\end{proof}

The proof also gives the isometry class in Theorem~\ref{thm13}. We give the algebraic construction in Sections~\ref{sec9} and~\ref{sec10}.

\begin{proof}[\textbf{Proof of Corollary~\ref{cor12}}]
Suppose that $g(t)$ is an immortal homogeneous Ricci flow on $M$. Let $G$ be the identity component of the isometry group of $(M,g(0))$. Since $M$ is connected, $G$ acts transitively on $M$. By uniqueness, $G$ preserves $g(t)$ for all $t\ge0$. The action lifts to an action of the universal covering group $\widetilde G$ on the universal cover $\widetilde M$ preserving the lifted flow $\widetilde g(t)$. Each $\widetilde G$-orbit is open, since the covering projection maps its tangent space onto the tangent space of $M$. Hence $\widetilde G$ acts transitively on $\widetilde M$. Taking $g_1(t)=g_2(t)=\widetilde g(t)$ in Theorem~\ref{thm11}, we obtain (ii).

Suppose that (ii) holds. By \cite[Theorem~2]{Be1978}, every homogeneous metric on $M$ has nonpositive scalar curvature. Hence every maximal homogeneous Ricci flow on $M$ is immortal by \cite[Corollary~4.3]{La2015}. This proves (iii). The implication (iii) $\Rightarrow$ (i) is clear.
\end{proof}

By Corollary~\ref{cor12}, we can also answer a question of B\"ohm \cite[p.~545]{Bo2015} concerning the dependence of the singularity type on the initial homogeneous metric.

\begin{corollary}\label{cor83}
Let $M^n$ be a connected homogeneous manifold. If its universal cover is diffeomorphic to $\RR^n$, every maximal homogeneous Ricci flow on $M$ is immortal and of Type~III. Otherwise every maximal homogeneous Ricci flow on $M$ develops a Type~I singularity in finite time.
\end{corollary}

\begin{proof}
By Corollary~\ref{cor12}, every maximal homogeneous Ricci flow on $M$ is immortal in the first case and has finite maximal time in the second case. The assertion now follows from \cite[Theorems~1 and~4]{Bo2015}.
\end{proof}

Let $M=G/H$ and denote by $\mathcal M^G_+$ the set of $G$-invariant metrics of positive scalar curvature. Billon proved that the dynamical Alekseevskii conjecture implies that $\mathcal M^G_+$ is either empty or contractible, and obtained this conclusion in dimension five \cite[Proposition~5.1 and Corollary~1.3]{Bi2025}. By Corollary~\ref{cor12}, the conclusion holds in every dimension. We recall Billon's argument. For a related approach, see \cite[Proposition~6.1]{Ar2026}.

Suppose that $\mathcal M^G_+$ is nonempty. By \cite[Theorem~2]{Be1978}, the universal cover of $M$ is not diffeomorphic to $\RR^n$. By Corollary~\ref{cor12} and \cite[Theorem~1.1]{La2015}, the scalar curvature of the flow $g(t)$ starting at any $G$-invariant metric $g$ tends to $+\infty$ at its finite maximal time. Put
\begin{equation*}
       \tau(g)=\inf\{t\ge0:\operatorname{scal}(g(t))\ge1\}.
\end{equation*}
We show that $\tau$ is continuous. Since $\frac{d}{dt}\scal(g(t))=2|\Ric|^2>0$ whenever $\scal(g(t))=1$, the assertion follows from the implicit function theorem if $\scal(g)<1$. If $\scal(g)>1$, then $\tau$ vanishes near $g$. When $\scal(g)=1$, the homogeneous Ricci flow equation is an ordinary differential equation on the cone of invariant metrics and has a local solution for both signs of time. Hence, for $h$ near $g$, the equation $\scal(h(t))=1$ determines a smooth function $t=t(h)$ near zero. By monotonicity, $\tau(h)=\max\{0,t(h)\}$.

It follows that $g\mapsto g(s\tau(g))$, $0\le s\le1$, gives a deformation retraction of both the convex cone of $G$-invariant metrics and $\mathcal M^G_+$ onto the set of $G$-invariant metrics of scalar curvature at least one. Hence $\mathcal M^G_+$ is contractible.

\medskip\noindent\textit{Varying the initial metric.}
Every compact family of immortal initial metrics satisfies \eqref{formula1} uniformly. Some control on the initial metrics is necessary. For a metric $g_{-1}$ of curvature $-1$ on $\RR^n$, $n\ge2$, take $g_i(0)=U_i g_{-1}$. Then $U_i^{-1}g_i(U_i)=(1+2(n-1))g_{-1}$, while the fixed initial metric $g_{-1}$ gives the limit $2(n-1)g_{-1}$. On the three-dimensional Heisenberg group one can see explicitly how the permitted growth depends on the group.

\medskip\noindent\textit{A family of initial metrics on $H_3$.}
Fix a reference orthonormal basis with $[X,Y]=Z$. For any inner product on this algebra, let $a>0$ be its bracket coefficient in an adapted orthonormal basis. Thus $a$ is the norm of the bracket as a map from the exterior square to the center. If the inner product and its inverse have norm at most $B$ with respect to the reference basis, then
\begin{equation*}
       a\ge\frac{|Z|}{|X\wedge Y|}\ge B^{-3/2}.
\end{equation*}
Under Ricci flow the eigenvalues of $\Ric^\sharp$ are $-a^2/2,-a^2/2,a^2/2$ as in Section~\ref{sec15}. Taking the logarithmic derivative of the central length divided by the horizontal area gives $(\log a)'=-3a^2/2$. In particular the squared bracket coefficient for $U_i^{-1}g_i(U_i s)$ is
\begin{equation*}
           U_i a_i(U_i s)^2
          =\frac{1}{3s+(U_i a_i(0)^2)^{-1}} .
\end{equation*}
If $B_i=o(U_i^{1/3})$, the right hand side tends to $1/(3s)$, the value for any fixed initial metric. Conversely, take the initial diagonal entries to be $b_i,b_i,b_i^{-1}$ with $b_i=U_i^{1/3}$. Then $U_i a_i(0)^2=1$, and the scalar curvature at $s=1$ is $-1/8$ in place of $-1/6$. Thus the exponent $1/3$ is sharp for this uniform bound on $H_3$.

\begin{corollary}\label{cor84}
Suppose that $X=G/H$ is simply connected, with $G$ connected and effective and $H$ compact. Suppose the radical of $\fr g$ is nilpotent. Write $\fr g=\fr s\ltimes\fr n$, let $\fr k$ be as in Section~\ref{sec4}, and set $d=\dim\fr k-\dim\fr h$. Then $d\ge0$ and every immortal $G$-invariant flow has time-one limit
\begin{equation*}
       \RR^d\times\mathcal S\big((\fr a_s+\fr n_s)\ltimes\fr n\big).
\end{equation*}
\end{corollary}
\begin{proof}
The isotropy injects into $\fr s=\fr g/\fr n$ with image in $\fr k$, proving the dimension inequality. The Iwasawa algebra acts on each lower central quotient of $\fr n$ with real diagonal characters since the split Cartan has real weights in every finite-dimensional representation. The positive root algebra has zero diagonal. The completely solvable algebra in the formula therefore needs no modification, and \eqref{formula22} gives the result.
\end{proof}

If $\fr n=V$ is abelian, the metric in Corollary~\ref{cor84} can be written directly. Write $\fr s=\fr k\oplus\fr p$ for the Cartan decomposition and let $S_{\rm sc}$ be the simply connected group of $\fr s$. Denote its infinitesimal action on $V$ by $\rho$. Choose an inner product $b$ on $V$ for which $\rho(\fr k)$ is skew and $\rho(\fr p)$ is symmetric. Such a product is obtained by averaging a Hermitian form over the compact simply connected group with Lie algebra $\fr k+i\fr p$ and restricting its real part. Put
\begin{equation}\label{formula23}
 q(X,Y)=B_{\fr s}(X,Y)+2\tr(\rho(X)\rho(Y)),\qquad X,Y\in\fr p .
\end{equation}
This is positive definite. Let $K_{\rm sc}$ be the connected subgroup with Lie algebra $\fr k$.

\begin{corollary}\label{cor85}
In Corollary~\ref{cor84} with $\fr n=V$, the limit is
\begin{equation*}
       \RR^d\times\big((S_{\rm sc}\ltimes V)/K_{\rm sc},q\oplus b\big).
\end{equation*}
Its maximal Euclidean factor has dimension $d+\dim V^{\fr s_{\rm nc}}$, where $\fr s_{\rm nc}$ denotes the sum of the noncompact simple ideals.
\end{corollary}
\begin{proof}
The solvable subgroup with Lie algebra $(\fr a_s+\fr n_s)\ltimes V$ acts simply transitively on the second factor. On the reductive complement $\fr p\oplus V$, we have $[\fr p,\fr p]\subseteq\fr k$, $[X,v]=\rho(X)v$ and $[V,V]=0$. The mean curvature vector vanishes. In the horizontal Ricci tensor the symmetric space contributes $-B_{\fr s}/2$ and the action contributes $-\tr(\rho(X)\rho(Y))$. The vertical block is $\frac12\sum_i[\rho(X_i),\rho(X_i)^*]=0$ for a $q$-orthonormal basis. The mixed block vanishes by the bracket relations. Thus the Ricci operator is $-\Id/2$ on $\fr p$ and zero on $V$. The endomorphism zero on the Iwasawa algebra and $\Id/2$ on $V$ is a derivation. The second factor is already a solvsoliton with the required normalization. Its solution at time $t$ is isometric to $(1+t)$ times this metric by the soliton equation, so Proposition~\ref{prop71} identifies its limit.

Any Euclidean direction in that factor is in the Ricci kernel $V$. For $X\in\fr p$ and $v\in V$, the Nomizu operators satisfy $\Lambda_X=0$ and $\Lambda_vX=-\rho(X)v$ by the Koszul formula. Hence $R(X,v)X=\rho(X)^2v$. A Euclidean direction is therefore killed by every $\rho(X)$, since these maps are symmetric. The Lie algebra generated by $\fr p$ is $\fr s_{\rm nc}$. Conversely the vectors it fixes give an orthogonal central direct factor of the simply transitive solvable group. The complementary subspace in the solvable algebra is an ideal, since the orthogonal complement of the fixed vectors in $V$ is invariant under $\rho(\fr s_{\rm nc})$. This proves the dimension formula.
\end{proof}

When $\fr n=0$, Corollary~\ref{cor85} gives the symmetric metric $B_{\fr s}|_{\fr p}$ and $d$ Euclidean directions. This is the limit in \cite[Theorem~C]{Ar2024b} without the orthogonality hypothesis on the initial metric.

\medskip\noindent\textit{Solvable groups.}
Let $G$ be a simply connected solvable Lie group with Lie algebra $\fr g$. To apply the convergence result for groups of real type, it suffices to remove part of the imaginary components of the adjoint characters. We show that the resulting group gives the same limit as the completely solvable modification. Write $\ell=\rho_\ell+i\eta_\ell$ for its adjoint characters. Set
\begin{equation*}
 B_{\RR}=\Span_{\RR}\{\rho_\ell\}\subset(\fr g/[\fr g,\fr g])^*
\end{equation*}
and choose a linear projection $p\colon(\fr g/[\fr g,\fr g])^*\to B_{\RR}$. We replace $\rho_\ell+i\eta_\ell$ by $\rho_\ell+i p\eta_\ell$.

Choose $Y$ as in Lemma~\ref{lem21}, generic also for the characters $\rho_\ell+i p\eta_\ell$. On the generalized $\ell(Y)$-eigenspace of $\ad Y$, put
\begin{equation*}
 J_0(x)=i(\eta_\ell-p\eta_\ell)(x)\Id,\qquad
 J_1(x)=i(p\eta_\ell)(x)\Id.
\end{equation*}
Denote by $\fr g_0$ the vector space $\fr g$ with bracket
\begin{equation*}
       [x,y]_0=[x,y]-J_0(x)y+J_0(y)x .
\end{equation*}

\begin{corollary}\label{cor86}
For any left-invariant initial metric on $G$, the blow-downs converge smoothly in the pointed sense to the same expanding soliton flow. Its time-one metric is isometric to
\begin{equation*}
       \mathcal S(\fr g_0)\simeq\mathcal S(\fr g^{\RR}).
\end{equation*}
In particular the limit is independent of $p$. If every adjoint eigenvalue is purely imaginary, $\fr g_0$ is nilpotent and the limit is flat if and only if $\fr g_0$ is abelian.
\end{corollary}

\begin{proof}
Since $p$ is linear, the labels $\eta_\ell-p\eta_\ell$ satisfy the same additive relations as the $\eta_\ell$. As in the proof of Lemma~\ref{lem21}, the $J_0(x)$ are commuting derivations with image in $[\fr g,\fr g]$ and $J_0$ vanishes on $[\fr g,\fr g]$. Hence $[\,\cdot,\cdot\,]_0$ is a Lie bracket. In a triangular basis its adjoint characters are
\begin{equation*}
                \ell_0=\rho_\ell+i p\eta_\ell .
\end{equation*}
If $\rho_\ell(x)=0$ for every $\ell$, then $(p\eta_\ell)(x)=0$ for every $\ell$. Thus $\ad_0 x$ is nilpotent whenever its spectrum is purely imaginary. It follows that $\fr g_0$ is of real type or abelian.

Since $Y$ belongs to the generalized zero eigenspace of $\ad Y$, we have $J_0(x)Y=0$. Hence $\ad_0Y=\ad Y-J_0(Y)$. Its generalized eigenspaces are the sums of the original spaces with the same character $\ell_0$. On each such sum, $J_1(x)$ acts by a scalar. Removing the remaining imaginary parts gives
\begin{equation*}
 [x,y]_0-J_1(x)y+J_1(y)x
      =[x,y]-J(x)y+J(y)x=[x,y]_{\RR}.
\end{equation*}
Consequently $(\fr g_0)^{\RR}=\fr g^{\RR}$.

Since $G$ is diffeomorphic to Euclidean space, the flow is immortal by Corollary~\ref{cor12}. For the action by left translations we have $\fr b=\fr g$ and $e=0$. By Theorem~\ref{thm11} and \eqref{formula22}, the time-one limit is $\mathcal S(\fr g^{\RR})$. Applying Lemma~\ref{lem23} to $\fr g_0$ gives the first assertion. If $B_{\RR}=0$, all adjoints of $\fr g_0$ are nilpotent. By Engel's theorem $\fr g_0$ is nilpotent. In the nonabelian case its limiting solvsoliton is nonflat by \cite[Theorem~A]{BoLa2019}.
\end{proof}

If $G$ admits a flat left-invariant metric, we can use this metric as the initial metric. Its flow is stationary and its blow-downs are Euclidean. By Corollary~\ref{cor86} we obtain the same limit for every left-invariant initial metric. Araujo proved this for $\theta$-adapted standard left-invariant metrics, where $\theta$ denotes the action on the abelian nilradical in the semidirect product decomposition of $\fr g$ \cite[Corollary~5.7]{Ar2026}. For instance, if $[Z,X]=Y$ and $[Z,Y]=-X$ with all other brackets zero, then $\fr g^{\RR}$ is abelian. In the standard flat metric the norm of the bracket for $g(t)/t$ grows as $\sqrt t$, although all the rescaled spaces are isometric to $\RR^3$.

\begin{example}\label{exa87}
We give an example with purely imaginary adjoint eigenvalues and nonflat limit. Let $J=E_{12}+E_{23}$ on $\CC^3$. Consider the simply connected solvable group $\RR^2\ltimes\CC^3$ with infinitesimal action
\begin{equation*}
            A_{(x,y)}=(x+y)i\Id+xJ+yJ^2 .
\end{equation*}
Here $B_{\RR}=0$ and the two actions on $\fr g_0$ are $J$ and $J^2$. Give the two generators of $\RR^2$ length $\sqrt6$, take them orthogonal to each other and to $\CC^3$, and use the standard real inner product on $\CC^3$. We compute the Ricci operator of this nilpotent metric Lie algebra.

Put $A_1=J/\sqrt6$ and $A_2=J^2/\sqrt6$. The horizontal block has entries $-\tr_{\RR}(A_i^*A_j)/2$ and the mixed block vanishes. On $\CC^3$ we have
\begin{equation*}
 \Ric^\sharp|_{\CC^3}
   =\tfrac1{12}\big([J,J^*]+[J^2,(J^2)^*]\big)
   =\tfrac16\diag(1,0,-1)
\end{equation*}
in complex coordinates. Thus in the real orthonormal basis, with the horizontal vectors first,
\begin{align*}
 6\Ric^\sharp&=\diag(-2,-1,1,1,0,0,-1,-1),\\
 6D&=\diag(1,2,4,4,3,3,2,2).
\end{align*}
The eigenvalue differences along the nonzero entries of $J$ and $J^2$ are $1/6$ and $2/6$, respectively. Hence $D$ is a derivation and $\Ric^\sharp=-\Id/2+D$. Write $g_*$ for this nilsoliton and let $g_\infty(s)$ be given by \eqref{formula3}. The flow on the nilpotent group starting at $g_*$ is $g_\infty(1+t)$. Since
\begin{equation*}
 (\varphi_T^{-1})^*\big(T^{-1}g_\infty(1+Ts)\big)=g_\infty(s+T^{-1}),
\end{equation*}
its time-one blow-down limit is $g_*$. By Corollary~\ref{cor86}, we obtain the same limit for every left-invariant initial metric on the original group. In particular $t\operatorname{scal}(g(t))\to-1/2$.
\end{example}

\section{An algebraic construction of the limiting soliton}\label{sec9}

In this section, we determine the metric on $\mathcal S(\mathfrak b^{\RR})$ from the structure constants. We first carry out the construction for an arbitrary completely solvable Lie algebra $\mathfrak t$. In Section~\ref{sec10} we apply it to $\mathfrak t=\mathfrak b^{\RR}$ and take account of the Euclidean factor.

By \cite[Proposition~4.3]{La2011b}, a nilsoliton and an abelian algebra of symmetric derivations determine a solvsoliton. In our case we have to find both the nilsoliton and the action on it. The nilradical of $\mathfrak t$ need not admit a nilsoliton. Moreover, the action of a complement to the nilradical may have a nonzero nilpotent part. We shall take a limit of the nilpotent bracket and the endomorphisms defining this action in the same basis.

Let $\mathfrak n$ be the nilradical of $\mathfrak t$ and set
\begin{equation*}
 \mathfrak a=\mathfrak t/\mathfrak n,\qquad
 r=\dim\mathfrak a,\qquad m=\dim\mathfrak n,\qquad
 \nu=[\,\cdot,\cdot\,]|_{\mathfrak n\times\mathfrak n}.
\end{equation*}
In particular, for the application to $\mathfrak b^{\RR}$ we compute the nilradical \emph{after} the modification. Removing a rotation can increase its dimension.

\begin{lemma}\label{lem91}
There is a linear section $X\mapsto\widehat X$ of $\mathfrak t\to\mathfrak a$ and an inner product on $\mathfrak n$ such that
\begin{equation}\label{formula24}
 A_X=\ad_{\widehat X}|_{\mathfrak n}=P_X+N_X,\qquad
 [P_X,P_Y]=[P_X,N_Y]=0
\end{equation}
for all $X,Y\in\mathfrak a$. The endomorphisms $P_X$ and $N_X$ are derivations of $\nu$, $P_X$ is symmetric and $N_X$ is nilpotent. The map $P\colon\mathfrak a\to\operatorname{Der}(\nu)$ is linear and injective.
\end{lemma}

\begin{proof}
By Lie's theorem, the adjoint representation is simultaneously triangular over $\CC$. All its characters are real on $\mathfrak t$. Their common kernel is $\mathfrak n$. Indeed, the kernel is an ideal whose adjoint representation consists of strictly triangular matrices. Conversely, for $V\in\mathfrak n$, $\ad_V$ maps $\mathfrak t$ into $\mathfrak n$ and is nilpotent there. We regard the characters as elements of $\mathfrak a^*$.

Adjoin the zero character and choose $U\in\mathfrak t$ so that distinct characters have distinct values at $U$ and
$(\lambda+\mu-\eta)(U)\ne0$ whenever $\lambda+\mu-\eta\ne0$ for three characters. Denote the generalized eigenspace of $\ad_U$ for $\lambda(U)$ by $V_\lambda$. By the derivation identity,
\begin{equation*}
 [V_\lambda,V_\mu]\subset V_{\lambda+\mu},
\end{equation*}
where a missing summand is zero. Since $\mathfrak a$ is abelian, $V_\lambda\subset\mathfrak n$ if $\lambda\ne0$. Thus $V_0$ maps onto $\mathfrak a$. Choose the section with image in $V_0$.

Each $A_X$ preserves $V_\lambda\cap\mathfrak n$. On this subspace set $P_X=\lambda(X)\Id$ and $N_X=A_X-P_X$. The bracket inclusion gives the derivation identity for $P_X$ and hence for $N_X$. To check nilpotency, observe that the spectral projections of $\ad_U$ are polynomials in $\ad_U$ and preserve the common triangular flag. On each one-dimensional subquotient of character $\lambda$, the projection onto $V_\lambda$ induces the identity. Thus $A_X$ and $P_X$ have the same diagonal entries on the induced flag of $\mathfrak n_{\CC}$. Finally, make the different summands orthogonal. The nonzero characters all occur on $\mathfrak n$, proving injectivity.
\end{proof}

In general $[\widehat X,\widehat Y]$ need not vanish. Hence we cannot assume that $N_X$ and $N_Y$ commute in \eqref{formula24}. We first make a change of basis which removes the brackets of two horizontal vectors.

Suppose $\nu\ne0$. Use the inner product of Lemma~\ref{lem91} and let $\beta$ be a symmetric representative of the stratum label of $\nu$ with $\tr\beta=-1$. Set
\begin{equation*}
 q=\tr\beta^2,\qquad \delta=\beta+q\Id_{\mathfrak n}.
\end{equation*}
Let $H_\beta$ be the subgroup of $\GL(\mathfrak n)$ commuting with $\beta$ and satisfying $\prod_d|\det h_d|^d=1$, where $h_d$ is the restriction to the $d$-eigenspace of $\beta$. By \cite[Propositions~4.9, 4.10 and Corollary~C.2]{BoLa2018}, we can choose the orthogonal conjugate of $\beta$ so that
\begin{equation}\label{formula25}
 \delta>0,\qquad
 \nu^0=\lim_{t\to\infty}\exp(-t\delta)\cdot\nu
 \quad\text{exists},\qquad 0\notin\overline{H_\beta\cdot\nu^0}.
\end{equation}
Here and below the closures are taken in the real vector spaces. In an orthonormal eigenbasis of $\delta$, the structure constant $\nu_{ij}^k$ is multiplied by $\exp(-t(\delta_k-\delta_i-\delta_j))$. Thus every nonzero coefficient satisfies $\delta_k\ge\delta_i+\delta_j$, and $\nu^0$ consists precisely of the coefficients for which equality holds.

By \cite[Corollary~4.11]{BoLa2018}, the derivations of $\nu$ preserve the filtration by the sums of the eigenspaces of $\delta$ with eigenvalues at least a given number. Since $P_X$ is symmetric, it preserves each eigenspace. In particular,
\begin{equation*}
 [P_X,\beta]=0,\qquad
 N_X^0=\lim_{t\to\infty}\exp(-t\delta)N_X\exp(t\delta)
\end{equation*}
exists and is the block diagonal part of $N_X$ with respect to $\delta$. Extend $\exp(-t\delta)$ by the identity on the chosen complement $\widehat{\mathfrak a}$. Since $[\widehat X,\widehat Y]\in\mathfrak n$ and $\delta>0$, the limit of the full bracket is
\begin{equation}\label{formula26}
 [X,Y]_0=0,\qquad [X,v]_0=(P_X+N_X^0)v,\qquad
 [u,v]_0=\nu^0(u,v),
\end{equation}
where $X,Y\in\mathfrak a$ and $u,v\in\mathfrak n$. The maps $N_X^0$ are nilpotent by passage to the limit. Both $P_X$ and $N_X^0$ are derivations of $\nu^0$. By the Jacobi identity for \eqref{formula26} and \eqref{formula24}, $[N_X^0,N_Y^0]=0$.

When $\nu=0$, take $\delta=\Id_{\mathfrak n}$, $\nu^0=0$ and $H_\beta=\GL(\mathfrak n)$ in the construction. Then \eqref{formula26} holds with $N_X^0=N_X$. In formulas involving $q^{-1}$ and $\beta/q$ we set both terms equal to zero in this case.

We next remove the nilpotent part of the action while keeping $P$ fixed. For a nilpotent Lie algebra admitting a nilsoliton, Jablonski \cite[Theorem~3.4]{Ja2010} showed that one can choose a nilsoliton metric by a change of basis preserving the eigenspaces of a prescribed family of symmetric derivations. Here we allow a degeneration of the nilpotent Lie algebra itself. Put
\begin{equation*}
 J=\{h\in H_\beta:hP_X=P_Xh\ \text{for all } X\in\mathfrak a\}.
\end{equation*}
Fix a basis $X_1,\ldots,X_r$ of $\mathfrak a$ and write $N_i^0=N_{X_i}^0$. The group $J$ acts on brackets by change of basis and on the $r$ endomorphisms by simultaneous conjugation. We use the sum of the squared norms on this direct sum. For a nilpotent bracket $w$ let $M_w=\Ric_w^\sharp$, so that
\begin{equation*}
 4\tr(M_w B)=\langle\pi(B)w,w\rangle
\end{equation*}
for every endomorphism $B$. The identity for skew-symmetric $B$ follows from orthogonal invariance.

\begin{proposition}\label{prop92}
Every vector of least norm in the closure of $J\cdot(\nu^0,N_1^0,\ldots,N_r^0)$ has the form $(w,0,\ldots,0)$. If $\nu\ne0$, then
\begin{equation}\label{formula27}
 w\ne0,\qquad 4M_w=\|w\|^2\beta .
\end{equation}
In this case $w$ can also be obtained by minimizing the norm in $\overline{J\cdot\nu^0}$ alone. All the resulting brackets are conjugate under $J\cap O(\mathfrak n)$.
\end{proposition}

\begin{proof}
The closed set contains a vector $(w,R_1,\ldots,R_r)$ of least norm. The $R_i$ are pairwise commuting nilpotent derivations of $w$. They also commute with $\delta$ and each $P_X$. These properties are closed and are preserved by the action. If $\nu\ne0$, then $w\ne0$ by \eqref{formula25}.

Fix $k$ and take $B=[R_k,R_k^*]$. Since $\delta$ and $P_X$ are symmetric, $B$ commutes with them. In the nonzero bracket case we also have $\tr(\beta B)=\tr([\beta,R_k]R_k^*)=0$. Thus $B$ is in the Lie algebra of $J$. Differentiating the squared norm along $\exp(tB)$ and dividing by two, we obtain
\begin{equation}\label{formula28}
\begin{aligned}
 0&=\langle\pi(B)w,w\rangle+\sum_i\langle[B,R_i],R_i\rangle\\
  &=\|\pi(R_k^*)w\|^2+\sum_i\|[R_k^*,R_i]\|^2 .
\end{aligned}
\end{equation}
Indeed, $\pi(B)=[\pi(R_k),\pi(R_k)^*]$ and $\pi(R_k)w=0$. The same calculation on endomorphisms uses $[R_k,R_i]=0$. Taking $i=k$ in \eqref{formula28}, we see that $R_k$ is normal. Since it is nilpotent, $R_k=0$. This holds for every $k$.

Suppose now that $\nu\ne0$. Each of $\delta$ and $P_X$ is a symmetric derivation of $w$. For such a derivation $C$ and any endomorphism $B$, we have
\begin{equation*}
 4\tr(M_w[C,B])=\langle[\pi(C),\pi(B)]w,w\rangle=0.
\end{equation*}
Thus $M_w$ commutes with $\beta$ and all $P_X$. By minimality, it is orthogonal to the symmetric endomorphisms in this common centralizer which are orthogonal to $\beta$. Consequently $M_w$ is a multiple of $\beta$. Since $4\tr M_w=-\|w\|^2$ and $\tr\beta=-1$, we obtain \eqref{formula27}.

The groups $H_\beta$ and $J$ are closed under transpose and the two factors of the polar decomposition belong to the same group as the original element. The actions above preserve adjoints. To realize the groups faithfully we may adjoin their defining representation on $\mathfrak n$ and give each vector an extra component equal to zero. In particular, the real minimal vector theorem applies \cite[Theorem~1.1]{BoLa2020}. For $J$ and for $H_\beta$, the derivative of the squared norm of $w$ vanishes in every symmetric direction in the respective Lie algebra by \eqref{formula27}. By convexity along each such one-parameter subgroup, $w$ is a minimal vector for both actions. The unique closed orbit in $\overline{J\cdot\nu^0}$ therefore contains $w$, and its minimal vectors form one $(J\cap O(\mathfrak n))$-orbit. If $\nu=0$, the first component is zero throughout.
\end{proof}

Set $W=(\mathfrak n,w_\infty)$, where
\begin{equation}\label{formula29}
 w_\infty=\left(\frac{2}{q\|w\|^2}\right)^{1/2}w,\qquad
 D_{\mathfrak n}=\frac12\left(\Id_{\mathfrak n}+\frac{\beta}{q}\right)
\end{equation}
if $\nu\ne0$, and set $w_\infty=0$, $D_{\mathfrak n}=\Id_{\mathfrak n}/2$ otherwise. We use the inner product fixed in Lemma~\ref{lem91} on $W$. By \eqref{formula27} and the fact that $\delta$ is a derivation of $w$, we have
\begin{equation*}
 \Ric_W^\sharp=-\tfrac12\Id_W+D_{\mathfrak n},\qquad
 D_{\mathfrak n}\in\operatorname{Der}(W),\qquad [D_{\mathfrak n},P_X]=0.
\end{equation*}
In particular the normalization in \eqref{formula29} fixes the scale of the nilsoliton.

Define a positive definite bilinear form $G$ on $\mathfrak a$, a linear form $b$ and a vector $H_m$ by
\begin{equation}\label{formula30}
 G(X,Y)=\tr(P_XP_Y),\qquad b(X)=\tr P_X,\qquad
 2G(H_m,X)=b(X).
\end{equation}
The positivity follows from Lemma~\ref{lem91}. If $\mathfrak a=0$, we omit all horizontal terms.

\begin{proposition}\label{prop93}
The time-one model $\mathcal S(\mathfrak t)$ is given by the metric Lie algebra
\begin{equation}\label{formula31}
 \mathfrak l_0=\mathfrak a\ltimes_P W,\qquad
 g_*^0=2G\oplus\langle\,\cdot,\cdot\,\rangle_W.
\end{equation}
Its nilradical is $W$ and its soliton derivation is
\begin{equation}\label{formula32}
 D_0=0_{\mathfrak a}\oplus(D_{\mathfrak n}-P_{H_m}).
\end{equation}
\end{proposition}

\begin{proof}
The nilpotent ideal $W$ is the nilradical. Indeed, each $P_X$ preserves the lower central series of $W$, whereas $\ad_v|_W$ strictly increases the filtration degree for $v\in W$. Thus $P_X+\ad_v|_W$ has the same eigenvalues as $P_X$. For $X\ne0$, at least one of them is real and nonzero. This argument also shows that $\mathfrak l_0$ is completely solvable.

The construction of the metric and the derivation in \eqref{formula31} and \eqref{formula32} is Lauret's construction \cite[Proposition~4.3]{La2011b} with constant $-1/2$. We include the calculation to fix the normalization. The mean curvature vector is $H_m$ by \eqref{formula30}. The horizontal bracket vanishes and the maps $P_X$ are symmetric. Substituting into \eqref{formula7}, we obtain
\begin{equation*}
 \Ric(X,Y)=-\tr(P_XP_Y)=-\tfrac12g_*^0(X,Y),\qquad
 \pr_W\Ric^\sharp|_W=\Ric_W^\sharp-P_{H_m}.
\end{equation*}
Here the second expression denotes the compression to $W$. For $v\in W$ we have
\begin{equation*}
 \Ric(X,v)=-\tfrac12\tr(P_X^*\ad_v|_W)=0 ,
\end{equation*}
since $P_X^*=P_X$ preserves the lower central series and $\ad_v$ increases its filtration degree. Hence $\Ric^\sharp=-\Id/2+D_0$. Since $D_{\mathfrak n}-P_{H_m}$ is a derivation of $W$ commuting with all $P_X$, its extension by zero is a derivation of $\mathfrak l_0$.

It remains to show that this solvsoliton occurs in the limit of the flow on $\mathfrak t$. By \eqref{formula26} and Proposition~\ref{prop92}, its bracket belongs to the closure of the $\GL(\mathfrak t)$-orbit of the bracket of $\mathfrak t$. Indeed, extend $J$ by the identity on $\mathfrak a$ and then use a scalar change of basis on $W$ for \eqref{formula29}. Both changes keep the action $P$ fixed.

We verify the stratum condition as well. For $\nu\ne0$, the nilpotent brackets $\nu$ and $w_\infty$ belong to the same stratum. In fact $\delta$ is a derivation of $w_\infty$, and $w_\infty$ is a nonzero $H_\beta$-minimal vector by the proof of Proposition~\ref{prop92}. Thus the zero weight condition and semistability in \eqref{formula25} hold for $w_\infty$. By \cite[Theorem~C.1]{BoLa2018}, the two full brackets have the common stratum label
\begin{equation*}
 \frac{1}{1+rq}
 \begin{pmatrix}-q\Id_{\mathfrak a}&0\\0&\beta\end{pmatrix}.
\end{equation*}
When $\nu=0$ and $r>0$, the same theorem gives the common label $(-\Id_{\mathfrak a}\oplus0_W)/r$.

Every nonabelian completely solvable Lie algebra is of real type. By \cite[Theorem~4.2 and Remark~5.6]{BoLa2019}, the solvsoliton in this stratum and orbit closure is unique up to an orthogonal change of basis and scaling. The soliton constant $-1/2$ fixes the scale, since a nonzero multiple of the identity cannot be a derivation of a nonabelian Lie algebra. If $r=0$ and $\nu=0$, the model is Euclidean.
\end{proof}

\begin{corollary}\label{cor94}
Up to a constant change of basis, the bracket in \eqref{formula31} is obtained from that of $\mathfrak t$ by a diagonal one-parameter group $\exp(-tL)$, where the weights of $L$ vanish on the complement in Lemma~\ref{lem91} and are positive integers on $\mathfrak n$.
\end{corollary}

\begin{proof}
By \cite[Theorem~1.1]{BoLa2020}, there is a symmetric $\alpha$ in the Lie algebra of $J$ such that $\exp(t\alpha)\cdot(\nu^0,N_1^0,\ldots,N_r^0)$ tends to a point of the closed orbit. If the orbit is already closed, take $\alpha=0$. By Proposition~\ref{prop92} and uniqueness of the closed orbit, the limit belongs to $J\cdot(w,0,\ldots,0)$.

Extend $\delta$ and $\alpha$ by zero on $\mathfrak a$. They commute, so we can diagonalize them in a common orthonormal basis. For sufficiently large $c$, $L=c\delta-\alpha$ is positive definite on $\mathfrak n$. For each nonzero structure constant of the original bracket with $\delta_k-\delta_i-\delta_j>0$, we can also arrange that $L_k-L_i-L_j>0$. On the remaining coefficients $\exp(-tL)$ acts as $\exp(t\alpha)$. Thus this single limit gives the required bracket up to the final change of basis. The equalities and strict inequalities specifying the zero and positive weight differences and the signs of the entries of $L$ have rational coefficients. Choose a rational solution and clear denominators.
\end{proof}

Nikolayevsky \cite[Theorem~5]{Ni2011} obtained a degeneration with integral weights for the action of the group associated with the pre-Einstein derivation of a nilpotent Lie algebra. Here we apply the real orbit theorem to the bracket and the endomorphisms in \eqref{formula26} together. This allows us to include the brackets of horizontal and vertical vectors in the same degeneration.

\begin{remark}\label{rem95}
The starting algebra in Corollary~\ref{cor94} is the completely solvable modification. For example, let $[X,v]=(\Id+J_0)v$ on $\RR X\ltimes\RR^2$, where $J_0$ is rotation through $\pi/2$. The Killing form vanishes since $\tr((\Id+J_0)^2)=2\tr J_0=0$. This polynomial identity holds on the entire orbit closure. For the modification $[X,v]=v$, the Killing form takes the value $2$ on $(X,X)$. Thus even in dimension three the modified bracket may lie outside the orbit closure of the original one.
\end{remark}

\section{The soliton derivation and the Euclidean factor}\label{sec10}

In this section, we compute the Euclidean factor and the spectrum of the soliton derivation. We also give an Einstein criterion which does not require the computation of the limiting bracket.

We use the notation of Section~\ref{sec9} with $\mathfrak t=\mathfrak b^{\RR}$. Thus $r=\dim\mathfrak a$, $m=\dim\mathfrak n$ and $G,b$ are given by \eqref{formula30}. Recall that $e=\dim\mathfrak k-\dim\mathfrak h$ is computed in the effective presentation.

\begin{lemma}\label{lem101}
Let $S$ be a simply connected completely solvable Lie group with a left-invariant metric. The tangent space at the identity to its maximal Euclidean factor is
\begin{equation}\label{formula33}
 F=\mathfrak z(\mathfrak l)\cap[\mathfrak l,\mathfrak l]^\perp,\qquad
 \mathfrak l=\operatorname{Lie}(S).
\end{equation}
\end{lemma}

\begin{proof}
By the de Rham decomposition, left translations induce a transitive action on the Euclidean factor, say $\RR^d$. Its infinitesimal image $\mathfrak u\subset\mathfrak{so}(d)\ltimes\RR^d$ is completely solvable. Its projection to $\mathfrak{so}(d)$ is abelian, being compactly embedded and solvable. Put $V=\mathfrak u\cap\RR^d$. For $(A,x)\in\mathfrak u$, the restriction of its adjoint to $V$ is $A|_V$, which is skew-symmetric and has real spectrum. Hence $A|_V=0$. For $(A,x),(B,y)\in\mathfrak u$, their bracket is a translation by $Ay-Bx$. This vector belongs to $V$ and is orthogonal to $V$. Thus $\mathfrak u$ is abelian.

A transitive abelian group of Euclidean isometries acts by translations. Indeed, every element has constant displacement since it commutes with the transitive group. Thus all parallel fields on $S$ are left-invariant. If the left-invariant field with value $v$ is parallel, it is Killing, so $\ad_v$ is skew-symmetric. Complete solvability gives $\ad_v=0$. The Koszul formula now yields $2\langle\nabla_x v,y\rangle=\langle[y,x],v\rangle$. This proves both inclusions in \eqref{formula33}.
\end{proof}

Applying Lemma~\ref{lem101} to \eqref{formula31}, we obtain
\begin{equation}\label{formula34}
 F_0=\{v\in W:w_\infty(v,\cdot)=0,\quad
             v\perp[W,W],\quad P_Xv=0\ \text{for all }X\in\mathfrak a\}.
\end{equation}
Indeed, any central vector belongs to the nilradical, and $\langle v,P_Xu\rangle=\langle P_Xv,u\rangle$. The orthogonal complement of $F_0$ is an ideal since it contains $[\mathfrak l_0,\mathfrak l_0]$. Write $f=\dim F_0$. By the identification in Section~\ref{sec8}, we obtain the final metric Lie algebra and its nilradical as the orthogonal direct sums
\begin{equation}\label{formula35}
 \mathfrak l=(\mathfrak l_0\ominus F_0)\oplus\RR^{f+e},\qquad
 \operatorname{nilrad}(\mathfrak l)=(W\ominus F_0)\oplus\RR^{f+e}.
\end{equation}
Here $\ominus$ denotes the orthogonal complement inside the indicated space. The first summand in the nilradical formula follows by intersecting the nilradical of a direct sum with its first ideal.

\begin{proposition}\label{prop102}
Let $D$ be the symmetric derivation defined by $\Ric^\sharp=-\Id/2+D$ on \eqref{formula35}. In addition to $r$ horizontal zeros, take the numbers
\begin{equation}\label{formula36}
 \tfrac12+\frac{d}{2q}-\lambda(H_m)
\end{equation}
with the dimensions of the simultaneous eigenspaces for $\beta$ and $P_X$, where the respective eigenvalues are $d$ and $\lambda(X)$ for all $X\in\mathfrak a$. If $\nu=0$, omit $d/(2q)$. Add $e$ to the multiplicity of $1/2$, decreasing it if $e<0$. The resulting multiset is the spectrum of $D$. Moreover,
\begin{equation}\label{formula37}
 4\|D\|^2=2\tr D=m-\frac1q-b^tG^{-1}b+e .
\end{equation}
The term $b^tG^{-1}b$ is zero for $r=0$. If the model is nonflat, it is Einstein if and only if the right hand side of \eqref{formula37} vanishes.
\end{proposition}

\begin{proof}
By \eqref{formula29} and \eqref{formula32}, the restriction of $D_0$ to a simultaneous eigenspace is given by \eqref{formula36}. On $F_0$ the Ricci tensor vanishes, so $D_0|_{F_0}=\Id/2$. Thus the change in \eqref{formula35} affects only the multiplicity of $1/2$.

For the norm calculation, we first note that $P_{H_m}$ is the orthogonal projection of $D_{\mathfrak n}$ onto $P(\mathfrak a)$ with respect to the trace inner product. In fact $\pi(P_X)w_\infty=0$, so $\tr(\Ric_W^\sharp P_X)=0$. By \eqref{formula30},
\begin{equation*}
 \tr(D_{\mathfrak n}P_X)=\tfrac12 b(X)=\tr(P_{H_m}P_X).
\end{equation*}
From $\tr\beta=-1$ and $\tr\beta^2=q$ we obtain
\begin{equation*}
 4\|D_{\mathfrak n}\|^2=2\tr D_{\mathfrak n}=m-1/q,\qquad
 4\|P_{H_m}\|^2=2\tr P_{H_m}=b^tG^{-1}b .
\end{equation*}
Subtracting these identities and using the orthogonal projection formula, we obtain \eqref{formula37} for $D_0$ with $e=0$. Each Euclidean line contributes one to both $4\|D\|^2$ and $2\tr D$, proving the formula for $D$. In the nonflat case $\mathfrak l$ is nonabelian. If $\Ric^\sharp$ is scalar, then so is $D$, whence $D=0$. The converse is immediate.
\end{proof}

Taking the trace of the soliton equation and using $\dim\mathfrak l=r+m+e$, we obtain
\begin{equation*}
 \operatorname{scal}(g_*)=-\tfrac12\left(r+\frac1q+b^tG^{-1}b\right).
\end{equation*}
In particular, the flat case is exactly $r=0$ and $\nu=0$. The flow on the simply connected group with Lie algebra $\mathfrak l$ is $g_\infty(s)=s\,\Phi_s^*g_*$, where $(d\Phi_s)_1=\exp(-(\log s)D)$. This gives the static metric when $D=\Id/2$.

\begin{proof}[\textbf{Proof of Theorem~\ref{thm13}}]
By Section~\ref{sec8}, the time-one limit is obtained from $\mathcal S(\mathfrak b^{\RR})$ by changing the Euclidean dimension from $f$ to $f+e$. Proposition~\ref{prop93}, \eqref{formula34} and \eqref{formula35} determine the metric and Proposition~\ref{prop102} gives the assertions on the derivation and the Einstein condition.

We explain how to make the construction finite for real algebraic input. To pass to the effective pair, start with $I_0=\mathfrak h$ and iterate $I_{j+1}=\{x\in I_j:[\mathfrak g,x]\subset I_j\}$. The stationary subspace is the largest ideal of $\mathfrak g$ contained in $\mathfrak h$. Take the quotient by this ideal. The radical is the Killing orthogonal complement of $[\mathfrak g,\mathfrak g]$ by Cartan's criterion. A Levi complement, a Cartan involution on it and a maximal abelian subspace of the $(-1)$-eigenspace can be chosen by polynomial equations, rank conditions and positivity. Taking the positive restricted root spaces for a regular element then gives an Iwasawa decomposition. The modification of $\mathfrak b$ and the splitting in Lemma~\ref{lem91} use triangularization, generalized eigenspaces and linear equations.

When $\nu\ne0$, the possible diagonal representatives for $\beta$ can be read off from the proof of \cite[Lemma~8.1]{BoLa2020}. In dimension $m$, take the points of least norm in the convex hulls of all nonempty subsets of the weights $\varepsilon_k-\varepsilon_i-\varepsilon_j$, $i<j$, with $\varepsilon_i$ the standard coordinate vectors. Indeed, at a critical bracket with diagonal moment map, the moment map is a convex combination of the weights in the support and is orthogonal to their pairwise differences. These points are rational since each is the orthogonal projection of zero onto the affine span of a face with rational vertices.

For each candidate use an orthogonal change of basis and test \eqref{formula25}. In addition to the weight inequalities, the last condition says that $\|h\cdot\nu^0\|^2\ge c$ for some $c>0$ and every $h\in H_\beta$. To see that a candidate passing this test is a stratum label, minimize the norm in $\overline{H_\beta\cdot\nu^0}$. The minimum is nonzero. At a minimizing bracket the derivation $\delta$ is symmetric, so the moment map commutes with $\beta$. Its component perpendicular to $\beta$ in the centralizer vanishes by minimality. Taking traces gives the moment map $\beta$, and $\pi(\delta)$ annihilates the minimizing bracket. Hence it is critical by \cite[Lemma~7.2]{BoLa2020}. By the description of the strata in \cite[Section~4]{BoLa2018}, $\nu$ belongs to this stratum. By Proposition~\ref{prop92} we can then find $w\ne0$ satisfying \eqref{formula27} and
\begin{equation*}
 \text{for every }\epsilon>0\text{ there exists }j\in J
       \text{ with }\|j\cdot\nu^0-w\|^2<\epsilon.
\end{equation*}
Conversely, \eqref{formula27} makes every such $w$ minimal for $J$ by the same proof. Clearing denominators in the determinant relation and introducing variables for matrix inverses, these are first-order conditions over the reals. Quantifier elimination and sampling in nonempty semialgebraic sets \cite{BoCoRo1998} therefore suffice. If only the spectrum or the Einstein condition is required, \eqref{formula36} and \eqref{formula37} allow us to stop before computing $w$.
\end{proof}

We give three examples. The first illustrates why the endomorphisms and the bracket were considered together in Proposition~\ref{prop92}. The other two illustrate the two signs of $e$.

\smallskip
\noindent\textit{A degeneration of the bracket and the action.}
Let $\mathfrak n$ have basis $e_1,\ldots,e_8,z,w$ and nonzero brackets
\begin{equation*}
 [e_1,e_2]=[e_3,e_4]=z,\qquad
 [e_5,e_6]=[e_7,e_8]=[e_1,e_4]=w .
\end{equation*}
Extend by $X$ with $\ad_X|_{\mathfrak n}=P_X+N_X$, where
\begin{equation*}
 P_X=\operatorname{diag}(1,0,0,1,1,1,1,1,1,2),\qquad
 N_Xe_5=e_6
\end{equation*}
and $N_X$ vanishes on the other basis vectors. For $P_X$ the weights of the inputs add to the weight of the output on each bracket. For $N_X$ the only possible new input is $e_6$, whose bracket with every basis vector other than $e_5$ vanishes. Hence both are derivations.

Take $\beta=(-\Id_8/4)\oplus(\Id_2/2)$, so $q=1$ and $\nu^0=\nu$. Let $L$ be diagonal with entries $(1,3,3,1,1,3,2,2,4,4)$ on $\mathfrak n$ and $LX=0$. Since $\tr(\beta L|_{\mathfrak n})=0$ and $[L,P_X]=0$ on $\mathfrak n$, the restriction of $\exp(-tL)$ belongs to $J$. The coefficients of $[e_1,e_4]$ and of $N_Xe_5$ are both multiplied by $\exp(-2t)$. The other coefficients are unchanged. The remaining four vertical brackets define a bracket $\nu'$ with $M_{\nu'}=2\beta$ and $\|\nu'\|^2=8$. Thus $\nu'$ is a nonzero $H_\beta$-minimal vector. The uniqueness of the closed orbit gives $0\notin\overline{H_\beta\cdot\nu}$, verifying the choice of $\beta$.

By \eqref{formula29} all four limiting vertical coefficients are $1/2$. Since $G(X,X)=11$ and $b(X)=9$, we have $H_m=9X/22$. On the six-dimensional subspace of $\operatorname{span}\{e_1,\ldots,e_8\}$ where $P_X=\Id$, we obtain $D=(3/8-9/22)\Id=-3\Id/88$. In particular the derivation of the solvsoliton can have negative eigenvalues even though $D_{\mathfrak n}$ is positive definite.

\smallskip
\noindent\textit{A negative correction.}
Consider $(\RR\times\mathrm{SO}(2))\ltimes\RR^2$ with the usual dilation and rotation actions and isotropy $\mathrm{SO}(2)$. Since the transitive group is solvable, $e=-1$. In $\mathfrak b^{\RR}$ the rotation generator becomes central. On its three-dimensional abelian nilradical the dilation generator $A$ acts by $P_A=\operatorname{diag}(1,1,0)$. Thus $2G(A,A)=4$, $H_m=A/2$ and $D_0$ has a single nonzero eigenvalue $1/2$ on the line of the former rotation generator. By \eqref{formula35} this line is removed. The resulting metric is hyperbolic three-space of sectional curvature $-1/4$.

\smallskip
\noindent\textit{A positive correction.}
Let $G=\widetilde{\mathrm{SL}}(2,\RR)\ltimes\RR^2$ for the standard representation and $H=\{1\}$. Here $e=1$. Write $A=\operatorname{diag}(1,-1)/2$, $U=E_{12}$ and denote the standard basis of $\RR^2$ by $v_+,v_-$. In $\mathfrak b^{\RR}$ the nonzero brackets are
\begin{equation*}
 [A,U]=U,\qquad [A,v_\pm]=\pm v_\pm/2,\qquad [U,v_-]=v_+ .
\end{equation*}
On the nilradical, in the order $U,v_-,v_+$, we have $P_A=\operatorname{diag}(1,-1/2,1/2)$. Thus $2G(A,A)=3$, $H_m=A/3$. There is just one bracket weight, $\beta=\operatorname{diag}(-1,-1,1)$, and $q=3$. By \eqref{formula29}, the bracket coefficient in an orthonormal basis is $1/\sqrt3$, and $D_{\mathfrak n}=\operatorname{diag}(1/3,1/3,2/3)$. Subtracting $P_{H_m}$ gives $\operatorname{diag}(0,1/2,1/2)$.

Adding the Euclidean line $\RR Z$ and using the basis $A,U,v_+,v_-,Z$, we obtain
\begin{equation*}
 g_*=\operatorname{diag}(3,3,1,1,1),\qquad
 \Ric^\sharp_{g_*}=\operatorname{diag}(-1/2,-1/2,0,0,0).
\end{equation*}
This agrees with Corollary~\ref{cor85}. The Ricci kernel has dimension three. By \eqref{formula34}, the Euclidean factor has dimension one. In this example the whole center is $\RR Z$.

\section{Deck transformations and central translations}\label{sec11}

In this section, we determine the form of every equivariant subsequential limit under the assumption that the lifted flows converge. We also show that the multiplicities of the collapsing directions in the eigenspaces of the soliton derivation are independent of the sequence.

Let $\pi:X\to M$ be the universal covering of a connected homogeneous manifold, $\Gamma$ its group of deck transformations and $o\in X$. For an immortal homogeneous Ricci flow $g(t)$ on $M$, set
\begin{equation*}
 h_\tau(s)=e^{-\tau}\pi^*g(e^\tau s),\qquad s>0 .
\end{equation*}
Suppose that the pointed flows $(X,h_\tau(s),o)$ converge smoothly to $(S,g_\infty(s),1)$ as $\tau\to\infty$, where $S$ is a simply connected completely solvable Lie group with Lie algebra $\mathfrak l$. We assume that $g_*=g_\infty(1)$ is a left-invariant metric with
\begin{equation*}
 \Ric_{g_*}^{\sharp}=-\tfrac12 I+D,\qquad D\in\operatorname{Der}(\mathfrak l).
\end{equation*}
In the Euclidean case, we take $S$ abelian and $D=I/2$. Put
\begin{equation*}
 Z=\mathfrak z(\mathfrak l),\qquad A=D|_Z,\qquad Z_\lambda=\ker(A-\lambda I).
\end{equation*}
We identify a subgroup of $S$ with the corresponding group of left translations.

In the collapsed case, the limiting local geometry can be studied by means of Riemannian groupoids as in \cite{Lo2007,BoLa2018}. For instance, Lott described the groupoid limits of finite-volume locally homogeneous immortal flows in dimension three in \cite[Proposition~5.16]{Lo2007}. Here we keep the global action of the deck group on the universal cover. The assumption of global homogeneity will be used to prove that every deck transformation has constant displacement.

We specify the convergence of the actions. Given $\tau_j\to\infty$, use time-independent pointed maps $\psi_j$ from exhausting domains in $S$ into $X$ realizing smooth convergence of the flows on compact positive time intervals. For a sequence $\gamma_j\in\Gamma$ we require
\begin{equation}\label{formula38}
 \sup_j d_{h_{\tau_j}(1)}(o,\gamma_j o)<\infty .
\end{equation}
We say that the actions converge to a closed group $L$ if every sequence satisfying \eqref{formula38} has a subsequence for which $\psi_j^{-1}\gamma_j\psi_j$ converges smoothly on compact sets, all such limits belong to $L$, and every element of $L$ is obtained along the given sequence. We allow $\gamma_j$ to vary with $j$. We identify two limits if a single pointed isometry of the limiting flows conjugates the two groups.

\begin{proposition}\label{prop111}
Under the above assumptions, every sequence $\tau_j\to\infty$ has an equivariantly convergent subsequence. Each limiting group is of the form $\exp E$ for a vector subspace $E\subset Z$ satisfying $AE\subset E$. The integers
\begin{equation*}
 m_\lambda=\dim(E\cap Z_\lambda)
\end{equation*}
are independent of the subsequence. For every $s>0$, the corresponding pointed Gromov--Hausdorff limit on $M$ is $S/\exp E$ with the quotient metric induced by $g_\infty(s)$. The limiting action and the metric quotient along this subsequence are unchanged on passing to a fixed connected finite cover of $M$.
\end{proposition}

To prove the proposition we first describe the action of a change of scale on the possible limiting groups. Write $K=\Isom(S,g_*)_1$. By forward and backward uniqueness \cite{ChZh2006,Ko2010}, an isometry at time one between two such flows is an isometry at all positive times. Indeed, on each compact time interval in $(0,\infty)$ containing $1$ the flows are complete and have bounded curvature. In particular, $K$ is also the group of pointed isometries of the limiting flow.

\begin{lemma}\label{lem112}
Every subsequential limit of the actions consists of central translations. The compact group $K$ acts on $Z$ by orthogonal maps commuting with $A$. If the limiting group along $\tau_j$ is $\exp B$ for a closed additive subgroup $B\subset Z$, then along $\tau_j+u_j$, where $u_j\to u\in\RR$, the limiting group is conjugate under $K$ to $\exp(e^{-uA}B)$.
\end{lemma}

\begin{proof}
A connected transitive group preserving the flow lifts to a connected transitive group of isometries of the lifted flow by taking the universal cover of the acting group. Indeed, the lifted action is locally transitive at each point, and $X$ is connected. It normalizes the discrete group $\Gamma$, hence commutes with each $\gamma\in\Gamma$. Therefore $d_{h_\tau(s)}(x,\gamma x)$ is independent of $x$.

For any fixed $R>0$, the image of the $g_*$-ball of radius $2R$ under $\psi_j$ contains the $h_{\tau_j}(1)$-ball of radius $R$ about $o$ for all large $j$. Indeed, by smooth convergence on the larger closed ball, a curve from $o$ reaching the boundary of its image has length at least $(1-o(1))2R$. For a sequence satisfying \eqref{formula38}, the images of a frame at $o$ under the $\gamma_j$ lie, in the convergence charts, over a fixed compact set. Passing to a subsequence, we obtain convergence of these frames. By the formula for an isometry in normal coordinates we have smooth convergence on a neighborhood of the base point. Continuing along finite chains of normal balls gives convergence on compact sets. In this argument the images of a fixed ball lie in a uniformly bounded ball by \eqref{formula38}. The same argument applies to the inverses, so the limit is an isometry of $S$. Since the maps are independent of time, they preserve all $g_\infty(s)$. The limiting isometry has constant displacement at time one.

A simply connected completely solvable group is exponential. By \cite[Theorem~2.5 and Corollary~2.7]{Wo2017}, the isometries of bounded displacement of $(S,g_*)$ are precisely the central translations. The center of $S$ is $\exp Z$. In fact, if $\exp x$ is central, then $\exp(\ad x)=I$, and $\ad x$ has only real eigenvalues, so $\ad x=0$. Conjugation by $k\in K$ preserves the group of central translations. On differentiating its action at $1$, we obtain the restriction of $(dk)_1$ to $Z$. It commutes with $A$ by invariance of the Ricci tensor.

In particular, a limiting isometry is determined by the image of $1$. To see that a limit group always exists after passing to a subsequence, pull back $\Gamma o$ by $\psi_j$ and intersect the resulting set with a closed $g_*$-ball of radius $R_j\to\infty$ contained in the domain of $\psi_j$. Take a subsequential limit of these closed sets, where convergence means uniform convergence of the distance functions on compact sets. Such a subsequence exists since the distance functions are $1$-Lipschitz and vanish at $1$. The limit is the distance to its zero set, as is seen by taking limits of nearest points in bounded balls. Every bounded sequence of orbit points has all its limit points in this set, and each point of the set is approximated along the whole subsequence. By the preceding argument the corresponding translations converge whenever their values at $1$ converge. Taking products and inverses shows that the translations so obtained form a closed subgroup. The choice of $R_j$ has no effect on the limit. Two choices of convergence charts differ in the limit, after passing to a further subsequence, by an element of $K$. This follows by applying the same frame argument to the transition maps between the two pulled back metrics.

Let $\phi_u$ be the automorphism of $S$ with $(d\phi_u)_1=e^{-uD}$. By the soliton equation and uniqueness,
\begin{equation*}
 g_\infty(s)=s\phi_{\log s}^*g_*,\qquad
 e^{-u}g_\infty(e^us)=\phi_u^*g_\infty(s).
\end{equation*}
For the times $\tau_j+u_j$ we may thus use $\psi_j\circ\phi_{-u_j}$ as convergence maps. Condition \eqref{formula38} is equivalent at the two scales since $u_j$ is bounded and the metrics at times $1$ and $e^{u_j}$ are uniformly equivalent. The latter follows from smooth convergence at the base point on compact positive time intervals and homogeneity. Conjugating translations by $\phi_{u_j}$ proves the assertion.
\end{proof}

\begin{proof}[\textbf{Proof of Proposition~\ref{prop111}}]
The first step is to rule out a discrete factor in the limiting group. The change of scale acts as a strict contraction on $Z$. Indeed, by the Ricci formula for a metric Lie algebra \cite[(21)--(22)]{La2011b}, for $z\in Z$ and an orthonormal basis $\{v_i\}$ of $(\mathfrak l,g_*)$ we have
\begin{equation}\label{formula39}
 \ip{Az}{z}=\tfrac12|z|^2+\tfrac14\sum_{i,j}\ip{[v_i,v_j]}{z}^2 .
\end{equation}
In particular, $A\ge I/2$.

Let $\mathcal L$ denote the set of all limit groups, written as closed subsets $\exp B$ of $S$ modulo $K$. We give the details of the compactness argument used below. The closed subsets of $S$ containing $1$ form a compact metric space for the convergence of distance functions just described. A compatible metric is obtained by summing the uniform distances on the balls of positive integral radii $j$, truncated at $1$ and multiplied by $2^{-j}$. This metric is $K$-invariant. Taking the minimum over $K$ gives a metric $d$ on the orbit space. Choose comparison maps for every sufficiently large $\tau$ and let $C_\tau$ be the class of the pulled back orbit in a ball of radius tending to infinity. By Lemma~\ref{lem112}, $\mathcal L$ is precisely the cluster set of $C_\tau$ at infinity. It is compact, and $d(C_\tau,\mathcal L)\to0$.

Write $[B]$ for the class of $\exp B$ and set
\begin{equation}\label{formula40}
 \Phi_u[B]=[e^{-uA}B].
\end{equation}
This defines a continuous action on $\mathcal L$. In fact, the exponential map is a homeomorphism and the linear maps in \eqref{formula40} and their inverses vary continuously. By Lemma~\ref{lem112}, for any $\tau_j\to\infty$ and $u_j\to u$ we have
\begin{equation*}
 C_{\tau_j}\to P\quad\Longrightarrow\quad C_{\tau_j+u_j}\to\Phi_u P .
\end{equation*}
In particular, given $P,Q\in\mathcal L$, $h>0$ and $\epsilon>0$, we can find $P=P_0,\ldots,P_m=Q$ in $\mathcal L$ and $u_i\in[h,2h]$ such that
\begin{equation}\label{formula41}
 d(\Phi_{u_i}P_i,P_{i+1})<\epsilon,\qquad 0\le i<m .
\end{equation}
Indeed, by compactness there are $\delta>0$ and $\tau_0$ such that if $\tau\ge\tau_0$, $R\in\mathcal L$ and $d(C_\tau,R)<\delta$, then $d(C_{\tau+v},\Phi_v R)<\epsilon/2$ for every $v\in[h,2h]$. Otherwise we could take convergent subsequences and contradict the preceding implication. Take $\delta<\epsilon/2$ and increase $\tau_0$ so that the distance to $\mathcal L$ is less than $\delta$ thereafter. Choose a time after $\tau_0$ with $C_\tau$ within $\delta$ of $P$, and a later time at least $h$ away with the corresponding class within $\delta$ of $Q$. Divide the intervening interval into intervals of lengths in $[h,2h]$ and at each interior division point choose a class in $\mathcal L$ within $\delta$ of the corresponding $C_\tau$. This proves \eqref{formula41} without any continuity assumption on the choice of charts.

Consequently, if $\mathcal U$ is a nonempty relatively open subset of $\mathcal L$ such that
\begin{equation}\label{formula42}
 \Phi_u\overline{\mathcal U}\subset\mathcal U\qquad (h\le u\le 2h),
\end{equation}
then $\mathcal U=\mathcal L$. Otherwise the compact image of $[h,2h]\times\overline{\mathcal U}$ would have positive distance from $\mathcal L\setminus\mathcal U$, contrary to \eqref{formula41}.

Put $r=\min_{[B]\in\mathcal L}\dim B^0$, where $B^0$ is the identity component. By the closed subgroup theorem, $B^0$ is a vector subspace and $B\cap(B^0)^\perp$ is discrete. Suppose that the linear span of some $B$ has dimension at least $k=r+1$. For $\delta>0$, let $\mathcal U$ consist of the classes for which $B$ contains $k$ linearly independent vectors of norm less than $\delta$. This is relatively open, and by \eqref{formula39} and \eqref{formula40} it is nonempty. By considering a group for which $\dim B^0=r$, we see that for small $\delta$ it is a proper subset of $\mathcal L$.

We claim that each group in $\overline{\mathcal U}$ contains $k$ independent vectors of norm at most $3k^2\delta$. Let $[B_j]\to[B]$ with $[B_j]\in\mathcal U$ and choose representatives converging to $B$. The $k$ short vectors generate a lattice in their span $V_j$ of covering radius at most $k\delta/2$, by rounding the coefficients in this basis. For an orthonormal basis $e_1^j,\ldots,e_k^j$ of $V_j$, choose lattice vectors $w_i^j$ satisfying
\begin{equation*}
 |w_i^j-2k^2\delta e_i^j|\le k\delta/2 .
\end{equation*}
For $a\in\RR^k$, the norm of $\sum_i a_i w_i^j$ is at least $(2k^2-k^{3/2}/2)\delta |a|$. Thus, after passing to a subsequence, their limits are independent and belong to $B$. This proves the claim. Choose $h$ such that $3k^2e^{-h/2}<1$. Then \eqref{formula42} holds, a contradiction. Hence $\dim\operatorname{span} B\le r$ for every $[B]\in\mathcal L$. Since $\dim B^0\ge r$, each $B$ is an $r$-dimensional vector subspace $E$.

Next we prove the invariance under $A$. Let $P_E$ be the orthogonal projection onto $E$. Since $K$ commutes with $A$ on $Z$, the function $f([E])=\tr(AP_E)$ is well defined. Along $E(u)=e^{-uA}E$, put $P=P_{E(u)}$. Differentiating $P e^{-uA}v=e^{-uA}v$ for $v\in E$ gives $P'P=-(I-P)AP$. Since $P'$ is symmetric and $P'=P'P+PP'$, we obtain
\begin{equation*}
 \frac{d}{du}f([E(u)])=-2\|(I-P)AP\|^2 .
\end{equation*}
The values of $f$ on $A$-invariant planes form a finite set, since each is a sum of $r$ eigenvalues of $A$. If $f$ strictly decreases along an orbit, choose $c$ between two of its values and outside this finite set. Then $\mathcal U=\{f<c\}$ is nonempty and proper, and \eqref{formula42} holds for every $h>0$. This is impossible. Hence $AE\subset E$ on $\mathcal L$. The action \eqref{formula40} is now trivial, so \eqref{formula41} implies that every continuous integer-valued function on $\mathcal L$ is constant. Applying this to $\tr(P_EP_{Z_\lambda})$ proves the assertion about the multiplicities.

We pass to the quotient at a fixed $s>0$. The distance between the images of $x,y\in X$ is
\begin{equation*}
 \inf_{\gamma\in\Gamma}d_{h_{\tau_j}(s)}(x,\gamma y).
\end{equation*}
If both points lie in a ball of radius $R$ about $o$, it suffices to take elements moving $o$ by at most $4R+1$ at time $s$. These elements satisfy \eqref{formula38}, since the metrics at times $s$ and $1$ are uniformly equivalent. Taking limits of almost minimizing elements gives the lower bound by the distance in $S/\exp E$. Approximating any prescribed translation in $\exp E$ gives the reverse bound. The argument applies to convergent sequences of representatives, hence the distances converge uniformly on compact sets. Every point in a quotient ball of radius $R$ has a representative in a covering ball of radius $R+1$. This proves pointed Gromov--Hausdorff convergence.

Finally, let $\Gamma'\subset\Gamma$ have finite index $m$. The action on the cosets gives $\gamma^{m!}\in\Gamma'$ for all $\gamma\in\Gamma$. For $z\in E$ approximate the translation by $\exp(z/m!)$ by deck transformations along the same sequence. Their $m!$-th powers approximate translation by $\exp z$. Thus the limiting action is unchanged. The preceding distance argument applies also to $\Gamma'$.
\end{proof}

\begin{corollary}\label{cor113}
Under the assumptions of Proposition~\ref{prop111}, if one sequence of blow-downs of $M$ converges in the pointed smooth sense in the original dimension, the full family converges in this sense to $(S,g_\infty(s),1)$.
\end{corollary}

\begin{proof}
By the dimension of the distance limit we have $r=0$ along that sequence, and hence along every sequence by Proposition~\ref{prop111}. We show that the least displacement at $o$ of a nonidentity deck transformation tends to infinity. Otherwise, along some sequence a nonidentity $\gamma_j$ has bounded displacement at time one. After passing to a subsequence its displacement tends to zero since the limiting group is trivial. If any positive powers move $o$ by at least a fixed $\epsilon>0$ along a subsequence, take the first such power. Its displacement tends to $\epsilon$, a contradiction. Thus the entire cyclic orbit of $o$ lies in a ball of radius tending to zero. This orbit is finite by proper discontinuity. In the smoothly converging covers there is a uniform strongly convex ball about $o$ on which all squared distance functions to points sufficiently near $o$ are strictly convex. The sum of squared distances to the orbit has a unique global minimum there, since outside the ball its value exceeds the value at $o$ for large $j$. The minimum is fixed by $\gamma_j$, contrary to freeness.

It follows that every ball of fixed radius in the cover embeds isometrically in the quotient for all sufficiently large times. The same argument applies on compact positive time intervals by uniform equivalence of the metrics there. Projecting the covering convergence maps proves the assertion.
\end{proof}

If each $m_\lambda$ is either zero or $\dim Z_\lambda$, Proposition~\ref{prop111} already determines $E$. More generally, conjugacy suffices when $K$ acts transitively on the product of the corresponding Grassmannians. In a repeated eigenspace, knowledge of the multiplicity alone need not determine the plane up to conjugacy. In the next two sections we follow the plane for a fixed flow.

\section{Fixed symmetries and central lattices}\label{sec12}

In this section, we find a single simply transitive solvable group on $X$ and a fixed central lattice in this group. We approximate the lifted metrics by left-invariant metrics whose error in the normalized Ricci flow equation tends to zero faster than every negative power of $t$.

Let $X$ be the universal cover of $M$, and let $\Gamma$ be its group of deck transformations. We fix the initial metric throughout this section. Denote by $N$ the normalizer of $\Gamma$ in $\Isom(X,\widetilde g(0))$ and set $G=N^0$. Every isometry of $M$ lifts to an element of $N$. Hence $N$ acts transitively on $X$. Its identity component also acts transitively since its orbits are open. Taking $o\in X$, we have $N=G N_o$, where $N_o$ is compact, so $N/G$ is finite. The stabilizer $H=G_o$ is compact and connected. Since $G$ is connected and normalizes the discrete subgroup $\Gamma$, it commutes with every element of $\Gamma$. In particular,
\begin{equation*}
             \Gamma_0=\Gamma\cap G\subset Z(G)\cap Z(\Gamma),\qquad
             [\Gamma:\Gamma_0]<\infty .
\end{equation*}
Thus $Z(\Gamma)$ has finite index in $\Gamma$. By Schur's theorem \cite[Theorem~10.1.4]{Ro1996}, the commutator subgroup $[\Gamma,\Gamma]$ is finite. By Corollary~\ref{cor12}, the universal cover of $M$ is contractible. Since $M$ is a finite-dimensional aspherical manifold, its fundamental group is torsion-free \cite[Lemma~3.1]{Lu2010}. Hence $[\Gamma,\Gamma]=\{1\}$ and $\Gamma$ is abelian.

By uniqueness, $G$ preserves the lifted metrics at all times. Theorems~\ref{thm11} and~\ref{thm13} give the hypothesis on the covering flow in Proposition~\ref{prop111}. By the finite index assertion of that proposition, it suffices to determine the limiting action of $\Gamma_0$. We use this subgroup since its elements belong to the center of the transitive group $G$.

Set $q(t)=t^{-1}\widetilde g(t)$ for $t\ge1$. We write $O(t^{-\infty})$ for a quantity which is $O_L(t^{-L})$ for every $L>0$. With respect to any fixed basis of $T_oX$, the norms of $q(t)$ and $q(t)^{-1}$ are bounded by a power of $t$. Indeed, this follows by integrating the Type III estimate. Consequently the above decay condition on a tensor is unchanged if we use the norm of $q(t)$.

By Proposition~\ref{prop64}, we can increase the isotropy at prescribed times. The additional circles may depend on the sequence of times, and the maps used in that proposition need not preserve $\Gamma_0$. We first identify the infinitesimal symmetries by means of a linear map defined on the original Lie algebra.

Write $\fr q=\fr g/\fr n=\fr s\oplus\fr a$, where $\fr n$ is the nilradical. Use the composition series $F_p$ of $\fr n_{\CC}$, its quotients $V_p$, and the characters $\chi_p$ in \eqref{formula10}. Recall that the map $\Xi=(\chi_p)_p$ is injective on $\fr a$. With the notation of \eqref{formula11}, set
\begin{equation*}
               d=\dim\fr k+\dim\fr a_0,\qquad
               \fr a_0=\ker(\operatorname{Re}\Xi|_{\fr a}).
\end{equation*}
Let $\mathcal J$ be the space of derivations $B$ of $\fr g$ preserving the $F_p$ and annihilating $\fr z(\fr g)$ such that, for some $(y,z)\in\fr s\oplus\fr a_0$, the induced maps on $\fr q$ and $V_p$ are
\begin{equation*}
          \ad_{\fr q} y,\qquad \rho_p(y)+\chi_p(z)I,
\end{equation*}
respectively. The pair is unique. Taking commutators shows that $\mathcal J$ is a Lie algebra and that $p(B)=(y,z)$ defines a homomorphism. Its kernel acts by strictly triangular matrices in a basis adapted to the filtration, with last quotient $\fr q$. Moreover, $\ad\fr h\subset\mathcal J$.

For a $G$-invariant metric $q$ let $q^+$ be the inner product on $\fr g$ equal to $-B_{\fr g}$ on $\fr h$ and to $q$ on $\fr m=\fr h^{\perp_{B_{\fr g}}}$, with the two spaces orthogonal. Fix reference inner products on $\mathcal J$ and $\Sym^2\fr g^*$. Define
\begin{equation}\label{formula43}
 \mathcal B(q)B=q^+(B\,\cdot,\cdot)+q^+(\cdot,B\,\cdot),
 \qquad P(q)=\mathcal B(q)^*\mathcal B(q).
\end{equation}

\begin{lemma}\label{lem121}
We have $\dim\ker\mathcal B(q)\le d$. If $\dim\mathcal J>d$ and $\|q\|+\|q^{-1}\|\le t^C$, the $(d+1)$-st eigenvalue of $P(q)$ in increasing order is bounded below by $ct^{-C_1}$ for constants $c,C_1>0$ independent of $q$ and $t\ge1$.
\end{lemma}

\begin{proof}
Choose a Cartan decomposition $\fr s=\fr k\oplus\fr p$. The subspace $p^{-1}(\fr p\oplus0)$ has codimension at most $d$ in $\mathcal J$. For $B$ in this subspace, $\tr B^2\ge0$. In fact the trace is the sum of the traces of the squares on $\fr q$ and the $V_p$. On each of these quotients the action of $\fr p$ is self-adjoint for a suitable Hermitian inner product, obtained by averaging over the compact real form $\fr k+i\fr p$. It follows that
\begin{equation*}
    \|B\|_{q^+}^2
       =2\|\Sym_{q^+}B\|_{q^+}^2-\tr B^2
       \le \tfrac12\|\mathcal B(q)B\|_{q^+}^2 .
\end{equation*}
Comparison with the fixed norms costs at most a power of $t$. The assertions follow from the min-max principle.
\end{proof}

\begin{lemma}\label{lem122}
At every sufficiently large $t$ there is a $G$-invariant metric $q^b$ on $X$ such that
\begin{equation}\label{formula44}
            q^b-q(t)=O(t^{-\infty}),\qquad
            \dim\ker\mathcal B(q^b)=d .
\end{equation}
The kernel is the sum of $\ad\fr h$ and an abelian subalgebra annihilating $\fr h$.
\end{lemma}

\begin{proof}
Fix any sequence $t_j\to\infty$. As in the proof of Theorem~\ref{thm11}, apply Proposition~\ref{prop64} successively until the terminal presentation satisfies \eqref{formula11}. We use the prescribed endpoints $t_j$ at every step, passing to subsequences as necessary. We pull back the terminal metric and action through the comparisons, starting with the last one. At each step the pointed comparison normalizes the transitive group of that step. Hence the resulting metric $q^b_j$ is invariant under the original $G$, and the relative error with respect to $q(t_j)$ is $O(t_j^{-\infty})$. Indeed the errors are of this order at each of the finitely many steps and the conjugacies are exact pullbacks.

We explain how to recover the additional symmetries in $\mathcal J$. In particular, we must separate the original imaginary characters from new characters arising in the enlargement. After the pullbacks the terminal pair has the form
\begin{equation*}
                \fr g'=\fr g\rtimes\fr w,\qquad
                \fr h'=\fr h\oplus\fr w .
\end{equation*}
Here $\fr w$ is spanned by the added circle generators. Each generator annihilates the preceding isotropy, including all earlier generators. Moreover, its action on the preceding algebra is a polynomial in a single inner derivation, with zero constant term. This follows from the spectral projections in the construction of the periodic derivation by interpolation on the generalized eigenspaces, with zero assigned to the cluster at zero. More precisely, if the comparison induces the automorphism $F$ on the preceding algebra, the generator pulls back by the rule
\begin{equation*}
 F^{-1}P(\ad x)F=P(\ad(F^{-1}x)).
\end{equation*}
We transport the last extension first and then pull back the entire enlarged pair at each preceding step. It follows by induction that the generators preserve the original ideal $\fr g$, preserve every $F_p$ and vanish on $\fr z(\fr g)$. On $\fr q$ they act trivially on its center and by inner derivations on $\fr s$. For the induction, the assertion for a new generator follows by applying its polynomial to the action of an element of the preceding algebra. In particular, we do not require the individual comparison maps to preserve the original flag.

For $A\in\fr g'$, let $y\in\fr s$ be the unique element such that $A$ induces $\ad_{\fr q}y$ on $\fr q$. Subtracting a lift of $y$ from $A$, we obtain an element whose bracket with $\fr g$ lies in $\fr n$. Since $\fr n$ acts trivially on each $V_p$, the action of this element on $V_p$ commutes with that of $\fr g$. By Schur's lemma, $A$ acts on $V_p$ by $\rho_p(y)+\lambda_p I$. Taking traces, we see that each $\lambda_p$ vanishes on commutators. Thus we obtain a homomorphism
\begin{equation*}
          p'\colon\fr g'\longrightarrow \fr s\oplus\CC^m,\qquad
          A\longmapsto (y,(\lambda_p)_{p=1}^m),
\end{equation*}
where $m$ is the number of factors and $\CC^m$ is considered as a real abelian algebra. Its image is $\fr s\oplus A'$ with $A'\supset\Xi(\fr a)$, since the image of $\fr g$ itself is $\fr s\oplus\Xi(\fr a)$.

The kernel of $p'$ is the nilradical $\fr n'$ of $\fr g'$. Indeed, every element of the kernel acts trivially on the successive quotients $V_p$, $\fr g/\fr n$ and $\fr g'/\fr g$. Hence its adjoint is nilpotent. Conversely, a nilpotent ideal has zero projection to $\fr s$, and its elements act nilpotently on each $V_p$. Thus all the $\lambda_p$ vanish on this ideal.

We now determine the characters of the center $A'$ of $\fr g'/\fr n'$. Since $\Xi$ is injective on $\fr a$, we have $\fr n'\cap\fr g=\fr n$. As $\fr g'/\fr g$ is abelian, it follows that
\begin{equation*}
                  [\fr g',\fr n']\subset\fr g\cap\fr n'=\fr n .
\end{equation*}
Thus $\fr n'/\fr n$ is a trivial $\fr g'$-module. Each $F_p$ is $\fr g'$-invariant. Since $V_p$ is irreducible as a $\fr g$-module, it is also irreducible as a $\fr g'$-module. By the Jordan--H\"older theorem, the composition factors of $\fr n'_{\CC}$ are the $V_p$ together with $\dim(\fr n'/\fr n)$ trivial factors. On $V_p$ the action of $A'$ is given by its $p$-th coordinate. Hence the subspace corresponding to $\fr a_0$ for the terminal presentation is $A'\cap i\RR^m$.

By \eqref{formula11} there is a maximal compactly embedded subalgebra $\fr k'$ of $\fr s$ such that $p'(\fr h')=\fr k'\oplus(A'\cap i\RR^m)$. Intersecting with $p'(\fr g)=\fr s\oplus\Xi(\fr a)$, we obtain
\begin{equation*}
 p'(\fr h)\subset p'(\fr h')\cap p'(\fr g)=\fr k'\oplus\Xi(\fr a_0).
\end{equation*}
Since the action is effective and the isotropy is compact, $p'$ is injective on $\fr h'$. Let $\fr h_0$ be the inverse image of this intersection in $\fr h'$. Then $\fr h\subset\fr h_0$ and $\dim\fr h_0=d$. By the definition of $p'$, the adjoint action of $\fr h_0$ on $\fr g$ is faithful and takes values in $\mathcal J$. Its elements are skew-symmetric with respect to $(q_j^b)^+$, since the added generators annihilate $\fr h$, preserve its Killing-orthogonal complement and preserve the terminal metric. By Lemma~\ref{lem121}, this action identifies $\fr h_0$ with $\ker\mathcal B(q_j^b)$. The asserted decomposition now follows from $\fr h_0=\fr h\oplus(\fr h_0\cap\fr w)$.

Finally, consider the distance in the reference norm from $q(t)$ to the set of all metrics with the asserted kernel. If this distance failed to be $O(t^{-\infty})$, one could choose a sequence violating one of the power bounds. The preceding construction along a subsequence gives a contradiction. Taking a metric within $e^{-t}$ of the infimum gives \eqref{formula44}.
\end{proof}

We next show that the kernels in Lemma~\ref{lem122} converge without passing to a subsequence. This is the step that allows us to keep one solvable action for the remainder of the proof.

\begin{lemma}\label{lem123}
There is a fixed $d$-dimensional Lie subalgebra $\fr t\subset\mathcal J$ of the form $\fr t=\ad\fr h\oplus\fr c$, where $\fr c$ is central in $\fr t$ and annihilates $\fr h$, such that $\exp\fr c$ has compact closure and
\begin{equation}\label{formula45}
                \mathcal B(q(t))B=O(t^{-\infty})\qquad (B\in\fr t).
\end{equation}
\end{lemma}

\begin{proof}
Let $\Pi(q)$ be the reference orthogonal projection onto the sum of the eigenspaces of $P(q)$ corresponding to its $d$ smallest eigenvalues. We take $\Pi=0$ if $d=0$ and $\Pi=I$ if $\dim\mathcal J=d$. Otherwise Lemmas~\ref{lem121} and~\ref{lem122} separate these eigenvalues from the rest along the entire segment from $q(t)$ to $q^b$. Indeed the variation of $P$ on this segment is $O(t^{-\infty})$. In the integral formula for $\Pi$ we can take the circle of radius $ct^{-C_1}/3$ about zero. The resolvent on the circle has norm $O(t^{C_1})$. Differentiating the integral once and twice shows that both derivatives of $\Pi$ are bounded by powers of $t$.

Let a dot denote differentiation in $\tau=\log t$. The normalized equation is $\dot q=\mathcal R(q)=-q-2\operatorname{ric}_q$. The homogeneous Ricci formula shows that $\mathcal R$ and its differential have polynomial bounds on the segment. At $q^b$ we have
\begin{equation*}
                        d\Pi_{q^b}(\mathcal R(q^b))=0.
\end{equation*}
In fact the derivations in the kernel preserve $\fr h$ and generate isometries at $q^b$. The short time solution starting at $q^b$ preserves all these symmetries by uniqueness. The kernel cannot increase in dimension by Lemma~\ref{lem121}, so the projection is constant along this solution. By the mean value estimate and \eqref{formula44},
\begin{equation*}
        \frac{d}{d\tau}\Pi(q(t))=O(t^{-\infty}),\qquad
        \Pi(q(t))-\Pi_\infty=O(t^{-\infty}),
\end{equation*}
where the second estimate follows by integration. No differentiable choice of $q^b$ is required.

Set $\fr t=\operatorname{im}\Pi_\infty$. Since $\Pi(q^b)-\Pi(q(t))=O(t^{-\infty})$, the kernels in Lemma~\ref{lem122} converge to $\fr t$. This proves \eqref{formula45} by the polynomial bound on $\mathcal B$. In particular $\fr t$ is a Lie algebra preserving $\fr h$, with $\ad\fr h$ an ideal and $[\fr t,\fr t]\subset\ad\fr h$.

To prove compactness, project $q(t)^+$ in a fixed norm onto the linear space of symmetric forms for which a fixed basis of $\fr t$ is skew. The distance to this space is bounded by a constant times the sum of the errors in the defining linear equations. By \eqref{formula45} it is $O(t^{-\infty})$. Since the smallest eigenvalue of $q(t)^+$ has a polynomial lower bound, the projection is positive definite for large $t$. Thus $\fr t$ preserves a common inner product. With the invariant inner product $-\tr(B_1 B_2)$ on $\fr t$, the orthogonal complement $\fr c$ of $\ad\fr h$ is a central ideal. For $B\in\fr c$ and $Z\in\fr h$ we have $\ad(BZ)=[B,\ad Z]=0$. Hence $BZ=0$ by $\fr h\cap\fr z(\fr g)=0$.
\end{proof}

\begin{proposition}\label{prop124}
There is a fixed simply connected solvable Lie group $U$ acting simply transitively on $X$ and a family of left-invariant metrics $q_0(t)$ on $U$ with the following properties. The group $U$ is either abelian or of real type. Identifying $U$ with $X$ by the orbit map at $o$, we have
\begin{equation}\label{formula46}
        q_0-q=O(t^{-\infty}),\qquad
        \dot q_0=-q_0-2\operatorname{ric}_{q_0}+O(t^{-\infty}).
\end{equation}
The first estimate holds at $o$ in a fixed frame and uniformly on $X$ in relative norm. Under the same identification $\Gamma_0$ acts by a fixed discrete group of central translations $\exp\Lambda$. For each $z\in\Lambda$,
\begin{equation}\label{formula47}
                      |z|_{q_0(t)}\le C_z t^{-1/2}.
\end{equation}
\end{proposition}

\begin{proof}
Let $C=\overline{\exp\fr c}$. By Lemma~\ref{lem123}, $C$ is a compact connected group of automorphisms of $\fr g$ fixing $\fr h$ pointwise. These automorphisms act on $G$ and on $X$. Indeed the inverse image of $H$ in the simply connected covering group of $G$ is connected since $X$ is simply connected. The integrated automorphisms preserve this inverse image and its normal core, which is the kernel of the covering homomorphism by effectiveness. Thus they descend to $G$.

Average $q(t)$ over the fixed group $C$ and denote the resulting $G$-invariant metric by $q_0(t)$. The distance from a symmetric form to the $C$-invariant forms is bounded by a fixed constant times the sum of the norms of its infinitesimal variations under a basis of $\fr c$. Indeed these variations form a fixed linear map whose kernel consists of the invariant forms. Hence \eqref{formula45} gives the first estimate in \eqref{formula46}, including the uniform relative estimate by transitivity. Applying the same averaging operator to $\mathcal R(q(t))$ gives the second estimate, since $\mathcal R(q_0(t))$ is invariant and the differential of $\mathcal R$ has a polynomial bound.

We construct the simply transitive group using $\fr c$ itself, irrespective of the dimension of its compact closure. The map $p$ is injective on $\fr t$, since a nilpotent skew-symmetric matrix vanishes. The projection of $p(\fr t)$ to $\fr s$ is compactly embedded, as follows from its action on the quotient of $\fr g$ by $\fr n$. By the dimension of $\fr t$,
\begin{equation*}
                    p(\fr t)=\fr k_0\oplus\fr a_0
\end{equation*}
for a maximal compactly embedded subalgebra $\fr k_0$ of $\fr s$. Put $\fr g^+=\fr g\rtimes\fr c$ and $\fr h^+=\fr h\oplus\fr c$. These are the acting algebra and its isotropy at $o$. The map
\begin{equation*}
       \Phi\colon\fr g^+\longrightarrow\fr q,\qquad
       \Phi(x,B)=\bar x+p(B)
\end{equation*}
is a surjective homomorphism, since $B$ acts on $\fr q$ by $\ad_{\fr q}p(B)$. Its restriction to $\fr h^+$ is an isomorphism onto $\fr k_0\oplus\fr a_0$. In fact $p(\ad Z)=\bar Z$ for $Z\in\fr h$. Also $\ker\Phi$ acts trivially on $\fr g^+/\fr g,\fr q$ and the $V_p$, so is nilpotent.

Choose an Iwasawa solvable complement $\fr i$ to $\fr k_0$ in $\fr s$ and a vector space complement $\fr a'$ to $\fr a_0$ in $\fr a$. Then
\begin{equation*}
             \fr u=\Phi^{-1}(\fr i\oplus\fr a')
\end{equation*}
is a solvable subalgebra complementary to $\fr h^+$. Suppose the adjoint of $u\in\fr u$ on $\fr u$ has purely imaginary spectrum. Its action on the quotient $\fr i$ shows that the split Cartan component of $\Phi(u)$ vanishes, since the positive restricted roots span the dual of the split Cartan subalgebra. The remaining root component acts nilpotently on each $V_p$. As $\fr n\subset\fr u$, the real parts of the $\chi_p$ annihilate the $\fr a'$ component of $\Phi(u)$, which is therefore zero. Thus $u$ acts nilpotently on $\fr g^+/\fr g$, $\fr q$ and all $V_p$, and hence on $\fr u$. This proves the assertion on real type. For the simply connected group $U$ with Lie algebra $\fr u$, the orbit map to $X$ is a local isometry if we give $U$ the pullback left-invariant metric. Completeness and simple connectivity make it a global isometry for each $q_0(t)$.

It remains to identify the action of $\Gamma_0$. Let $\fr n_U$ be the nilradical of $\fr u$. Integrating the quotient map, we obtain a surjective homomorphism $\rho\colon U\to\fr u/\fr n_U$ onto a vector group. Since $U$ is simply connected and the quotient is contractible, the homotopy sequence shows that $N_U=\ker\rho$ is connected and simply connected. Any compact subgroup of $U$ lies in $N_U$ and hence is trivial, since $N_U$ is simply connected and nilpotent.

By construction, $C$ fixes $\fr z(\fr g)$ pointwise. Thus $Z(G)^0$ commutes with $U$ and acts by right translations of $U$. By effectiveness, $Z(G)^0$ has no nontrivial compact subgroup and hence is a vector group. For $a\in Z(G)$ the map $c\mapsto c(a)a^{-1}$ takes values in $Z(G)^0$ by connectedness of $C$. It is a homomorphism since $C$ fixes $Z(G)^0$ pointwise. By compactness of $C$ it is trivial. It follows that $\Gamma_0$ commutes with $U$ and acts by right translations preserving $q_0(t)$.

Suppose that right translation by $b\in U$ preserves a left-invariant metric. Composing with left translation by $b^{-1}$, we see that $\Ad(b^{-1})$ and hence $\Ad b$ are orthogonal. Triangularize $\ad\fr u$ over $\CC$ and regard its diagonal characters $\ell_j$ as linear forms on $\fr u/\fr n_U$. Their real parts span the dual of this quotient. Indeed, if all $\operatorname{Re}\ell_j$ vanish on the image of $X\in\fr u$, then $\ad X$ is nilpotent, since $U$ is either abelian or of real type. Hence all $\ell_j$ vanish on $X+\fr n_U$. The common kernel in $\fr u$ of the diagonal characters is $\fr n_U$ by triangularization.

Since $U$ is connected, write $b=\exp X_1\cdots\exp X_k$. In the same triangular basis the $j$-th diagonal entry of $\Ad b$ is
\begin{equation*}
     \prod_{i=1}^k \exp\bigl(\ell_j(X_i+\fr n_U)\bigr)
        =\exp\bigl(\ell_j(\rho(b))\bigr).
\end{equation*}
Its modulus is one for every $j$. Hence $\rho(b)=0$ and $b\in N_U$. Now write $b=\exp Z$ with $Z\in\fr n_U$. Since $\Ad b$ is both unipotent and orthogonal, it is the identity. As $\ad Z$ is nilpotent, we obtain $\ad Z=0$. Thus $\exp$ identifies $\fr z(\fr u)$ with $Z(U)$, and $\Gamma_0$ is identified with the group of central translations $\exp\Lambda$ for a fixed discrete subgroup $\Lambda\subset\fr z(\fr u)$.

Finally, for a $q_0$-orthonormal basis $\{e_i\}$, the Ricci formula at a central vector $z$ gives
\begin{equation*}
        \operatorname{ric}_{q_0}(z,z)
               =\tfrac14\sum_{i,j}q_0([e_i,e_j],z)^2\ge0.
\end{equation*}
By \eqref{formula46}, $\tfrac{d}{d\tau}|z|_{q_0}^2\le(-1+O(t^{-\infty}))|z|_{q_0}^2$. Integration proves \eqref{formula47}.
\end{proof}

By Proposition~\ref{prop124}, $\Gamma_0$ is isomorphic to a discrete subgroup $\Lambda$ of a finite-dimensional vector space. Hence $\Gamma_0$ is free abelian of rank $r=\dim\Span_{\RR}\Lambda$. Since $\Gamma_0$ has finite index in the torsion-free abelian group $\Gamma$, the latter is finitely generated and has the same rank. Thus $\pi_1(M)\simeq\Gamma\simeq\mathbb Z^r$. It remains to show that the limiting group of translations has dimension $r$ and to determine its position in the center.

\section{Convergence of the collapsing directions}\label{sec13}

In this section, we prove Theorem~\ref{thm14}. By Proposition~\ref{prop124}, we may work on a fixed simply connected solvable group $U$ with a lattice $\Lambda$ in a subspace of $\fr z(\fr u)$.

Let $z_1,\ldots,z_r$ be a $\mathbb Z$-basis of $\Lambda$. By \eqref{formula47}, each $z_j$ tends to zero in a moving orthonormal frame for $q_0(t)$. For $r>0$ the subspace spanned by these vectors is determined by the line through
\begin{equation*}
                       z_1\wedge\cdots\wedge z_r .
\end{equation*}
Thus we have to determine the direction of this exterior product in the same frame in which the Lie bracket converges. We first derive the equations for the bracket and the central vectors. The error in \eqref{formula46} enters both equations through a single endomorphism.

\subsection{The bracket and the central vectors}
Put $\tau=\log t$. From now on $\fr n$ denotes the nilradical of $\fr u$. Represent $q_0(t)$ in a moving orthonormal frame on a Euclidean space $V$. Denote by $\mu$ the bracket and by $z_j(\tau)$ the images of the basis vectors. For $A\in\End(V)$ write
\begin{equation*}
 \ip{M_\mu}{A}=\tfrac14\ip{\pi(A)\mu}{\mu},\qquad
 R_\mu=M_\mu-\tfrac12 B_\mu,\qquad S(A)=\tfrac12(A+A^t).
\end{equation*}
Here $B_\mu$ is the Killing form and $R_\mu$ is the modified Ricci operator denoted by $P_\mu$ in Section~\ref{sec7}. These quadratic formulas also define $R$ on skew bilinear maps. Let $H_\mu$ be given by $\ip{H_\mu}{x}=\tr\ad_\mu x$. In passing from $\Ric_\mu^\sharp$ to $R_\mu=\Ric_\mu^\sharp+S(\ad_\mu H_\mu)$, the inner derivation acts trivially both on the bracket and on every central vector. The skew part can be chosen by an orthogonal change of frame. Thus \eqref{formula46} gives, with primes denoting derivatives in $\tau$,
\begin{equation}\label{formula48}
  \mu'=-\pi(L)\mu,\qquad z_j'=-Lz_j,\qquad
  S(L)=\tfrac12 I+R_\mu+O(e^{-\delta\tau})
\end{equation}
for some $\delta>0$. The estimate in the generator $L$ controls both equations, including the one for the lattice vectors. In the abelian case one can choose $L=I/2+O(e^{-\delta\tau})$. The following reduction is needed for the nonabelian case.

\begin{lemma}\label{lem131}
If $U$ is nonabelian, then $\mu$ stays in a compact annulus. Its limit points belong to a single orthogonal orbit of solvsolitons in the stratum of $\fr u$. At each such point $w$, the endomorphism $I/2+R_w$ is a derivation.
\end{lemma}

\begin{proof}
By \eqref{formula46} and the polynomial bounds on $q$ and $q^{-1}$, the scalar curvatures of $q$ and $q_0$ differ by $O(t^{-\infty})$. This follows by differentiating the scalar curvature as a function of an invariant inner product on $G/H$. The first is bounded by the Type III estimate. For $r(\mu)=-\tr R_\mu$ we have $r(\mu)=-\scal_\mu-|H_\mu|^2$. By \eqref{formula17} on the orbit closure of $\fr u$, this bounds $\mu$. Taking the logarithmic derivative of its norm in \eqref{formula48}, we get
\begin{equation*}
        (\log|\mu|)'=\tfrac12+O(|\mu|^2)+O(e^{-\delta\tau}).
\end{equation*}
The right hand side is positive below a fixed sufficiently small norm for all large $\tau$. Thus $r(\mu)$ is bounded away from zero as well.

As in the proof of Proposition~\ref{prop71}, choose a frame in which $\zeta=k\cdot\mu$ belongs to a fixed $Q_\beta$ orbit. Indeed the generator changes to $kLk^{-1}-k'k^{-1}$, and the second term can be chosen so that the new generator is the block triangular representative of its symmetric part for the $\beta$-filtration. The perturbation of this representative is still $O(e^{-\delta\tau})$. Write $r=r(\zeta)$ and $\xi=\zeta/\sqrt r$. The differential of $\log v_\beta$ along the $Q_\beta$ action is a fixed linear functional on its Lie algebra. By \eqref{formula18} and \eqref{formula19}, with bounded errors in the generator as above, we have
\begin{align*}
 \big(\log(v_\beta(\zeta)^2r)\big)' &=-2r f(\xi)+O(e^{-\delta\tau}),\\
 (1/r)' &=-1/r+2\|R_\xi\|^2+O(e^{-\delta\tau}).
\end{align*}
The logarithm in the first equation has a lower bound by the same volume estimate. Hence $f(\xi)$ is nonnegative and integrable. Its derivative is bounded since $\zeta$ is bounded and $r$ is bounded away from zero. Thus $f(\xi)\to0$. By \cite[Proposition~5.5 and Theorem~4.2]{BoLa2019}, all limit points of $\xi$ are in the original stratum, have modified Ricci operator $\beta$ and belong to one orthogonal orbit. The second equation gives $r\to(2\|\beta\|^2)^{-1}$. We conclude by \cite[Proposition~4.4]{BoLa2019}.
\end{proof}

\subsection{Removal of the imaginary parts}
We need a positive semidefinite Killing form in order to write $R_\mu$ as a moment map. Even on a group of real type the Killing form can have a negative direction. For example, if $J_0$ is an orthogonal complex structure on an abelian plane, the action $I+2J_0$ gives $\tr((I+2J_0)^2)=-6$. In eliminating these rotations we must also control the change of frame on every $z_j$. We assume for the moment that $U$ is nonabelian.

Choose a flag of adjoint-invariant subspaces in the nilradical, with irreducible successive quotients. In an adapted orthonormal frame write $V=\mathfrak n\oplus\mathfrak a$, where $\mathfrak n$ is the nilradical and $\mathfrak a$ is the last block. By orthogonal triangularization of the transport in \eqref{formula48}, we may keep this flag fixed and take $L$ block upper triangular with symmetric diagonal blocks. For a symmetric matrix $T$ let $\U(T)$ have the same diagonal blocks as $T$, twice its blocks above the diagonal and zero blocks below the diagonal. Thus $L=L(\mu)+O(e^{-\delta\tau})$, where $L(\mu)=I/2+\U(R_\mu)$. The same change of frame is applied to each $z_j$.

Write $\ell_l=\rho_l+i\eta_l$ for the adjoint characters on the fixed abstract quotient $A=\fr u/\fr n$, including their complex conjugates. Let $b_\tau\colon A^*\longrightarrow\mathfrak a^*$ denote transport of covectors. By Lemma~\ref{lem131}, every accumulation point $w$ of $\mu$ is a solvsoliton in the same stratum as $\mu$. Its nilradical contains $\mathfrak n$ and has the same dimension as $\mathfrak n$ by \cite[Corollary~C.3]{BoLa2018}. Hence its nilradical is $\mathfrak n$. By \cite[Proposition~4.4 and (16)]{BoLa2019}, we have
\begin{equation}\label{formula49}
 [\mathfrak a,\mathfrak a]_w=0,\qquad D=\tfrac12 I+R_w\in\Der(w),\qquad
 D|_{\mathfrak a}=0,\quad D|_{\mathfrak n}>0.
\end{equation}
Here $D$ is the derivation for the modified Ricci operator. We recover the ordinary soliton derivation at the end of the section. Moreover, the operators $A_X=\ad_w(X)|_{\mathfrak n}$, $X\in\mathfrak a$, are commuting normal matrices. As they preserve the flag, they are block diagonal.

The $\rho_l$ span $A^*$ by the real type assumption. Since the current characters are bounded, $b_\tau$ is bounded. Its inverse is also bounded. Otherwise, along a subsequence there would be a limiting unit horizontal vector annihilated by every limiting real part. Each imaginary part is a fixed linear combination of the real parts. Thus the adjoint of this vector would be nilpotent for $w$, contrary to $\mathfrak n$ being its nilradical. In particular, for each fixed nonzero weight $\alpha\in A^*$,
\begin{equation}\label{formula50}
0<c_\alpha\le |b_\tau\alpha|\le C_\alpha .
\end{equation}

In each two-dimensional quotient choose the complex structure for which the character is $\rho_l+i\eta_l$. It determines an orientation that we transport with the flag. On the corresponding oriented orthogonal block use the positive orthogonal complex structure. At a normal limit it agrees with the transported complex structure, since the imaginary character is nonzero on some horizontal vector. The forms $\eta_l$ define commuting rotations on these blocks and act trivially on the real one-dimensional blocks and on $\mathfrak a$. Let $P$ denote averaging over the compact closure of these rotations, in each tensor space under consideration. Along a subsequence with $\mu\to w$ we may suppose that $b_\tau\to b_\infty$, an isomorphism. By normality, the skew-symmetric part of $A_X$ acts on each complex weight space by $i(b_\infty\eta_l)(X)$. It is a derivation of the nilradical bracket, since the eigenvalues of $A_X$ add under a nonzero bracket. It commutes with all $A_Y$ and extends by zero on $\mathfrak a$ to a derivation of $w$. Consequently $Pw=w$ and $(I-P)\mu\to0$. We next prove a rate for this convergence. When all $\eta_l$ vanish, $P=I$ and we may pass directly to Proposition~\ref{prop134}.

\begin{lemma}\label{lem132}
There is a constant $c>0$ such that, for every accumulation point $w$ and every symmetric endomorphism $T$ with $PT=0$,
\begin{equation}\label{formula51}
\mathcal Q_w(T):=\langle dR_w(\pi(T)w),T\rangle\ge c\|T\|^2 .
\end{equation}
\end{lemma}

\begin{proof}
Differentiating $R_w=M_w-B_w/2$ and the change of basis formula for the Killing form, we obtain
\begin{equation}\label{formula52}
\mathcal Q_w(T)=\tfrac12\|\pi(T)w\|^2+\tr(B_w T^2).
\end{equation}
Decompose $T$ according to the absolute values of the eigenvalues of $[D,\cdot]$. By \eqref{formula49}, we have $\pi(D)w=0$ and $B_w$ is supported on $\ker D=\mathfrak a$. Hence distinct summands are orthogonal for \eqref{formula52}. A summand of positive absolute weight $r$ has the form $T_r=(H+H^t)/2$, where $[D,H]=rH$. Then $B_wH=0$, and $\pi(H)w$ and $\pi(H^t)w$ have opposite weights. Using $M_w=D-I/2+B_w/2$, we obtain
\begin{align*}
\|\pi(H^t)w\|^2-\|\pi(H)w\|^2
 &=4\langle M_w,[H,H^t]\rangle\\
 &=4r\|H\|^2-2\tr(B_wH^tH).
\end{align*}
Substitution in \eqref{formula52} gives $\mathcal Q_w(T_r)=\|\pi(H)w\|^2/4+r\|H\|^2/2$.

The remaining summand $T_0$ commutes with $D$ and satisfies $PT_0=0$, since $D$ is invariant under the rotations. Thus $T_0$ preserves $\mathfrak a$ and vanishes there, so $B_wT_0=0$. If $\mathcal Q_w(T_0)=0$, then $T_0$ is a derivation of $w$ and commutes on $\mathfrak n$ with every $A_X$. By simultaneous normality and \eqref{formula50}, it preserves all the imaginary weight spaces. Hence $T_0=PT_0=0$. The uniform bound in \eqref{formula51} follows by compactness of the accumulation set and of the unit sphere in the fixed space of symmetric $T$ with $PT=0$.
\end{proof}

\begin{lemma}\label{lem133}
Set $E=(I-P)\mu$. For some $\kappa>0$ we have
\begin{equation}\label{formula53}
 |E|+|E'|+\|(I-P)L\|=O(e^{-\kappa\tau}).
\end{equation}
\end{lemma}

\begin{proof}
If $P=I$ the assertion is immediate. Suppose $P\ne I$ and write $\mathcal F(v)=-\pi(L(v))v$. First consider a limit $w(u)$ of time translates of $\mu$. It solves $w'=\mathcal F(w)$ and lies in the accumulation set. Let $e'=d\mathcal F_w(e)$, with $Pe(0)=0$. Suppose that $e(0)$ satisfies the linearized Jacobi identity, takes values in $\mathfrak n$, and $e(0)(X,\cdot)|_{\mathfrak n}$ is block upper triangular for $X\in\mathfrak a$.

We claim that $e(0)=\pi(H)w(0)$ for a block upper triangular $H$ with $PH=0$ and $\|H\|\le C\|e(0)\|$. Choose a unit $X\in\mathfrak a$ at which the absolute values of all nonzero imaginary weights on one-, two- and three-cochains are bounded below. The bound is uniform by \eqref{formula50}, since finitely many sufficiently narrow neighborhoods of equators cannot cover the unit sphere. In the adjoint Chevalley--Eilenberg complex of $w(0)$, the Lie derivative $\mathcal L_X$ is the action of $\ad_{w(0)}X$ on cochains. This endomorphism is normal and block diagonal, so $\mathcal L_X$ has uniformly bounded inverse on the nonzero weight spaces. The cochain $f=\mathcal L_X^{-1}e(0)$ is closed because $\mathcal L_X$ commutes with the differential $d$. By Cartan's formula, $e(0)=d(\iota_X f)$. Since $dH=-\pi(H)w(0)$, we take $H=-\iota_Xf$. The inverse preserves the input and output blocks and $\ad_{w(0)}X$ vanishes on $\mathfrak a$. Hence $H$ has the required triangular form.

Extend $H$ along $w$ by
\begin{equation*}
 H'=[H,L(w)]-\U\big(dR_w(\pi(H)w)\big).
\end{equation*}
Differentiating $\pi(H)w$ shows that $e=\pi(H)w$ throughout. Both upper triangularity and $PH=0$ are preserved. The only possible nonzero diagonal blocks of $H$ are two-dimensional and anticommute with the orthogonal complex structure, hence are symmetric. It follows that $\|H\|\le\sqrt2\|S(H)\|$. Write $H=T+K$ and $L(w)=D+Q$, with $T$ symmetric and $K,Q$ skew-symmetric. By orthogonal equivariance, $dR_w(\pi(K)w)=[K,R_w]$. Taking symmetric parts in the equation for $H$ thus gives
\begin{equation*}
 T'=[T,Q]-dR_w(\pi(T)w),\qquad
 \tfrac12(\|T\|^2)'=-\mathcal Q_w(T).
\end{equation*}
By Lemma~\ref{lem132} and the bound for the initial $H$, there are uniform constants such that
\begin{equation}\label{formula54}
 |e(u)|\le C_1 e^{-cu}|e(0)|,\qquad u\ge0 .
\end{equation}

Choose $l>0$ with $C_1e^{-cl}<1/4$. The polynomial $\mathcal F$ preserves the invariant tensors and is Lipschitz on bounded sets. Hence Gronwall's inequality gives $\sup_{0\le u\le l}|E(\tau+u)|\le C_l(|E(\tau)|+e^{-\delta\tau})$. We claim that, for all sufficiently large $\tau$,
\begin{equation}\label{formula55}
 |E(\tau+l)|\le \tfrac12|E(\tau)|+Ce^{-\delta\tau}.
\end{equation}
Otherwise the preceding bound yields a sequence $\tau_j\to\infty$ with $|E(\tau_j)|e^{\delta\tau_j}\to\infty$ and $|E(\tau_j+l)|>|E(\tau_j)|/2$. Pass to a subsequence on which $\mu(\tau_j+u)\to w(u)$ uniformly on $[0,l]$. Expanding $(I-P)\mathcal F(P\mu+E)$ at $P\mu$, its constant term vanishes, its linear term preserves the nonzero weights and its remainder is $O(|E|^2)$. The integral equation then gives a further subsequence on which $E(\tau_j+u)/|E(\tau_j)|$ converges uniformly to a solution $e$ of the linearized equation with $|e(0)|=1$. The same expansion of the noninvariant part of the Jacobi identity gives the linearized Jacobi identity for $e(0)$. The range and triangularity conditions follow from the fixed ideal and flag. We would have $|e(l)|\ge1/2$, contradicting \eqref{formula54}. Iterating \eqref{formula55} gives the asserted decay of $E$ for any $0<\kappa<\min\{\delta,(\log 2)/l\}$. The estimates for $E'$ and $(I-P)L$ now follow from the equation and from equivariance under the rotations.
\end{proof}

\begin{proposition}\label{prop134}
After a change of frame, there are completely solvable Lie brackets $\lambda(\tau)$, central lattice generators $\widehat z_j(\tau)$ and symmetric endomorphisms $L_0(\tau)$ satisfying
\begin{equation}\label{formula56}
 \lambda'=-\pi(L_0)\lambda,\qquad \widehat z_j'=-L_0\widehat z_j,\qquad
 L_0=\tfrac12 I+R_\lambda+O(e^{-\kappa\tau}).
\end{equation}
The simply connected metric groups of $\mu(\tau)$ and $\lambda(\tau)$ admit pointed equivariant comparisons of bi-Lipschitz constant $1+O(e^{-\kappa\tau})$ which identify the indicated central translations individually.
\end{proposition}

\begin{proof}
If all $\eta_l$ vanish, take $\lambda=\mu$ and remove the skew-symmetric part of $L$ by an orthogonal change of frame. Otherwise fix $y\in A$ separating the distinct characters and their imaginary parts, and avoiding the kernels of all nonzero character sums $\ell_i+\ell_j-\ell_k$. Let $Y(\tau)\in\mathfrak a$ represent $y$ in the current frame. The bounds on $b_\tau$, $b_\tau^{-1}$ and $L$ imply that $Y$ and $Y'$ are bounded. The eigenvalues of $\ad_\mu Y$ are independent of $\tau$.

In the complexification let $P_\eta$ be the fixed orthogonal projection onto the space of imaginary weight $\eta$, and let $Q_\eta$ be the spectral projection of $\ad_\mu Y$ for the eigenvalues with imaginary part $\eta(y)$. By estimate \eqref{formula53} of Lemma~\ref{lem133}, the matrices $\ad_\mu Y$ and $\ad_{P\mu}Y$, as well as their derivatives, differ by $O(e^{-\kappa\tau})$. The second matrix preserves each weight space. At every accumulation point its restriction to that space has precisely the prescribed eigenvalue cluster by the convergence of the transported characters and the oriented block construction. Thus, for all sufficiently large $\tau$, the spectral projection for the second matrix is $P_\eta$. On fixed contours separating the clusters, both resolvents are uniformly bounded by compactness. By the resolvent identity and its derivative we obtain
\begin{equation*}
 Q_\eta-P_\eta=O(e^{-\kappa\tau}),\qquad Q_\eta'=O(e^{-\kappa\tau}).
\end{equation*}

Set $W=\sum_\eta P_\eta Q_\eta$. Conjugate weights occur in pairs, so $W$ is real. It preserves the flag, including $\mathfrak n$, induces the identity on the quotient, and satisfies $W-I,W'=O(e^{-\kappa\tau})$. Indeed both families of projections preserve the flag and induce the projection for weight zero on the quotient. The map $W$ carries each spectral subspace to the corresponding fixed weight space. Set $\widehat\mu=W\cdot\mu$, $\widehat z_j=Wz_j$ and $\widehat L=WLW^{-1}-W'W^{-1}$. The generalized eigenspaces of $\ad_\mu Y$ give a grading by imaginary weights, by Lemma~\ref{lem21}. Thus $P\widehat\mu=\widehat\mu$. Since $z_j$ is central, it lies in the kernel of $\ad_\mu Y$, and $\widehat z_j$ has weight zero. Averaging the exact transport equations, we can therefore use $L_0=P\widehat L$ as generator for both $\widehat\mu$ and $\widehat z_j$.

For $x\in V$ with image $\bar x$ in the current quotient, let $D^\eta(x)$ act on each weight space of weight $\gamma$ by $i(b_\tau\gamma)(\bar x)$. These commuting skew-symmetric endomorphisms are derivations of $\widehat\mu$. The induced map of $L_0$ on the quotient agrees with that of $L$, and $L_0$ commutes with every $D^\eta(x)$. Put $\Delta(D^\eta)(x,y)=D^\eta(x)y-D^\eta(y)x$. For a fixed $\gamma$, differentiation of the covector gives $(b_\tau\gamma)'=(b_\tau\gamma)(L_0)_{\mathfrak a\mathfrak a}$, with covectors written as rows. Substitution yields $(\Delta(D^\eta))'=-\pi(L_0)\Delta(D^\eta)$. By Lemma~\ref{lem21},
\begin{equation*}
 \lambda=\widehat\mu-\Delta(D^\eta)
\end{equation*}
is a Lie bracket. On each flag quotient this subtraction removes the imaginary part of the adjoint character, so $\lambda$ is completely solvable. Since $\widehat z_j\in\mathfrak n$ has weight zero, it is central also for $\lambda$. The graph action in the proof of Lemma~\ref{lem23} identifies the two metric groups of $\widehat\mu$ and $\lambda$ isometrically and takes translation by $\widehat z_j$ to translation by the same vector in exponential coordinates on the center. The change of basis $W$ gives a global equivariant comparison with the group of $\mu$ with the stated bi-Lipschitz bound.

Finally, the graph isometry has differential $I$ at the identity, so the ordinary Ricci operators agree. The mean curvature vectors are equal as well. In fact the difference of the adjoints at $x$ is the sum of the skew matrix $D^\eta(x)$ and the map $y\mapsto-D^\eta(y)x$, which takes values in $\fr n$ and vanishes on $\fr n$. At the common mean curvature vector the latter map vanishes, since this vector belongs to $\fr a$, the orthogonal complement of $\fr n$. Hence the symmetric parts of the adjoints there agree, giving $R_{\widehat\mu}=R_\lambda$. Thus the symmetric part of $L_0$ is $I/2+R_\lambda+O(e^{-\kappa\tau})$. An orthogonal change of frame removes its skew-symmetric part and transports $\lambda$ and all $\widehat z_j$ together. This proves \eqref{formula56}.
\end{proof}

\subsection{Linear representations and limiting directions}
In order to control the subspace spanned by the $\widehat z_j$, we prove a result for two representations with the same infinitesimal generator. Here $G$, $V$ and $\pi$ will denote a general group, a representation space and the infinitesimal action, respectively. We will use the result for the space of brackets together with the real adjoint characters, and for an exterior power of the underlying vector space.

Let $W$ be a finite-dimensional real inner product space and let $G\subset\GL(W)$ be a closed connected subgroup stable under transposition. Write $\mathfrak g=\mathfrak k\oplus\mathfrak p$ for the skew-symmetric and symmetric parts of its Lie algebra. We use the Hilbert--Schmidt inner product on $\mathfrak g$. Let $V$ be a finite-dimensional real inner product space with a representation of $G$ whose differential $\pi$ satisfies $\pi(A^t)=\pi(A)^t$. We use $g\cdot z$ for the group action. Fix $c>0$ and define $M\colon V\to\mathfrak p$ by
\begin{equation}\label{formula57}
  \langle M(z),A\rangle=c\langle\pi(A)z,z\rangle,\qquad A\in\mathfrak g .
\end{equation}
Put $K=G\cap\OO(W)$. The polar decomposition of $\GL(W)$ restricts to a diffeomorphism $K\times\mathfrak p\to G$, $(k,A)\mapsto k\exp A$. Indeed, the restriction is an embedding with closed image. Since $\dim K+\dim\mathfrak p=\dim G$, its image is also open in $G$ and hence equals $G$. In particular, $K$ is connected. Since $\pi(\mathfrak k)$ consists of skew-symmetric endomorphisms, $K$ acts orthogonally on $V$ and $M(k\cdot z)=\Ad(k)M(z)$ for $k\in K$. When passing to a subgroup we restrict the Hilbert--Schmidt inner product on $\mathfrak g$ and keep the same constant $c$.

\begin{proposition}\label{prop135}
Suppose that $v(t)\to0$ as $t\to\infty$ and that
\begin{equation}\label{formula58}
  v'=\pi(L)v,\qquad L=-M(v)+R,\qquad |R(t)|\le C t^{-1-\epsilon}
\end{equation}
for some $\epsilon>0$. Here $R$ takes values in $\mathfrak g$ and is locally bounded and piecewise continuous on $[t_0,\infty)$ for some $t_0>0$. Solutions are locally absolutely continuous and the equations hold almost everywhere. If $v$ is nonzero, then $\sqrt t\,v(t)\to w\ne0$ and $\pi(M(w))w=w/2$. If $v=0$, set $w=0$.

Let $\sigma$ be the differential of any other finite-dimensional real representation with $\sigma(A^t)=\sigma(A)^t$. For every nonzero solution of $u'=\sigma(L)u$, the unit vector $u(t)/|u(t)|$ converges to an eigenvector of $\sigma(M(w))$.
\end{proposition}

For a unitary representation of a compact connected Lie group, Lam obtained an iterated logarithmic expansion of the moment map flow on the associated symmetric space when the closure of the complexified orbit of a nonzero vector contains zero \cite[Theorem~5.2]{La2026}. Here we also need the limiting direction in a second representation, with the same perturbation in both equations. As in Lam's proof, we argue by induction on the dimension of the group. On passing to the stabilizer we obtain an equation of the form \eqref{formula58} in the new time $s=\log t$, with error $O(s^{-3/2})$.

We first find the scale of $v$. The following estimate will also apply to the smaller group that occurs in the proof.

\begin{lemma}\label{lem136}
There are constants $m_0,m_1>0$ such that $m_0|z|^2\le |M(z)|\le m_1|z|^2$ whenever $0\in\overline{G\cdot z}$.
\end{lemma}

\begin{proof}
The upper bound follows from \eqref{formula57}. For the lower bound take $z\ne0$ and choose a maximal abelian subspace $\mathfrak a\subset\mathfrak p$. By the Cartan decomposition $G=K\exp(\mathfrak a)K$ \cite[Appendix~A]{BoLa2020}, there are $a_j\in\mathfrak a$ and $k_j\to k$ in $K$ such that $\exp(a_j)k_j\cdot z\to0$. Decompose $V$ into its orthogonal $\mathfrak a$-weight spaces. For each weight $\chi$ with $(k\cdot z)_\chi\ne0$, we have $\chi(a_j)\to-\infty$, since $(k_j\cdot z)_\chi\to(k\cdot z)_\chi$. Thus the weights occurring in $k\cdot z$ lie in an open half-space bounded by a hyperplane through the origin. By \eqref{formula57}, the orthogonal projection of $M(k\cdot z)/(c|z|^2)$ to $\mathfrak a$ belongs to their convex hull, where we identify $\mathfrak a^*$ with $\mathfrak a$. There are only finitely many subsets of weights. Among those separated from the origin, the minimum distance of their convex hulls from the origin is positive. The lower bound now follows by $K$-equivariance.
\end{proof}

\begin{lemma}\label{lem137}
If $v$ is a nonzero solution in Proposition~\ref{prop135}, then $\sqrt t\,v(t)$ converges to a nonzero vector $w$ satisfying $\pi(M(w))w=w/2$.
\end{lemma}

\begin{proof}
The fundamental solution of $g'=Lg$ starting at the identity lies in $G$. Thus $v(t)$ remains in one $G$-orbit, whose closure contains zero. By \eqref{formula57} and \eqref{formula58},
\begin{equation*}
  (|v|^2)'=-2|M(v)|^2/c+O(t^{-1-\epsilon})|v|^2 .
\end{equation*}
By Lemma~\ref{lem136}, $q=|v|^{-2}$ satisfies $q'=a(t)+O(t^{-1-\epsilon})q$, where $a(t)$ is bounded above and below by positive constants. The integrating factor is also bounded above and below by positive constants, so $q$ is comparable to $t$ for large $t$.

Put $s=\log t$, $x=\sqrt t\,v$, and $\ell=tL$. A dot denotes differentiation in $s$. Then $\ell=-M(x)+O(e^{-\epsilon s})$ and
\begin{equation}\label{formula59}
  \dot x=\tfrac12 x+\pi(\ell)x=-\nabla\Phi(x)+O(e^{-\epsilon s}),\qquad
  \Phi(x)=\tfrac1{4c}|M(x)|^2-\tfrac14|x|^2 .
\end{equation}
The bounds for $q$ place $x$ in a compact annulus. To apply the analytic gradient inequality, put $b=e^{-\epsilon s/2}$ and $\Psi(x,b)=\Phi(x)+b^2$. By \eqref{formula59}, for all sufficiently large $s$ and some $d>0$ we have
\begin{equation*}
  -\dot\Psi\ge d\bigl(|\nabla\Phi|^2+b^2\bigr),\qquad
  |(\dot x,\dot b)|\le d^{-1}\bigl(|\nabla\Phi|+b\bigr)
\end{equation*}
almost everywhere. Hence $\Psi$ decreases to a value $\Psi_\infty$. The function $\nabla\Phi(x(s))$ is square integrable and uniformly continuous, since $x$ has bounded speed. Every accumulation point of $(x,b)$ is therefore critical for $\Psi$ and has value $\Psi_\infty$. Applying the \L{}ojasiewicz gradient inequality \cite{Lo1965} on a finite cover of this compact set, we obtain $|\nabla\Psi|\ge d_1|\Psi-\Psi_\infty|^{1-\theta}$ for large $s$ and some $d_1>0$ and $0<\theta<1$. Differentiating $(\Psi-\Psi_\infty)^\theta$ and using the preceding two inequalities, we obtain $\int^\infty |(\dot x,\dot b)|\,ds<\infty$. Thus $x\to w$ in the annulus. From $\nabla\Phi(w)=0$ we obtain $\pi(M(w))w=w/2$.
\end{proof}

In Lemmas~\ref{lem138}--\ref{lem1310} we assume that $v$ is not identically zero. By Lemma~\ref{lem137}, $w\ne0$. Put $B=M(w)$ and $D=\pi(B)-I/2$. Denote by $\mathfrak g_-,\mathfrak g_0,\mathfrak g_+$ the sums of the negative, zero and positive eigenspaces of $\ad B$ on $\mathfrak g$. Define $V_-,V_0,V_+$ in the same way for $D$. Both decompositions are orthogonal. If $[B,A]=dA$, then $\pi(A)$ sends the $\lambda$-eigenspace of $D$ into its $(\lambda+d)$-eigenspace. We use subscripts $-,0,+$ for the corresponding projections.

\begin{lemma}\label{lem138}
There is a locally absolutely continuous map $k(s)\in K$ with $k(s)\to I$ such that, for $y=k\cdot x$ and $\widetilde\ell=\dot k k^{-1}+\Ad(k)\ell$, we have $\widetilde\ell_-=0$ and $y_-=0$ for large $s$. Moreover, for some $a>0$ and $L_0=B+\widetilde\ell_0\in\mathfrak g_0$,
\begin{equation}\label{formula60}
 \widetilde\ell=-B+L_0+O(e^{-as}),\qquad
 L_0=B-M(y_0)+O(e^{-as}),\qquad \dot y_0=\pi(L_0)y_0 .
\end{equation}
In particular, $y_0\to w$ and $L_0\to0$.
\end{lemma}

\begin{proof}
To eliminate the negative eigenspaces of $\ad B$, write $k=\exp U$ with $U\in\mathfrak m=\{A-A^t:A\in\mathfrak g_-\}$. Projection onto $\mathfrak g_-$ maps $\mathfrak m$ isomorphically onto $\mathfrak g_-$. For small $U$, the equation $(\dot k k^{-1}+\Ad(k)\ell)_-=0$ therefore determines $\dot U$. It takes the form $\dot U=T U+F(s,U)$. On the summand corresponding to $[B,A]=-dA$ with $d>0$, $T$ acts by $d$. Indeed, the term linear in $U$ in $\Ad(\exp U)(-B)$ is $[B,U]$. Since $\ell\to-B$, $F(s,0)\to0$ and the Lipschitz constant of $F(s,\cdot)$ can be made arbitrarily small on a sufficiently small ball for all sufficiently large $s$. The operator
\begin{equation*}
 U\longmapsto -\int_s^\infty e^{-(r-s)T}F(r,U(r))\,dr
\end{equation*}
is a contraction on a small closed ball of continuous functions tending to zero, with the supremum norm. Its fixed point solves the equation almost everywhere, with $U,\dot U\to0$, the latter at points of differentiability. If $\mathfrak g_-=0$, take $k=I$.

We have $\dot y=y/2+\pi(\widetilde\ell)y$ and $\widetilde\ell\to-B$. By the weight rule, the equation for $y_-$ is closed, and its coefficient tends to the positive definite operator $-D|_{V_-}$ whenever $V_-\ne0$. The norm of any nonzero solution would therefore grow exponentially for large $s$. Since $y\to w\in V_0$, we obtain $y_-=0$.

Set $\Omega=\dot k k^{-1}$. By orthogonal equivariance, $\widetilde\ell=\Omega-M(y)+O(e^{-\epsilon s})$. Taking its negative component and using $\Omega^t=-\Omega$ and $M(y)^t=M(y)$, we obtain
\begin{equation*}
  \Omega_-=M(y)_-+O(e^{-\epsilon s}),\qquad
  \widetilde\ell_+=-2M(y)_++O(e^{-\epsilon s}) .
\end{equation*}
Choose an orthonormal eigenbasis $A_j$ of $\ad B$ on $\mathfrak g_+$. By \eqref{formula57} and $y_-=0$, we have
\begin{equation*}
 M(y)_+=c\sum_j\langle\pi(A_j)y_0,y_+\rangle A_j+O(|y_+|^2).
\end{equation*}
In the equation for $y_+$, the leading terms are $-Dy_+$ and
$-2c\sum_j\langle\pi(A_j)y_0,y_+\rangle\pi(A_j)y_0$. The second has nonpositive inner product with $y_+$. The remaining terms are $o(|y_+|)+O(e^{-\epsilon s})$, since $\widetilde\ell_0\to-B$. If $V_+\ne0$, the smallest eigenvalue of $D|_{V_+}$ is positive. Scalar comparison then gives $y_+=O(e^{-as})$ for some $0<a<\epsilon$. This estimate also holds if $V_+=0$.

For small $U$, the map $\dot U\mapsto\Omega_-$ remains invertible, and hence $|\Omega|\le C|\Omega_-|$. It follows that $\Omega$ and $\widetilde\ell_+$ are $O(e^{-as})$. Since the zero eigenspace of $\ad B$ preserves the eigenspaces of $D$, we have $M(y)_0=M(y_0)+O(|y_+|^2)$. Finally, positive eigenspaces of $\ad B$ send $V_0\oplus V_+$ into $V_+$, so projection of the equation for $y$ onto $V_0$ gives the exact equation in \eqref{formula60}.
\end{proof}

The terms of nonzero weight now decay exponentially. The equation on $V_0$ still contains $L_0$, which tends to zero but need not be integrable. To analyze its effect on directions, we separate the tangent and normal spaces to the orbit of $w$.

The group $C_B=Z_G(B)^0$ acts on $V_0$. Let $H=(C_B)_w^0$ be the identity component of the stabilizer of $w$ in $C_B$, with Lie algebra $\mathfrak h$. For $A\in\mathfrak h$, we have
\begin{equation*}
 c\bigl(|\pi(A^t)w|^2-|\pi(A)w|^2\bigr)
   =\langle B,[A,A^t]\rangle=0 .
\end{equation*}
Thus $\mathfrak h$ is stable under transposition, and so is the closed connected group $H$. Since $\pi(B)w=w/2\ne0$, we have $\dim\mathfrak h<\dim\mathfrak g$. Set $\mathcal T=\pi(\mathfrak g_0)w$ and $N=V_0\ominus\mathcal T$. Both spaces are $H$-invariant, since $\mathfrak h$ preserves $\mathcal T$ and is stable under transposition. The moment map on $N$ for $H$ is $M_H(z)=\operatorname{pr}_{\mathfrak h}M(z)$.

\begin{lemma}\label{lem139}
For all sufficiently large $s$, we can write $y_0=P\cdot(w+z)$ with $P\in C_B$, $P\to I$, and $z\in N$, $z\to0$. The coefficient
\begin{equation}\label{formula61}
 A=P^{-1}L_0P-P^{-1}\dot P
\end{equation}
belongs to $\mathfrak h$, tends to zero and satisfies $\dot z=\pi(A)z$.
\end{lemma}

\begin{proof}
Let $\mathfrak k_1$ and $\mathfrak p_1$ be the skew-symmetric and symmetric parts of $\mathfrak g_0\ominus\mathfrak h$. Take $P=e^J e^X$ with $J\in\mathfrak k_1$ and $X\in\mathfrak p_1$. The derivative of $(J,X,z)\mapsto P\cdot(w+z)$ at the origin is $(J,X,z)\mapsto\pi(J+X)w+z$, an isomorphism onto $V_0$. By the inverse function theorem, the three coordinates exist and tend to zero. Their derivatives tend to zero almost everywhere in the sense of an essential limit, since $\dot y_0=\pi(L_0)y_0\to0$. Thus $A\to0$ and $\dot z=\pi(A)(w+z)$ by \eqref{formula60}. The $\mathcal T$-projection of this last equation vanishes. The $\mathfrak h$-component of $A$ makes no contribution to that projection. On $\mathfrak g_0\ominus\mathfrak h$, the map $U\mapsto\operatorname{pr}_{\mathcal T}\pi(U)(w+z)$ is invertible at $z=0$, and hence for all small $z$. It follows that $A\in\mathfrak h$. In particular, $\pi(A)w=0$.
\end{proof}

\begin{lemma}\label{lem1310}
If $z$ vanishes, then $A=O(e^{-a_1s})$ for some $a_1>0$. Otherwise,
\begin{equation}\label{formula62}
  A=-M_H(z)+O(s^{-3/2}).
\end{equation}
\end{lemma}

\begin{proof}
Use the coordinates of Lemma~\ref{lem139}. Put $r=|z|$, $\delta=e^{-as}$, $\omega=e^{-J}\tfrac{d}{ds}e^J$ and $S=e^{-J}L_0e^J$. Since $B$ commutes with $P$ and $e^J$ is orthogonal, \eqref{formula60} gives
\begin{equation}\label{formula63}
  S=B-M(e^X\cdot(w+z))+O(\delta)
    =-\mathcal L X-M(z)+O(|X|^2+|X|r+\delta),
\end{equation}
where $\mathcal L X=dM_w(\pi(X)w)$. Indeed, $M(V_0)\subset\mathfrak g_0$ by the weight rule, and $dM_w(z)=0$ since $z\perp\pi(\mathfrak g_0)w$. For every symmetric $Y\in\mathfrak g_0$, we have
\begin{equation*}
  \langle\mathcal L X,Y\rangle=2c\langle\pi(X)w,\pi(Y)w\rangle .
\end{equation*}
Thus $\mathcal L$ preserves $\mathfrak p_1$ and is positive definite there.

Expanding \eqref{formula61} in $X$, we obtain
\begin{equation*}
 A=S-\omega-\dot X+O\bigl(|X|(|S|+|\omega|+|\dot X|)\bigr).
\end{equation*}
Since $\omega$ is the logarithmic derivative of $e^J$ with $J\in\mathfrak k_1$ small, $|\omega|\le C|\operatorname{pr}_{\mathfrak k_1}\omega|$. Projecting the last identity onto $\mathfrak g_0\ominus\mathfrak h$ and absorbing the terms with small coefficient $|X|$, we get $|\dot X|+|\omega|\le C(|X|+r^2+\delta)$. Projecting separately onto $\mathfrak p_1$ and $\mathfrak k_1$, and using $S-S^t=O(\delta)$ from \eqref{formula63}, we obtain
\begin{align*}
  \dot X&=-\mathcal L X+O(|X|^2+|X|r+r^2+\delta),\\
  |\omega|&\le C\bigl(\delta+|X|(|X|+r^2+\delta)\bigr).
\end{align*}
If $z$ vanishes at any time, it vanishes identically by Lemma~\ref{lem139}. In this case positive definiteness gives exponential decay of $X$, and the preceding estimates give exponential decay of $\dot X,\omega$ and $A$. When $\mathfrak p_1=0$, take $X=0$ throughout.

Suppose $r>0$. By $\dot z=\pi(A)z$ and $A\to0$, we have $|\tfrac{d}{ds}\log r|\to0$. Thus for every $\eta>0$, $r(u)\le r(s)e^{\eta(s-u)}$ if $s\ge u$ are sufficiently large. In particular, $e^{-ds}=o(r^m)$ for every $d,m>0$. From the differential inequality for $|X|$ we obtain, for some $\gamma>0$ and sufficiently large $s_0$,
\begin{equation*}
 |X(s)|\le e^{-\gamma(s-s_0)}|X(s_0)|
    +C\int_{s_0}^s e^{-\gamma(s-u)}\bigl(r(u)^2+e^{-au}\bigr)\,du .
\end{equation*}
Taking $2\eta<\gamma$ gives $|X|=O(r^2)$, and hence $\dot X=O(r^2)$ and $\omega=O(r^4)$. Projecting the expansion of $A$ onto $\mathfrak h$, the terms $\mathcal L X$ and $\dot X$ disappear. By \eqref{formula63} we obtain $A=-M_H(z)+O(r^3)$.

Now $z\to0$ and $\dot z=\pi(A)z$ with $A\in\mathfrak h$, so Lemma~\ref{lem136} for $H$ gives $|M_H(z)|$ comparable to $r^2$. It follows that $\tfrac{d}{ds}r^2=-2|M_H(z)|^2/c+O(r^5)$. The derivative of $r^{-2}$ is therefore bounded above and below by positive constants for large $s$. Hence $r$ is comparable to $s^{-1/2}$, proving \eqref{formula62}.
\end{proof}

It remains to relate the reduced equation to the original linear equation. We first choose a single eigenspace. Within this eigenspace there is no spectral gap, and we will use the smaller group $H$ to determine the limiting direction.

\begin{lemma}\label{lem1311}
Let $T$ be a symmetric endomorphism of a finite-dimensional real inner product space. Let $J_0(s)$ and $E(s)$ be locally integrable families of endomorphisms on $[s_0,\infty)$ such that $[T,J_0(s)]=0$, $J_0(s)\to0$ and $|E(s)|=O(e^{-as})$ for some $a>0$. Suppose that $p$ is a nonzero locally absolutely continuous solution of $\dot p=(T+J_0+E)p$ almost everywhere. Then there exist an eigenvalue $\theta$ of $T$ and a nonzero solution $h$ of $\dot h=J_0h$ in $F_\theta=\ker(T-\theta I)$ such that
\begin{equation*}
  \frac{p}{|p|}-\frac{h}{|h|}\longrightarrow0 .
\end{equation*}
\end{lemma}

\begin{proof}
Write $\widehat p=p/|p|$ and $q=\langle T\widehat p,\widehat p\rangle$. Differentiation gives $\dot q=2|(T-qI)\widehat p|^2+o(1)$. On any closed interval disjoint from the spectrum, $\dot q$ is bounded below by a positive constant whenever $q$ is in that interval and $s$ is large. If $\liminf q<\limsup q$, one such interval between these two values must be crossed downwards arbitrarily late. Thus $q$ converges, and its limit is an eigenvalue $\theta$ by the same derivative bound. The speed of $\widehat p$ is bounded. If $|(T-qI)\widehat p|$ stays bounded away from zero along a sequence, it does so on intervals of a fixed positive length, contradicting the convergence of $q$. We conclude that $\widehat p$ approaches $F_\theta$.

Set $\xi=e^{-\theta s}\operatorname{pr}_{F_\theta}p$. Its norm is comparable to $e^{-\theta s}|p|$ for large $s$. Since $J_0$ commutes with $T$, we have $\dot\xi=J_0\xi+\rho$ with $|\rho|\le Ce^{-as}|\xi|$. Let $Z$ be a fundamental solution of $\dot Z=J_0|_{F_\theta} Z$. For every $\eta>0$, $|Z|+|Z^{-1}|\le C_\eta e^{\eta s}$ since $J_0\to0$. The vector $b=Z^{-1}\xi$ satisfies $|\dot b|\le C_\eta e^{-(a-2\eta)s}|b|$. Taking $4\eta<a$, we obtain $b\to b_\infty\ne0$ and $|b-b_\infty|=O(e^{-(a-2\eta)s})$. Therefore $|\xi-Zb_\infty|/|Zb_\infty|=O(e^{-(a-4\eta)s})$. Since $\widehat p$ approaches $F_\theta$, the conclusion follows with $h=Zb_\infty$.
\end{proof}

\begin{proof}[\textbf{Proof of Proposition~\ref{prop135}}]
We argue by induction on $\dim\mathfrak g$. If $\dim\mathfrak g=0$, then $v$ is constant and hence zero. If $v\equiv0$, then $L=R$ is integrable. The fundamental solution of $u'=\sigma(L)u$ and its inverse converge, so every nonzero solution has a nonzero limit. Since $M(0)=0$, the assertion follows in this case.

Suppose that $v$ is not identically zero. By Lemma~\ref{lem137}, $\sqrt t\,v(t)\to w$ as in the statement. In logarithmic time put $p=k\cdot u$, using the change of frame from Lemma~\ref{lem138}. By \eqref{formula60},
\begin{equation*}
  \dot p=\bigl(T+\sigma(L_0)+O(e^{-as})\bigr)p,\qquad T=-\sigma(B).
\end{equation*}
Here $T$ is symmetric and $[\sigma(L_0),T]=0$. Lemma~\ref{lem1311} gives a nonzero solution $h$ of $\dot h=\sigma(L_0)h$ in an eigenspace $F_\theta$ of $T$, with the same asymptotic direction as $p$. The connected group $C_B$ preserves $F_\theta$. Writing $h=P\cdot\widetilde u$ and using \eqref{formula61}, we obtain $\dot{\widetilde u}=\sigma(A)\widetilde u$ in $F_\theta$. If $z=0$, then $A$ is integrable by Lemma~\ref{lem1310}. Otherwise $\dot z=\pi(A)z$ with $z\to0$, and \eqref{formula62} gives \eqref{formula58} for $H$ acting on $N$, with time $s$ and exponent $1/2$. The representation of $H$ on $F_\theta$ is again compatible with transposition. Since $\dim H<\dim G$, the induction hypothesis gives the limit of $\widetilde u/|\widetilde u|$. As $P\to I$ and $k\to I$, this is also the limit of $u/|u|$, and it belongs to $F_\theta$.
\end{proof}

In particular, let $g'=Lg$ in $G$ with $g(t_0)=I$, and let $E\subset W$ be an $r$-plane with $r>0$. Apply Proposition~\ref{prop135} to $\bigwedge^r W$ and to the image under $\bigwedge^r g(t)$ of a nonzero exterior product spanning $\bigwedge^r E$. Its unit vector converges to a unit decomposable vector $u_\infty$, since unit decomposable vectors form a compact set. Thus $g(t)E$ converges to the $r$-plane $E_\infty$ represented by $u_\infty$. The differential of the exterior power representation at $B=M(w)$ preserves the line $\RR u_\infty$. Exponentiating, we see that $e^{\tau B}$ preserves $E_\infty$ for all $\tau\in\RR$, and hence $B E_\infty\subset E_\infty$. For $r=0$ the plane is fixed.

\subsection{The limiting group of translations}
We return to the fixed metric Lie algebra on $V$ and apply Proposition~\ref{prop135} with the group $\GL^+(V)$. Let $\lambda,\widehat z_j,L_0$ be as in Proposition~\ref{prop134}. In the abelian case set $\lambda=0$, $\widehat z_j=z_j$ and choose $L_0$ symmetric as in \eqref{formula48}. The Killing form of a completely solvable Lie algebra is positive semidefinite. More precisely, if $\rho_{l,\tau}$ are its real adjoint characters, counted with multiplicities, then
$B_\lambda=\sum_l\rho_{l,\tau}\otimes\rho_{l,\tau}$.
This follows by simultaneous triangularization. Put $m=\dim V$ and retain the zero characters as well. Let $\Phi\colon V\to\RR^m$ have rows $\sqrt2\,\rho_{l,\tau}$. Label the characters by transporting them under \eqref{formula56}, so that $\Phi'=\Phi L_0$. We have $\Phi^t\Phi=2B_\lambda$.

Consider the orthogonal direct sum
\begin{equation*}
 \mathcal V=(\Lambda^2V^*\otimes V)\oplus\operatorname{Hom}(V,\RR^m),
 \qquad g\cdot(\lambda,\Phi)=(g\cdot\lambda,\Phi g^{-1}).
\end{equation*}
The differential of this representation of $\GL^+(V)$ is compatible with transposition. With $c=1/4$ in \eqref{formula57}, its quadratic moment map is
\begin{equation}\label{formula64}
 M_{\mathcal V}(\lambda,\Phi)=M_\lambda-\tfrac14\Phi^t\Phi=R_\lambda .
\end{equation}
Indeed, the infinitesimal action of $A$ on the second summand is $-\Phi A$. Hence its contribution to the moment map, paired with $A$, is
\begin{equation*}
 -\tfrac14\ip{\Phi A}{\Phi}
 =-\tfrac14\tr(A^t\Phi^t\Phi)
 =-\tfrac12\ip{B_\lambda}{A}.
\end{equation*}
In this way the real adjoint characters give precisely the Killing form term in $R_\lambda$.

\begin{proof}[\textbf{Proof of Theorem~\ref{thm14}}]
Set $Y=(\lambda,\Phi)$. By Proposition~\ref{prop134} and \eqref{formula64},
\begin{equation*}
 Y'=-\pi(L_0)Y,\qquad L_0=I/2+M_{\mathcal V}(Y)+O(e^{-\kappa\tau}).
\end{equation*}
The curve $Y$ is bounded since $\lambda$ is bounded and $\|\Phi\|^2=2\tr B_\lambda$. The action of $\pi(I)$ on both summands is $-I$. Returning to $t=e^\tau$, put
$v(t)=t^{-1/2}Y(\log t)$ and $u_j(t)=t^{1/2}\widehat z_j(\log t)$. With the same endomorphism $A(t)=t^{-1}(I/2-L_0(\log t))$ we obtain
\begin{equation*}
 \frac{dv}{dt}=\pi(A(t))v,\qquad
 \frac{du_j}{dt}=A(t)u_j,\qquad
 A(t)=-M_{\mathcal V}(v(t))+O(t^{-1-\kappa}).
\end{equation*}
Since $v(t)\to0$, Proposition~\ref{prop135} implies that $Y$ converges in the same frame to a pair $(\lambda_\infty,\Phi_\infty)$. The relation $\Phi^t\Phi=2B_\lambda$ passes to the limit. If $Y$ is nonzero, then
$\pi(R_{\lambda_\infty})\lambda_\infty=\lambda_\infty/2$.
Thus $D^\star_\infty=I/2+R_{\lambda_\infty}$ is a symmetric derivation.

We describe the ordinary Ricci operator of this model. On a subsequence undo the last orthogonal changes of frame in Proposition~\ref{prop134}, taking a subsequence of these orthogonal maps converging in $\OO(V)$. By \eqref{formula49} and the construction in Proposition~\ref{prop134}, $\lambda_\infty$ is orthogonally equivalent to the bracket obtained from a limiting solvsoliton $w$ by replacing each normal horizontal action $A_X$ by $S(A_X)$. The nilradical bracket is unchanged and the horizontal bracket vanishes. Hence the limiting group is completely solvable and $\ad_{\lambda_\infty}H_{\lambda_\infty}$ is symmetric. In particular
\begin{equation*}
 \Ric_{\lambda_\infty}^\sharp=-I/2+D_\infty,\qquad
 D_\infty=D^\star_\infty-\ad_{\lambda_\infty}H_{\lambda_\infty}.
\end{equation*}
If $Y=0$, the same formula holds on the abelian group with $D_\infty=I/2$.

For $r>0$ put $\omega=u_1\wedge\cdots\wedge u_r$. Differentiating and using the equation for $u_j$, we obtain
\begin{equation*}
 \frac{d\omega}{dt}
 =\sum_{j=1}^r u_1\wedge\cdots\wedge A(t)u_j\wedge\cdots\wedge u_r
 =\sigma_r(A(t))\omega ,
\end{equation*}
where $\sigma_r$ is the differential of the exterior power representation. The same $A(t)$ occurs in the equation for $v$. By Proposition~\ref{prop135} and \eqref{formula64}, $\omega/|\omega|$ converges to an eigenvector of $\sigma_r(R_{\lambda_\infty})$. Since multiplication by $t^{1/2}$ does not change the span of the generators, we obtain
\begin{equation*}
 E_\tau=\Span\{\widehat z_1,\ldots,\widehat z_r\}\longrightarrow
 E_\infty,\qquad \dim E_\infty=r,\qquad R_{\lambda_\infty}E_\infty\subset E_\infty .
\end{equation*}
Passing to the limit in $\lambda(E_\tau,V)=0$, we see that $E_\infty$ is central. It follows that $D_\infty E_\infty\subset E_\infty$. For $r=0$ we take $E_\infty=0$. The lattice $\Lambda_\tau$ generated by the $\widehat z_j$ has covering radius in $E_\tau$ at most $\sum_j|\widehat z_j|/2=O(e^{-\tau/2})$ by Propositions~\ref{prop124} and~\ref{prop134}. Consequently, every limit of a bounded convergent sequence in these lattices belongs to $E_\infty$, and every element of $E_\infty$ is approximated by lattice elements. No estimate on the angles of a lattice basis is required.

We next verify that this convergence accounts for all the limiting isometries. On a subsequence as above, before the last orthogonal changes of frame, the ideal $\mathfrak n$ is fixed and nilpotent with abelian quotient. Choose a fixed basis $X_1,\ldots,X_l$ of a complement and take the global coordinates
\begin{equation*}
       (x,v)\longmapsto\exp(x_1X_1)\cdots\exp(x_lX_l)\exp(v),
       \qquad v\in\fr n,
\end{equation*}
as in the proof of Proposition~\ref{prop71}, with $\fr n$ as the fixed ideal. A central exponential with logarithm $z\in\fr n$ has coordinates $(0,z)$. All our lattice vectors belong to $\mathfrak n$. By compact containment of pointed balls in these coordinates, bounded displacement at the identity is equivalent to boundedness of their logarithms along the sequence. In the abelian case we simply use Euclidean coordinates. Central translations act by addition in the last coordinate. Thus their limits are precisely the translations by $\exp E_\infty$, after restoring the orthogonal frame.

By Propositions~\ref{prop124} and~\ref{prop134}, the comparisons with the original covers at time one are $\Gamma_0$-equivariant and their bi-Lipschitz constants tend to one. On any smoothly convergent subsequence of the covering flows, these comparisons and their inverses have locally uniformly convergent subsequences at time one. The two limiting maps are inverse isometries. Equivariance identifies the closed groups just described. Equivalently, the orbit of the base point under $\Gamma_0$ converges as a closed set to the orbit under $\exp E_\infty$, which determines the entire group of limiting central translations by Proposition~\ref{prop111}. The plane $E_\infty$ was obtained along the whole curve of brackets and lattice vectors. Thus the resulting pointed pair is independent of the subsequence. By forward and backward uniqueness as in Section~\ref{sec11}, the time-one isometry identifies the limiting flows and the groups for all positive times.

By Proposition~\ref{prop111}, $\Gamma_0$ and $\Gamma$ give the same limiting pair, as does every subgroup of finite index in $\Gamma$. Since $\dim E_\infty=r$ and $\pi_1(M)\simeq\mathbb Z^r$ by Section~\ref{sec12}, we obtain the assertion on the fundamental group. The pointed Gromov--Hausdorff convergence of the quotients follows from the same proposition.
\end{proof}

We apply this result to a connected solvmanifold $M$. By definition, a connected solvable group acts transitively by isometries on $M$. We claim that a simply connected solvable group $G_1$ acts simply transitively on the universal cover. Indeed, lift the action and take its closure in the isometry group of the cover. This closure is solvable by the commutator identities. Its isotropy algebra maps injectively to the abelian quotient by the nilradical, since the Killing form is negative definite on the isotropy algebra and vanishes on the nilradical. The inverse image of a vector space complement to this image is a solvable ideal complementary to the isotropy. As in Proposition~\ref{prop81}, the orbit map of the corresponding simply connected group is a diffeomorphism.

Put $\fr g_1=\operatorname{Lie}(G_1)$. By Corollary~\ref{cor86} and Theorem~\ref{thm14}, the time-one limits on the cover and on $M$ are respectively
\begin{equation*}
 \mathcal S(\fr g_1^{\RR})\qquad\text{and}\qquad
 \mathcal S(\fr g_1^{\RR})/\exp E_\infty,\qquad
 \dim E_\infty=\operatorname{rank}\pi_1(M).
\end{equation*}
Here we identify the covering limit with its completely solvable model as in Theorem~\ref{thm14}. Passing to a fixed finite cover leaves this quotient unchanged. In Section~\ref{sec15} we show that changing the initial metric can change the position of $E_\infty$ and the isometry class of the quotient.

The covering radius estimate in the proof of Theorem~\ref{thm14} does not require a lower bound for the length of the shortest lattice vector. For example, for the lattice generated in $\RR^2$ by $(a,0)$ and $(-a\alpha,b)$ with $a,b>0$, the squared length of the shortest nonzero vector is
\begin{equation*}
 \min\big\{a^2,\ \min_{m\ge1}\big(a^2\dist(m\alpha,\mathbb Z)^2+b^2m^2\big)\big\}.
\end{equation*}
This follows by minimizing over the first integer coefficient. When $b/a$ is small this expression depends on rational approximations to $\alpha$. For convergence to the plane it suffices that both $a$ and $b$ tend to zero, by rounding the two real coefficients in the given basis. This distinction is relevant when studying the rate of collapse.

\section{The geometry of the quotient limits}\label{sec14}

In this section, we compute the scalar curvature of a central quotient of the limiting soliton. We determine when the induced family of quotient metrics satisfies the Ricci flow equation.

Let $(S,g_\infty(s))$, $\mathfrak l$, $g_*$, $Z$ and $D$ be as in Section~\ref{sec11}. Fix any $D$-invariant subspace $E\subset Z$ and let $\bar g(s)$ be the quotient metric on $\bar S=S/\exp E$. Since $D$ preserves $E$, the automorphisms $\phi_u$ in the proof of Lemma~\ref{lem112} descend to automorphisms $\bar\phi_u$ of $\bar S$. Hence
\begin{equation*}
 \bar g(s)=s\bar\phi_{\log s}^{\,*}\bar g(1).
\end{equation*}
It remains to check the evolution equation. For a locally free abelian action the evolution of the base metric involves the curvature of the connection and the variation of the fiber metric along the base, as in Lott's dimensional reduction formula \cite[(4.9)]{Lo2010}. Here the fiber metric is constant along the base by centrality and left invariance. We compute the remaining term in the Lie algebra.

\begin{proposition}\label{prop141}
Put $F=Z\cap[\mathfrak l,\mathfrak l]^{\perp_{g_*}}$ and $m_\lambda=\dim(E\cap Z_\lambda)$. For all $s>0$ we have
\begin{equation}\label{formula65}
 \operatorname{scal}(\bar g(s))-\operatorname{scal}(g_\infty(s))
 =\frac1s\sum_\lambda m_\lambda(\lambda-\tfrac12)\ge0 .
\end{equation}
The following conditions are equivalent.
\begin{enumerate}
 \item[$(i)$] The family $\bar g(s)$ satisfies the Ricci flow equation on $\bar S$.
 \item[$(ii)$] The two scalar curvatures in \eqref{formula65} agree at some $s>0$.
 \item[$(iii)$] $E\subset F$.
\end{enumerate}
\end{proposition}

\begin{proof}
At a given time $s$, write $g=g_\infty(s)$ and $\bar g=\bar g(s)$. Choose orthonormal bases $\{u_i\}$ of $E^{\perp_g}$ and $\{z_a\}$ of $E$. For $\bar x\in\mathfrak l/E$ let $x=x(s)$ be its horizontal lift. Since $\bar x$ is fixed in the quotient, $x'(s)\in E$. Differentiating $\bar g(\bar x,\bar x)=g(x,x)$, we have
\begin{equation}\label{formula66}
 \partial_s\bar g(\bar x,\bar x)=-2\Ric_g(x,x).
\end{equation}

For clarity, let $\{v_i\}$ denote the combined orthonormal basis. With $g(H,y)=\tr\ad y$, the Ricci formula \cite[(21)--(22)]{La2011b} reads
\begin{align*}
 \Ric_g(x,x)={}&-\tfrac12\sum_i |[x,v_i]|^2
 +\tfrac14\sum_{i,j}g([v_i,v_j],x)^2\\
 &-\tfrac12\tr((\ad x)^2)-g([H,x],x).
\end{align*}
Since $\ad x$ kills $E$ and induces $\ad\bar x$ on the quotient, the traces of its first and second powers are unchanged. Moreover $H$ is horizontal and projects to the mean curvature vector of the quotient. In the positive sum, the vertical component of $[u_i,u_j]$ is orthogonal to $x$. In the negative sum, passage to the quotient removes precisely the squares of the vertical components. Thus
\begin{align}
 \Ric_{\bar g}(\bar x,\bar x)-\Ric_g(x,x)
 &=\tfrac12\sum_{i,a}g([x,u_i],z_a)^2,\label{formula67}\\
 \Ric_g(z_a,z_a)&=\tfrac14\sum_{i,j}g([u_i,u_j],z_a)^2.\label{formula68}
\end{align}
Taking the horizontal trace in \eqref{formula67} and subtracting the vertical trace in \eqref{formula68}, we obtain
\begin{equation*}
 \operatorname{scal}(\bar g)-\operatorname{scal}(g)
 =\tfrac14\sum_{i,j,a}g([u_i,u_j],z_a)^2
 =\sum_a\Ric_g(z_a,z_a).
\end{equation*}
At $s=1$ choose the $z_a$ to be eigenvectors of $D|_E$ and apply the soliton equation. Since both scalar curvatures scale by $s^{-1}$, this proves \eqref{formula65}. The difference vanishes precisely when $E$ is orthogonal to $[\mathfrak l,\mathfrak l]$ at time one.

Combining \eqref{formula66} and \eqref{formula67}, we have
\begin{equation}\label{formula69}
 \big(\partial_s\bar g+2\Ric_{\bar g}\big)(\bar x,\bar x)
 =\sum_{i,a}g([x,u_i],z_a)^2 .
\end{equation}
Hence $(i)$ implies $(ii)$. If $E\subset F$, then $E^{\perp_{g_*}}$ contains $[\mathfrak l,\mathfrak l]$ and is an ideal. Thus $\mathfrak l$ is the orthogonal direct sum of this ideal and the central ideal $E$. Since $S$ is simply connected, the metric splits globally, with $E$ tangent to a Euclidean factor. The splitting is preserved by the self-adjoint derivation $D$, and \eqref{formula69} vanishes at every time. This proves $(i)$.
\end{proof}

In particular, Proposition~\ref{prop111} suffices to determine the scalar curvature of the quotient limit of a fixed flow at each time. This conclusion only uses the multiplicities $m_\lambda$. In Section~\ref{sec15} we will see that the same multiplicities can occur for nonisometric quotient metrics when the initial metric varies.

\begin{corollary}\label{cor142}
Let $\Delta=4\|D\|^2$, as computed in \eqref{formula37}. Then $\dim E\le\dim Z\le\Delta$. If $\Delta-\dim F\le1$, then $Z=F$. In this case the quotient is determined up to isometry by $\dim E$ and the covering soliton.
\end{corollary}

\begin{proof}
By \eqref{formula39}, each eigenvalue of $D|_Z$ is at least $1/2$, and $Z_{1/2}=F$. Thus each central unit eigenvector contributes at least one to $4\|D\|^2$, with strict inequality for every eigenvalue greater than $1/2$. If $Z\ne F$, then $\Delta>\dim F+1$. When $Z=F$, we can carry any two subspaces of $Z$ of the same dimension to one another by an orthogonal map of the Euclidean factor.
\end{proof}

For a nonflat Einstein covering soliton we have $D=0$, so there is no nontrivial central translation in the limiting group. In the five-dimensional example of Section~\ref{sec10} the Ricci operator has a three-dimensional kernel, whereas $Z=F$ is a line. If a nonzero subspace of the center collapses, the quotient is exactly the four-dimensional factor. Both cases illustrate the role of the center in \eqref{formula65}.

\section{Heisenberg metrics as blow-down limits}\label{sec15}

In this section, we realize all left-invariant metrics of scalar curvature $-1/6$ on the $(2k+1)$-dimensional Heisenberg group as time-one limits on a single manifold. The lifted flows in this construction are isometric. We compute the limits directly.

Let $H_{2k+1}$ denote the simply connected Heisenberg group. Williams computed the asymptotics of the Ricci flow on $H_{2k+1}$ for diagonal initial metrics and studied the limiting actions for compact quotients in \cite[Theorem~1.1 and Section~3.6]{Wi2010}. We start with a product of three-dimensional Heisenberg groups. We quotient by a fixed lattice in a hyperplane of the center and vary the inner product. In the limit one central dimension remains. The position of the hyperplane determines the metric in the quotient.

\begin{proof}[\textbf{Proof of Theorem~\ref{thm15}}]
Let $k\ge2$ and let $N=H_3^k$ have basis $X_i,Y_i,Z_i$, $1\le i\le k$, with nonzero brackets
\begin{equation*}
 [X_i,Y_i]=Z_i,\qquad 1\le i\le k .
\end{equation*}
Fix the discrete central subgroup and the quotient
\begin{equation*}
 \Gamma=\exp\left\{\sum_{i=1}^k m_i Z_i\ \middle|\ 
 m_i\in\mathbb Z,\ \sum_{i=1}^k m_i=0\right\},\qquad
 M_k=N/\Gamma .
\end{equation*}
Let $g_0$ be the metric making the given basis orthonormal and write $g_0=g_H+g_Z$ for its horizontal and central parts. For $a=(a_1,\ldots,a_k)$ with $a_i>0$, let $L_a$ be the automorphism of $N$ acting on the $i$-th factor by
\begin{equation*}
 X_i\longmapsto\sqrt{a_i}X_i,\qquad
 Y_i\longmapsto\sqrt{a_i}Y_i,\qquad
 Z_i\longmapsto a_iZ_i.
\end{equation*}
Since $\Gamma$ is central, the left-invariant metric $L_a^*g_0$ descends to $M_k$. Denote this metric by $g_a(0)$. Although $\Gamma$ is fixed on $M_k$, the isometry $L_a$ from $(N,L_a^*g_0)$ to $(N,g_0)$ carries its action to that of $L_a\Gamma$.

We first compute the covering flow starting at $g_0$. For a metric $xg_H+yg_Z$, with $x,y>0$, the bracket coefficient in each orthonormal triple is $\sqrt y/x$. By \cite[Proposition~2.5]{Eb1994}, the corresponding horizontal and central Ricci eigenvalues are $-y/(2x^2)$ and $y/(2x^2)$. Thus
\begin{equation*}
 x'=y/x,\qquad y'=-y^2/x^2,\qquad x(0)=y(0)=1 .
\end{equation*}
It follows that $xy=1$ and $(x^3)'=3$. Hence the solution on $N$ is
\begin{equation}\label{formula70}
 g(t)=(1+3t)^{1/3}g_H+(1+3t)^{-1/3}g_Z.
\end{equation}
The lift of $g_a(t)$ is $L_a^*g(t)$. In particular, all the flows are immortal and the isometries identifying their lifts are independent of time.

Put $R=(1+3T)^{1/3}$ and let $\delta_R$ act by $R$ on the horizontal space and by $R^2$ on the center. This is an automorphism. By \eqref{formula70}, in the coordinates given by $L_a^{-1}\circ\delta_R$ the rescaled covering metric is
\begin{align*}
 h_T(s)&=\delta_R^*\big(T^{-1}g(Ts)\big)\\
 &=\frac{R^2(1+3Ts)^{1/3}}{T}g_H+
   \frac{R^4(1+3Ts)^{-1/3}}{T}g_Z\\
 &\longrightarrow 3s^{1/3}g_H+3s^{-1/3}g_Z .
\end{align*}
At $s=1$ we have $h_T(1)=(3+T^{-1})g_0$. The logarithm of the transported deck group is the lattice
\begin{equation*}
 \Lambda_T=R^{-2}\log(L_a\Gamma)
 =R^{-2}\sum_{i=1}^{k-1}\mathbb Z(a_iZ_i-a_kZ_k)
\end{equation*}
in the fixed hyperplane
\begin{equation}\label{formula71}
 E_a=\left\{\sum_i z_iZ_i\ \middle|\ \sum_i z_i/a_i=0\right\}.
\end{equation}

To verify convergence of the quotient distances, denote by $d_T$ the distance induced by $h_T(1)$. By rounding coefficients in the displayed basis of $\Lambda_T$, every $z\in E_a$ lies within $C_aR^{-2}$ of a lattice vector in the $h_T(1)$ norm. For central vectors $z,z'$ we can join $y\exp z$ to $y\exp z'$ by the translate of the central segment of length $|z-z'|_{h_T(1)}$. Hence for all $x,y\in N$ we have
\begin{equation*}
 0\le\inf_{v\in\Lambda_T}d_T(x,y\exp v)
 -\inf_{z\in E_a}d_T(x,y\exp z)\le C_aR^{-2}.
\end{equation*}
The natural projection between the two quotients is onto. The second quotient is fixed up to the factor $3+T^{-1}$ in its metric. Therefore the time-one pointed Gromov--Hausdorff limit is $(N,3g_0)/\exp E_a$. The same lattice estimate holds uniformly on compact positive time intervals.

It remains to identify the metric. In the coordinates of the basis $\{Z_i\}$ the unit normal to $E_a$ for $g_0$ is
\begin{equation*}
 q=\frac{(a_1^{-1},\ldots,a_k^{-1})}{(\sum_i a_i^{-2})^{1/2}} .
\end{equation*}
Let $u_i,v_i,z$ be the images of $X_i/\sqrt3,Y_i/\sqrt3,\sum_jq_jZ_j/\sqrt3$ in the quotient. These vectors form an orthonormal basis. Projecting $Z_i/3$ onto the normal line, we obtain
\begin{equation}\label{formula72}
 [u_i,v_i]=c_i z,\qquad c_i=\frac{q_i}{\sqrt3},\qquad
 \sum_i c_i^2=\tfrac13 .
\end{equation}
All $c_i$ are positive. The resulting simply connected group is $H_{2k+1}$. Let $J$ be the skew-symmetric map on the horizontal space given by $\ip{Ju}{v}=\ip{[u,v]}{z}$. Then $Ju_i=c_i v_i$ and $Jv_i=-c_i u_i$. By \cite[Proposition~2.5]{Eb1994} the Ricci operator on this space is $J^2/2$, and its eigenvalue on $z$ is $-\tr(J^2)/4$. Consequently the spectrum and the scalar curvature are
\begin{equation}\label{formula73}
 \left(-\frac{c_1^2}{2}\right)^{[2]},\ldots,
 \left(-\frac{c_k^2}{2}\right)^{[2]},\
 \frac12\sum_i c_i^2,\qquad
 \operatorname{scal}=-\frac12\sum_i c_i^2=-\frac16 .
\end{equation}
Here $[2]$ denotes two occurrences of an eigenvalue.

Conversely, take any left-invariant metric of scalar curvature $-1/6$ on $H_{2k+1}$. Choose a unit vector $z$ in the center. On its orthogonal complement the corresponding skew-symmetric map $J$ is nonsingular, since a vector in its kernel would be central. Its orthogonal normal form gives an orthonormal basis with brackets as in \eqref{formula72}, where $c_i>0$ and $\sum_i c_i^2=1/3$ by \eqref{formula73}. Choosing $a_i=c_i^{-1}$ realizes this metric. Two unordered lists of positive coefficients give isometric metrics precisely when they agree. Indeed, the negative Ricci eigenvalues recover the unordered list, and a permutation of the two-dimensional summands realizes the converse. The space of isometry classes so obtained is the positive part of the sphere $\sum_i c_i^2=1/3$ modulo permutations. It has dimension $k-1$.
\end{proof}

For $k=2$ take $a_1=1$ and $a_2=a\ge1$. By \eqref{formula73}, the negative Ricci eigenvalues, each listed with its two occurrences, are
\begin{equation*}
 \left(-\frac{a^2}{6(1+a^2)}\right)^{[2]},
 \qquad
 \left(-\frac{1}{6(1+a^2)}\right)^{[2]} .
\end{equation*}
The ratio of their absolute values is $a^2$. Thus the limits are pairwise nonisometric although their scalar curvature is fixed. On the covering soliton, $D|_Z=(2/3)I$ and the dimension of the collapsing subspace is one for all $a$. More generally, for $N=H_3^k$ the scalar curvature at time one on the cover is $-k/6$. By \eqref{formula65}, the increase in scalar curvature on taking the quotient is $(k-1)/6$ for every hyperplane \eqref{formula71}.

Finally, by \eqref{formula73}, the endomorphism $\Ric^\sharp-bI$ of the quotient is a derivation precisely when
\begin{equation*}
 \frac16-b=2\left(-\frac{c_i^2}{2}-b\right)
 \qquad\text{for every }i .
\end{equation*}
A common $b$ exists if and only if all $c_i$ are equal. In that case the time-one quotient metric is a nilsoliton. On the cover we have $Z=[\mathfrak l,\mathfrak l]$, so $F=0$. Since $\dim E_a=k-1>0$, by Proposition~\ref{prop141} the natural family of quotient metrics fails to satisfy the Ricci flow equation even in this case.

\section*{Acknowledgements}
The authors are grateful to Christoph B\"ohm and Ramiro Lafuente for their work on immortal homogeneous Ricci flows and on solvmanifolds of real type. Their results led us to ask how the transitive action and the group of deck transformations determine the blow-down limit.

This work was supported by the National Natural Science Foundation of China (12571025 and 12131012) and the Natural Science Research of Jiangsu Education Institutions of China (No.~23KJB110016).

\medskip
\noindent\textbf{AI Assistance.} The authors used OpenAI Codex to assist with mathematical exploration, literature searches, drafting and the review of calculations and proofs. The authors are responsible for independently checking the arguments and references and for all final decisions concerning the paper. Each author takes full responsibility for its contents.

\end{document}